\documentclass[11pt,oneside,a4paper,reqno]{amsart}

\usepackage{amssymb}
\usepackage{amsmath}
\usepackage{amsthm}
\usepackage{amscd}
\usepackage[all]{xy}

\usepackage{longtable}
\usepackage{mathrsfs}

\usepackage{bm}

\usepackage{comment}

\ifnum\ifdefined\pdfoutput\pdfoutput\else0\fi=0
  \PassOptionsToPackage{dvipdfmx}{graphicx,xcolor,pict2e,hyperref,geometry}
\fi
\usepackage{graphicx,xcolor}
\usepackage{pict2e}

\usepackage{tikz}
\usetikzlibrary{cd}

\usepackage{todonotes}

\usepackage{hyperref}
\hypersetup{
    colorlinks=true,
    linkcolor=red,
    citecolor=blue
}

\usepackage{geometry}
\theoremstyle{plain}
\newtheorem{theorem}{Theorem}[section]
\newtheorem{lemma}[theorem]{Lemma}
\newtheorem{corollary}[theorem]{Corollary}

\newtheorem{proposition}[theorem]{Proposition}
\newtheorem{remark}[theorem]{Remark}

\makeatletter
\newcommand{\mainthmlabel}[1]{
  \phantomsection
  \def\@currentlabel{Main Theorem}
  \label{#1}
}
\makeatother

\theoremstyle{definition}
\newtheorem{definition}[theorem]{Definition}
\newtheorem{example}[theorem]{Example}

\newtheorem{remark-theorem}[theorem]{Remark-Theorem}

\newtheorem{setup}[theorem]{Setup}
\newtheorem*{notation}{Notation}

\newcounter{setting}

\newcommand{\kah}{K\"{a}hler }
\newcommand{\idd}{i\partial\overline{\partial}}
\newcommand{\dbar}{\overline{\partial}}

\newcommand{\Ker}{\rom{Ker}\,}
\newcommand{\Dom}{\rom{Dom}\,}

\newcommand{\cal}[1]{\mathcal{#1}}
\newcommand{\bb}[1]{\mathbb{#1}}
\newcommand{\scr}[1]{\mathscr{#1}}
\newcommand{\rom}[1]{\mathrm{#1}}

\newcommand{\lara}[2]{\langle{#1},{#2}\rangle}

\usepackage{enumitem,needspace}

\numberwithin{equation}{section}
\setlist[enumerate]{label=\textup{(\alph*)},leftmargin=2.1em,topsep=4pt,itemsep=3pt,parsep=0pt}

\newcommand{\Gri}{\mathrm{Gri}}
\newcommand{\Gr}{\mathrm{Gr}}
\newcommand{\Nak}{\mathrm{Nak}}
\newcommand{\loc}{\mathrm{loc}}
\newcommand{\cur}{\mathrm{cur}}
\newcommand{\Id}{\operatorname{Id}}
\newcommand{\dV}{\,dV}
\newcommand{\ravg}[1]{\frac{1}{|#1|}\int_{#1}}
\DeclareMathOperator{\tr}{tr}
\DeclareMathOperator{\ord}{ord}
\DeclareMathOperator{\dist}{dist}
\newcommand{\supp}{\operatorname{supp}}
\newcommand{\refsec}[1]{Section~\ref{#1}}
\newcommand{\pstep}[1]{\par\smallskip\noindent\textbf{#1}\enspace}
\newcommand{\lead}[1]{\par\smallskip\noindent\textbf{#1.}\enspace}


\begin{document}
\title
[Equisingular approximation of singular Hermitian metrics] 
{Equisingular approximation of singular Hermitian metrics on vector bundles and its applications}
\author{Yuta Watanabe}
\address{Department of Mathematics, Faculty of Fundamental Science and Engineering, Chuo University.
1-13-27 Kasuga, Bunkyo-ku, Tokyo 112-8551, Japan}
\email{{\tt wyuta.math@gmail.com}, {\tt wyuta@math.chuo-u.ac.jp}}

\begin{abstract}
  We construct increasing sequences of singular Hermitian metrics approximating a given singular Hermitian metric on a holomorphic vector bundle and preserving the associated $L^2$-subsheaf.
  Locally, the approximations preserve Griffiths or Nakano semi-positivity.
  On compact complex manifolds, the error terms in the curvature lower bounds are uniformly bounded and converge to zero almost everywhere.
  As applications, we prove the surjectivity of the Hard Lefschetz map and an injectivity theorem on compact K\"ahler manifolds.
  Furthermore, we obtain a Hard Lefschetz isomorphism by identifying minimal-norm representatives with holomorphic forms parallel with respect to the singular Chern connection.
\end{abstract}

\vspace{-8mm}

\maketitle
\tableofcontents

\vspace{-10mm}

\section{Introduction}\label{sec:intro}

Demailly's approximation of quasi-plurisubharmonic functions \cite{Dem92} by means of the Ohsawa--Takegoshi $L^2$-extension theorem \cite{OT87} and Bergman kernels has played an important role in complex and algebraic geometry (cf.~\cite{DPS94,DPS01,DK01,Bou04,DP04,BDPP13,Cao14,Mat18,FM21,Mat22,Wat24}).
Demailly's characterizations of bigness and pseudo-effectivity via singular Hermitian metrics \cite{Dem92a} allow us to study algebraic positivity of line bundles by complex analytic methods.
One advantage of such approximations is that they often reduce problems concerning singular Hermitian metrics to the smooth case.

Several versions of Demailly's approximation have been developed for different purposes.
Demailly \cite{Dem92} showed how to attenuate singularities while controlling the curvature lower bound in terms of the positivity of the tangent bundle.
This method has applications to the relation between pseudo-effectivity and nefness and to the structure of compact complex manifolds with nef tangent bundles (cf.~\cite{DPS94}).
In \cite{Cao14}, quasi-equisingular approximations with analytic singularities were used to control the asymptotic behavior of multiplier ideal sheaves, 
define the numerical dimension of a pseudo-effective line bundle endowed with a singular Hermitian metric, and prove a vanishing theorem of Kawamata--Viehweg--Nadel type.
In \cite{Wat24}, by dropping the monotonicity requirement, the author constructed approximations compatible with resolution of singularities and preserving multiplier ideal sheaves.
Applications include holomorphic Morse inequalities for singular metrics, positivity results for adjoint line bundles, and a Runge-type approximation theorem incorporating multiplier ideal sheaves for holomorphic sections.

Among these approximations, the monotone equisingular approximation of Demailly--Peternell--Schneider \cite[Theorem~2.2.1]{DPS01} is particularly useful in $L^2$-theory.
Let $(X,\omega)$ be a compact Hermitian manifold and $L$ be a line bundle endowed with a singular Hermitian metric $h_L$ satisfying $i\Theta_{L,h_L}\geq\alpha$.
By a \textit{monotone equisingular approximation} we mean a sequence of singular Hermitian metrics $\{h_{L,m}\}_{m\in\bb{N}}$, each smooth outside an analytic subset $Z_m$, satisfying
\[
    h_{L,m}\nearrow h_L,\qquad
    \scr{I}(h_{L,m})=\scr{I}(h_L),\qquad
    i\Theta_{L,h_{L,m}}\geq\alpha-\varepsilon_m\omega,
\]
where $\alpha$ is a continuous real $(1,1)$-form, $\omega$ is the Hermitian form, $Z_m\subseteq Z_{m+1}$ and $\varepsilon_m\searrow0$.
The equality of the multiplier ideal sheaves allows us to work with the same cohomology group $H^q(X,K_X\otimes L\otimes\scr{I}(h_L))$ at each stage.
The monotonicity of the metrics and the curvature lower bounds are essential in applying $L^2$-theory and passing to the limit.
This approximation has been applied to the Hard Lefschetz theorem \cite{DPS01}, to injectivity theorems generalizing vanishing theorems, and to torsion-freeness, vanishing and generic vanishing theorems for higher direct images (cf.~\cite{Mat18,FM21,Mat22}).
In view of the importance of approximation in the line bundle case, various approximation methods have also been studied for singular Hermitian metrics on vector bundles (see \cite{Rau15,Hos17,Wat25,Wat25b,Liu26,LZ26}).
However, the construction of approximations preserving Nakano semi-positivity has remained a major difficulty.
In fact, natural attempts to adapt the approximation methods for Griffiths semi-positive metrics fail in general (see \cite{Hos17,Kon25,LXYZ26}).
Several results for line bundles have been generalized to vector bundles by assuming the existence of approximations with suitable lower bounds on the Nakano curvature (see \cite{BG22,GMY23,LQ25,GMY26,IM26}) or by reducing the problem to the line bundle case \cite{LLYZ25}.
These approaches, however, leave unresolved the essential difficulty of approximating Nakano semi-positive singular Hermitian metrics.
The central issue is therefore the very existence of suitable approximations.

The main purpose of this paper is to overcome this difficulty by extending the monotone equisingular approximation of Demailly--Peternell--Schneider to singular Hermitian metrics on vector bundles.
The construction depends on whether we consider Griffiths or Nakano semi-positivity.
We give local and global monotone equisingular approximations in both cases and apply them to generalize the Hard Lefschetz and injectivity theorems to vector bundles.

Throughout this paper, let $X$ be a complex manifold of dimension $n$ and $E$ a holomorphic vector bundle of rank $r$ on $X$.
For a singular Hermitian metric $h$ on $E$, we define the $L^2$-subsheaf of the sheaf $\cal{O}(E)$ of holomorphic sections by
\[
    \scr{E}(h)_x:=\big\{f\in\cal{O}(E)_x\mid |f|_h^2\in L^1_{\loc,x}\big\}.
\]
In particular, if $E$ is a line bundle, then $\scr{E}(h)=\cal{O}(E)\otimes\scr{I}(h)$.

\subsection{Local approximation theorems}
A Griffiths semi-positive singular Hermitian metric can be approximated locally by smooth Griffiths semi-positive metrics via convolution of the dual metric \cite{Rau15}.
A similar approximation is known for dual Nakano semi-positivity \cite[Proposition~3.13]{Wat25}.
For related results on convolution regularization and optimal $L^2$-estimates for $(p,n)$-forms, see also \cite{Wat25b,Liu26,LZ26}.
In connection with \cite[Question~7.1]{Ina22}, the failure of several natural approximation procedures for Nakano semi-positive singular Hermitian metrics was investigated in \cite{LXYZ26}.
Convolution of the dual metric does not preserve Nakano semi-positivity in general.
Indeed, this already fails for a flat Hermitian metric (Example~\ref{ex:flat}, cf.~\cite{Kon25,Hos17}).
Since every smooth metric $H$ satisfies $\scr{E}(H)=\cal{O}(E)$, an equisingular approximation must retain singularities whenever $\scr{E}(h)$ is a proper subsheaf (Example~\ref{ex:diag}).

In Theorem~\ref{thm:griffiths} and Theorem~\ref{thm:nakano}, we construct local monotone equisingular approximations preserving Griffiths and Nakano semi-positivity, respectively.
In the Griffiths case, we average the dual metric over balls whose radii depend on the norms of generators of a suitable multiplier ideal sheaf.
In the Nakano case, we apply Berndtsson's curvature formula for Hilbert bundles \cite[Sections~2--3]{Ber09} to prove Nakano semi-positivity of a bundle of weighted Bergman spaces.
We estimate the contribution of the second fundamental form to the curvature of the quotient metric induced by evaluation and introduce a correction term to obtain an increasing sequence of Nakano semi-positive metrics.
By Theorem~\ref{thm:comparison}, equisingularity and the estimates for Lelong numbers carry over from the Griffiths approximation to the Nakano approximation.

\subsection{Global approximation theorems}

Motivated by Demailly's global regularization \cite{Dem92}, we construct a global radius function by gluing local Bergman kernels.
Since a Hermitian metric must be quadratic on each fiber, the regularized maximum cannot be applied directly to glue local Hermitian metrics.
Instead, we use a Hermitian form on the base to determine the ellipsoids of integration in each coordinate system.
By symmetry of the second derivatives of the coordinate changes, the vector fields describing the variation of the center and the ellipsoid agree to first order on overlaps.
This allows us to compare the first derivatives of the local metrics and control the curvature error arising from gluing.

In this subsection, let $X$ be a compact complex manifold and $\omega$ a smooth Hermitian form on it. We do not assume that $\omega$ is closed.
On $E$, fix a smooth Hermitian metric $h_0$. 

\begin{theorem}[Global monotone equisingular approximation]\label{thm:global}
  Let $h$ be a singular Hermitian metric on $E$. Assume that $h$ is Griffiths semi-positive. In a local holomorphic frame, put
  \[ \psi:=\log\det h^*,\qquad Z_m:=V(\scr{I}(m\psi))\quad(m\in\mathbb N). \]
  Since $\psi$ is plurisubharmonic and changes by a pluriharmonic function under a holomorphic change of frame, the $Z_m$ are globally defined closed analytic subsets satisfying $Z_m\subseteq Z_{m+1}$.
  For any sequence of positive numbers $\delta_m$, there exist, for all sufficiently large integers $m$, singular Hermitian metrics $h_m$ on the whole bundle with the following properties.
  \begin{enumerate}
    \item $h_m$ is smooth on $X\setminus Z_m$. We have $h_m\nearrow h$ almost everywhere and
    \[ \int_X\|h-h_m\|_{h_0}\dV_\omega\le\delta_m,\qquad \scr{E}(h_m)=\scr{E}(h). \]
    \item There exist continuous functions $0\le \varepsilon_m\le C$ on $X$ converging to zero almost everywhere and satisfying
    \[
      i\Theta_{E,h_m}\ge_{\Gri}-\varepsilon_m\,\omega\otimes\Id_E \qquad\text{on } X\setminus Z_m.
    \]
    Here $C$ is independent of $m$.
    \item For any $x\in X$ and any nonzero germ $u\in\cal{O}(E^*)_x$, we have
    \[ 0\le\nu(\log|u|_{h^*}^2,x)-\nu(\log|u|_{h_m^*}^2,x)\le \frac nm, \]
    with zero difference at $x\in Z_m$. Here we take the quasi-plurisubharmonic representatives.
    \item If $h$ is Nakano semi-positive, then we can replace the estimate in \textup{(b)} by
    \[
      i\Theta_{E,h_m}\ge_{\Nak}-\varepsilon_m\,\omega\otimes\Id_E \qquad\text{on }X\setminus Z_m
    \]
    while retaining \textup{(a)} and \textup{(c)} for $h_m$.
  \end{enumerate}
  Here $\bigcup_{m\in\mathbb N}Z_m=E_+(\psi):=\{x\in X:\nu(\psi,x)>0\}$. In both cases, taking the unique plurisubharmonic representatives of the squared dual norms and the corresponding quasi-plurisubharmonic representatives for the approximating metrics, 
  we obtain $|v|_{h_m}\nearrow|v|_h$ for any $x\in X\setminus E_+(\psi)$ and $v\in E_x$.
\end{theorem}

Our definition of Nakano semi-positivity (Definition~\ref{def:nakano}) requires only local optimal $L^2$-estimates.
As an application of Theorem~\ref{thm:global}, we obtain global optimal $L^2$-estimates.

\begin{corollary}\label{cor:global-nakano}
    Let $E$ be a holomorphic vector bundle on a complex manifold $X$, possibly noncompact, and let $h$ be a Nakano semi-positive singular Hermitian metric on $E$.
    Then $h$ is globally Nakano semi-positive in the sense of optimal $L^2$-estimates (see Definition~\ref{def:optimal-nakano}). 
\end{corollary}

By Theorem~\ref{thm:global} and Remark~\ref{rem:relatively-compact-approximation}, $h$ also admits a representative which is Nakano semi-positive in the sense of approximations of Inayama--Matsumura \cite[Definition~2.4]{IM26}.
These approximations are also expected to lead to a global optimal $L^2$-extension theorem (cf.~\cite{GMY26}), which we do not pursue here.

\begin{theorem}[Uniform curvature estimates]\label{thm:uniform}
  Under the assumptions of Theorem~\ref{thm:global}, suppose that one of the following conditions holds.
  \begin{enumerate}[label=\textup{(\roman*)},leftmargin=2.5em]
    \item For any $c>0$, the locus $E_c=\{x\in X\mid\nu(\psi,x)\ge c\}$ is finite.
    \item In local holomorphic frames, there exist a constant $c>0$, finitely many holomorphic functions $f_\ell$ and a smooth real-valued function $v$ satisfying
    \[ \psi=c\log\sum_\ell|f_\ell|^2+v. \]
  \end{enumerate}
  Then we may take $\varepsilon_m=C/m$ in both curvature estimates.
\end{theorem}

In particular, if $E_+(\psi)=\emptyset$, each $h_m$ is smooth on all of $X$ (see Corollary~\ref{cor:zero}).
On a compact Riemann surface, the Laplacian of $\psi$ is locally a finite measure, and the positive Lelong numbers are proportional to the masses of its atoms. A finite covering yields \textup{(i)}.
The corresponding equalities also hold for the $L^2$-subsheaves associated with tensor and symmetric powers and for multiplier ideal sheaves on the projective bundle (Corollary~\ref{cor:tensor}).
Under Griffiths semi-positivity alone, our argument does not yield coherence of $\scr{E}(h)$.

\subsection{Hard Lefschetz and injectivity theorems}
In this subsection, let $(X,\omega)$ be a compact K\"ahler manifold.
Demailly--Peternell--Schneider \cite[Theorem~0.1]{DPS01} proved the Hard Lefschetz theorem with multiplier ideal sheaves for pseudo-effective line bundles by means of monotone equisingular approximation.
Their result extends the harmonic theory of Enoki \cite{Eno93b} and Takegoshi \cite{Tak95,Tak97} to pseudo-effective line bundles $(L,h_L)$.
Applying the monotone equisingular approximation in Theorem~\ref{thm:global}, we generalize this theorem to vector bundles endowed with singular Hermitian metrics.

\begin{theorem}[Hard Lefschetz theorem]\label{thm:HL}
  Assume that $E$ is endowed with a Nakano semi-positive singular Hermitian metric $h$. Then for any $0\le q\le n$, the following map is surjective.
  \[
    L_{h,\omega}^q:=\omega^q\wedge\bullet \colon H^0(X,\Omega_X^{n-q}\otimes\scr{E}(h)) \longrightarrow H^q(X,K_X\otimes\scr{E}(h)).
  \]
\end{theorem}
For line bundles, X.~Wu \cite{Wu21} proved that the restriction of this map to parallel holomorphic forms is an isomorphism.
We obtain the following vector bundle version.
\begin{theorem}[Hard Lefschetz isomorphism]\label{iso}
  Under the assumptions of Theorem~\ref{thm:HL}, for any $0\le q\le n$, the following map is a linear isomorphism.
  \[
    L_{h,\omega}^q\colon H^0(X,\Omega_X^{n-q}\otimes\scr{E}(h))\cap\Ker\partial_{h,\cur} \xrightarrow{\ \simeq\ }H^q(X,K_X\otimes\scr{E}(h)),\quad v\longmapsto[\omega^q\wedge v]
  \]
  Here $\partial_{h,\cur}v=\partial v-{}^{t}\!\big((h^*)^{-1}\partial h^*\big)\wedge v$ is taken in the sense of currents (see \refsec{sec:conn}).
\end{theorem}
The proof consists of two steps. In \refsec{sec:app}, for the representative $u$ of minimal norm of each class, we prove that $*_\omega u$ is holomorphic.
In \refsec{sec:key}, under Griffiths semi-positivity, we relate the parallelism of a holomorphic form $v$ to the minimality of the norm of $\omega^q\wedge v$.

Koll\'ar's injectivity theorem for semi-ample line bundles \cite{Kol86} is an important generalization of the Kodaira vanishing theorem.
By means of harmonic forms, Enoki \cite{Eno93a} extended this result to semi-positive line bundles on compact K\"ahler manifolds.
Matsumura \cite[Theorem~1.3]{Mat18} subsequently applied monotone equisingular approximation to obtain an injectivity theorem with multiplier ideal sheaves for pseudo-effective line bundles $(L,h_L)$.
For vector bundles endowed with singular Hermitian metrics, injectivity theorems were proved under approximate $\theta$-Nakano semi-positivity with a smooth metric on the line bundle \cite[Corollary~1.4]{LQ25} 
and under strong Nakano semi-positivity \cite[Theorem~4.6, $m=1$]{LLYZ25}.
While the proof of \cite[Theorem~4.6]{LLYZ25} reduces the problem to the line bundle case via a Le Potier-type isomorphism, we naturally extend the analytic methods of \cite{FM21,Mat22} to vector bundles 
by means of equisingular approximation under a curvature comparison in terms of optimal $L^2$-estimates.


\begin{theorem}[Injectivity theorem]\label{thm:inj}
  Assume that $X$ is connected. Let $h$ be a singular Hermitian metric on $E$ and $(L,h_L)$ a singular Hermitian line bundle with semi-positive curvature.
  Assume that there exists a real number $b>0$ such that, in any local holomorphic frame of $L$ in which $h_L=e^{-\varphi}$, the metric $he^{b\varphi}$ is Nakano semi-positive.
  If $0\ne s\in H^0(X,L)$ satisfies $\sup_X|s|_{h_L}<\infty$, then for any $q\ge0$, the following map is injective.
  \[
    \times s\colon H^q(X,K_X\otimes\scr{E}(h)) \longrightarrow H^q(X,K_X\otimes\scr{E}(h\otimes h_L))
  \]
\end{theorem}

The assumption is independent of the choice of frame and amounts to $i\Theta_{E,h}\ge_{\Nak}b\,i\Theta_{L,h_L}\otimes\Id_E$ in the smooth case.
For $g=he^{b\varphi}$, the metric $g e^{-c\varphi}$ is also locally Nakano semi-positive for $c\ge0$.
Indeed, we apply the optimal $L^2$-estimates in Definition~\ref{def:optimal-nakano} to smooth plurisubharmonic approximations of $\varphi$ and use weak convergence and the monotone convergence theorem.
Strong Nakano semi-positivity implies Nakano semi-positivity in the sense of optimal $L^2$-estimates, whereas the converse fails even for smooth Hermitian metrics \cite[Proposition~3.4 and Example~4.5]{LLYZ25}.
Furthermore, unlike \cite[Corollary~1.4]{LQ25}, Theorem~\ref{thm:inj} allows $h_L$ to be singular and does not assume the existence of approximating sequences.

\begin{corollary}\label{cor:power}
  Assume that $X$ is connected. Let $h$ be a Nakano semi-positive singular Hermitian metric on $E$ and $(L,h_L)$ a singular Hermitian line bundle with semi-positive curvature.
  For positive integers $p,k$ and any $0\ne s\in H^0(X,L^k)$ satisfying $\sup_X|s|_{h_L^k}<\infty$, the following map is injective for any $q\ge0$.
  \[
    H^q(X,K_X\otimes\scr{E}(h\otimes h_L^p)) \xrightarrow{\ \times s\ } H^q(X,K_X\otimes\scr{E}(h\otimes h_L^{p+k})).
  \]
\end{corollary}

Taking $E=\cal{O}_X$, $h=1$ and $p=1$, we recover \cite[Theorem~1.3]{Mat18}.
The proofs of Theorems~\ref{thm:HL} and~\ref{thm:inj} do not require the additional assumptions in Theorem~\ref{thm:uniform}.
In particular, uniform convergence of the curvature errors is unnecessary.
By equisingularity, monotonicity and the orthogonality of minimal-norm representatives, we obtain strong convergence with respect to the approximating norms (see Lemma~\ref{lem:limit}).
This allows us to apply the dominated convergence theorem to a fixed representative in the integrals involving the curvature errors.
For the injectivity theorem, we also preserve the curvature comparison by approximating the two metrics with a common radius.

\section{Preliminaries}\label{sec:prep}

\subsection{Singular Hermitian metrics and positivity}
In a local holomorphic frame, a singular Hermitian metric on $E$ is given by a measurable Hermitian matrix $h$ which is finite and positive definite almost everywhere.
We identify metrics agreeing almost everywhere.
If every point has a neighborhood with a smooth metric $h_0$ and a constant $c>0$ satisfying $h\ge c h_0$ almost everywhere, we call $h$ \emph{locally uniformly positive definite} (see \cite{Wat26a} and \cite[Definition~7.3]{Wat26b}).
This is equivalent to local essential boundedness of $h^*$.

\begin{definition}[Griffiths semi-positivity, {cf. \cite{BP08,Rau15}}]\label{def:griffiths}
  If, for any local holomorphic section $u$, the function $\log|u|_{h^*}^2$ is plurisubharmonic, we say that $h$ is \emph{Griffiths semi-positive}.
\end{definition}

A Griffiths semi-positive singular Hermitian metric is locally uniformly positive definite (cf.~\cite[Corollary~4.4]{Wat26a}).

\begin{definition}[Nakano semi-positivity in the sense of optimal $L^2$ estimates, {cf. \cite{Ina22,DNWZ23,IM26}}]\label{def:optimal-nakano}
  Consider an arbitrary Stein coordinate neighborhood $S$ on which $E$ is trivial, a K\"ahler form $\omega$ on it, a smooth strictly plurisubharmonic function $\phi$ and an integer $1\le q\le n$.
  Suppose that for any $\dbar$-closed form $f\in L^2_{n,q}(S,E;he^{-\phi},\omega)$ for which the right-hand side below is finite, the equation $\dbar v=f$ admits an $E$-valued $(n,q-1)$-form $v$ satisfying
  \[
    \int_S |v|_{h,\omega}^2 e^{-\phi}\dV_\omega \le \int_S \lara{[\idd\phi\otimes\Id_E,\Lambda_\omega]^{-1}f}{f}_{h,\omega}e^{-\phi}\dV_\omega.
  \]
  Then we say that $h$ is \emph{Nakano semi-positive in the sense of optimal $L^2$-estimates}.
  If each point has a neighborhood on which this condition holds, we say that the metric is locally Nakano semi-positive in the sense of optimal $L^2$-estimates.
\end{definition}

\begin{definition}[Nakano semi-positivity, {cf. \cite[Definitions~3.3, 3.4]{Wat26a}}]\label{def:nakano}
  If a singular Hermitian metric $h$ is locally uniformly positive definite and, in the sense of Definition~\ref{def:optimal-nakano}, satisfies the optimal $L^2$-estimates \emph{locally}, we say that $h$ is \emph{Nakano semi-positive}.
\end{definition}

Since local uniform positive definiteness implies $h^*\in L^1_{\loc}$, the optimal estimates in Definition~\ref{def:optimal-nakano} for $q=n$ yield a Griffiths semi-positive representative of any such metric by \cite[Theorems 1.3 and 1.7]{LZ26} and \cite[Theorem~1.1]{Mat26}.
For related results under continuity or semicontinuity assumptions, see \cite{Liu25,Liu26}.
Thus our definition extends the relation between Nakano and Griffiths semi-positivity for smooth Hermitian metrics.
By Theorem \ref{thm:global} and Corollary \ref{cor:global-nakano}, although only local optimal $L^2$-estimates enter Definition \ref{def:nakano}, we obtain global monotone equisingular approximations on compact complex manifolds and global optimal $L^2$-estimates on arbitrary complex manifolds.
In particular, we obtain Nakano semi-positivity in the sense of approximations \cite[Definition~2.4]{IM26}.
In view of these relations and the existence of monotone equisingular approximations, we adopt Definition~\ref{def:nakano} and propose its use in the study of Nakano semi-positivity for singular Hermitian metrics.

This notion of Nakano semi-positivity arises naturally in geometry.
For a pseudo-effective line bundle $(L,h_L)$ and a proper \kah fibration $f:X\longrightarrow Y$, the canonical metric on the direct image sheaf $f_*(K_{X/Y}\otimes L\otimes\scr{I}(h_L))$ is the $L^2$-metric and is Nakano semi-positive \cite{IMW24}.
For the higher direct images $R^qf_*(K_{X/Y}\otimes L\otimes\scr{I}(h_L))$, see the results on singular Hodge metrics and Nakano semi-positivity in \cite{Wat26b,MQZZ26}.

We denote the Chern curvature of a smooth metric $H$ by $i\Theta_{E,H}=i\sum_{j,k}\Theta_{j\bar k}\,dz_j\wedge d\bar z_k$.
Writing $H_j=\partial_j H$ and $H_{j\bar k}=\partial_{\bar k}H_j$, we express the curvature coefficients and the corresponding matrices with the fiber index lowered as
\[
  \Theta_{j\bar k}=-\partial_{\bar k}(H^{-1}H_j),\qquad \theta_{j\bar k}(H):=H\Theta_{j\bar k} =-H_{j\bar k}+H_{\bar k}H^{-1}H_j.
\]
For $v=(v_1,\ldots,v_n)$, we write the associated quadratic form as
\[
  R_H[v]=\sum_{j,k=1}^n \langle\Theta_{j\bar k}v_j,v_k\rangle_H \;=\sum_{j,k=1}^n {}^{t}\,\overline{v_k}\,\theta_{j\bar k}(H)v_j.
\]
The notation $i\Theta_{E,H}\ge_{\Nak}0$ means that $R_H[v]\ge0$ for all $v$, whereas $i\Theta_{E,H}\ge_{\Gri}0$ requires this inequality for tuples of the form $v_j=\xi_j v_0$.

\subsection{Representatives of dual metrics and exceptional sets}
\begin{notation}
  We use column vectors and denote the conjugate transpose of a matrix $A$ by $A^*:={}^{t}\overline A$. For a Hermitian metric $h$, however, $h^*:={}^{t}h^{-1}$ denotes the dual metric.
  In a local holomorphic frame and its dual frame, the norms of $v\in E$ and $u\in E^*$ are written as $|v|_h^2={}^{t}\overline v hv,\quad |u|_{h^*}^2={}^{t}\overline u h^*u$.
  The natural pairing is $u(v)={}^{t}u v$. We use the same convention for other metrics, including $H,Q$.
  In local coordinates, $|\cdot|$ denotes the Euclidean norm and $B(z,r)$ the open ball with center $z$ and radius $r$.
  We write $\bb{B}^n=B(0,1)$ and denote Lebesgue measure by $\dV$.
  We put $\partial_j=\partial/\partial z_j$ and $\partial_{\bar j}=\partial/\partial\bar z_j$.
  Superscripts indicate the variable of differentiation, as in $\partial^z$.
  The constants $C,c>0$ may vary from line to line.
  We normalize a nonnegative radial function $\rho\in C_c^\infty(\bb{B}^n)$ by $\int\rho\dV=1$ and put $\rho_\varepsilon(w)=\varepsilon^{-2n}\rho(w/\varepsilon)$ and $h^*_\varepsilon:={h^*}\ast\rho_\varepsilon$.
  For $\xi\in\bb{C}^n$, put $\partial_\xi:=\sum_{j=1}^n\xi_j\partial/\partial z_j$, $\partial_{\bar\xi}:=\overline{\partial_\xi}$ and $\Delta=4\sum_{j=1}^n\partial_j\partial_{\bar j}$.
  We evaluate the Hermitian form associated with the $(1,1)$-form $\idd\varphi$ on $\xi\in T_X^{1,0}$ by writing
  \[ (\idd\varphi)(\xi):=\sum_{p,q=1}^n\frac{\partial^2\varphi}{\partial z_p\partial\bar z_q}\xi_p\overline{\xi_q}. \]
  For matrix-valued functions we use this notation entrywise. If $\varphi$ is plurisubharmonic or quasi-plurisubharmonic, the same notation denotes the measure corresponding to $(\idd\varphi)(\xi)\dV$ in the smooth case.
  Here $\nabla$ denotes the ordinary gradient in local real coordinates, interpreted weakly. For a matrix-valued function $A=(a_{jk})$, put $|\nabla A|^2:=\sum_{j,k}|\nabla a_{jk}|^2$.
  We order Hermitian matrices as quadratic forms, i.e., $P_1\le P_2$ means that $P_2-P_1$ is positive semi-definite.
  For a smooth function $F$ of a positive definite Hermitian matrix $P$, we write its real differential in a Hermitian direction $A$ as
  \[ d_PF[A]:=\left.\frac{d}{dt}F(P+tA)\right|_{t=0}\qquad(t\in\mathbb R), \]
  with the other variables fixed. We write $d_PF\le0$ if $A\ge0$ implies $d_PF[A]\le0$.
  The constant $\mathcal C_m$ may depend on $m$ and the fixed metrics, coordinate neighborhoods and generators, but is independent of the radius and center.
  Constants such as $\mathcal C_{m,N}$ may also depend on the indicated parameters.
  Their values may change from line to line.
  Fix a holomorphic frame and denote by $I$ the identity matrix of size $r$. Write $\psi=\log\det h^*$ and $Z_m=V(\scr{I}(m\psi))$.
  In the local construction, let $F_m=(F_{m,1},\ldots,F_{m,\ell_m})$ be a finite system of generators of $\scr{I}(m\psi)$ and put $\lambda_m:=|F_m|$ (see \refsec{sec:generators}).

  \noindent\textbf{Local Nakano approximation (Section~4).} For the variable radius we write $\rho=t\lambda_m^N,\ \sigma=\log\rho^2$ ($t>0,\ N\in\mathbb N$) and $\sigma_\xi=\partial_\xi\sigma$.
  We choose a holomorphic function $\varrho$ such that $|\varrho|$ agrees with $\rho$ to first order at the given point.
  For an independent radius $s>0$, write $\sigma=\log s^2$.
  The kernels $\kappa_\alpha,k_\alpha$ are defined in \refsec{sec:berg}.
  We describe the variation of the ellipsoid and the direction of differentiation by $\mathcal V_\xi:=(\partial_\xi P)P^{-1}$, $D_\xi:=\xi+\mathcal V_\xi w$ and $w=y-z$, abbreviated to $D=D_\xi$.
  Here $P$ is a smooth positive definite Hermitian matrix.

  \noindent\textbf{Global approximation (Section~5).} A global function locally comparable to $|F_m|$ will be denoted by $\widetilde{\lambda}_m$.
  We abbreviate $\widetilde{\lambda}:=\widetilde{\lambda}_m$ (see Lemma~\ref{lem:radius-global}) and put $s=t\widetilde{\lambda}_m^N$ and $\sigma=\log s^2$.
  Here $\gamma$ is the local matrix of the Hermitian form $\omega$ on the base.
\end{notation}

If $h$ is Griffiths semi-positive, then for any constant dual vector $u$, the function $|u|_{h^*}^2$ is plurisubharmonic and ${h^*}$ is locally bounded.
As $\varepsilon\downarrow0$, the matrices $h^*_\varepsilon$ decrease.
We take their limit as the representative of ${h^*}$.
Since each $h^*_\varepsilon$ is Griffiths semi-negative, both functions
\[ (z,u)\longmapsto\log|u|_{{h^*}(z)}^2,\qquad z\longmapsto\psi(z)=\log\det {h^*}(z) \]
are plurisubharmonic (see \cite[Proposition~1.1]{Rau15}). Under a holomorphic change of frame, the plurisubharmonic representatives in each holomorphic dual direction agree almost everywhere and hence everywhere.
At points where ${h^*}$ degenerates, we interpret the norm by $|v|_h^2=\sup_{u\ne0}|{}^{t}u v|^2/|u|_{h^*}^2$.
We put $0/0=0$ and interpret a positive number divided by zero as $+\infty$. Bounding the product of the remaining eigenvalues from above gives locally $ce^\psi I\le {h^*}\le CI$ and $c I\le h\le Ce^{-\psi}I$ a.e.

The stalk $\scr{I}(m\psi)_x$ consists of the holomorphic germs $g$ for which $|g|^2e^{-2m\psi}$ is locally integrable.
Since $\psi$ changes by a pluriharmonic function under changes of frame, this sheaf and $Z_m$ are globally defined.
By coherence and Skoda's integrability theorem, $Z_m$ is a closed analytic subset containing no connected component, and $Z_m\subseteq Z_{m+1}$ \cite{Dem12,Sko72}.
We normalize Lelong numbers by $\nu(\log|z|,0)=1$.
We also have the equality of the positive Lelong number loci $\bigcup_{m\in\mathbb N}Z_m=E_+(\psi):=\big\{x\in X:\nu(\psi,x)>0\big\}$ (see \cite[Proposition~3.11]{Wat24})

\subsection{Preliminary lemmas}
\begin{lemma}[Differential estimates for dual metrics]\label{lem:dual-energy}
  Assume that $h$ is Griffiths semi-positive and write $h^*={}^{t}h^{-1}$ and $\tau:=\tr h^*$ in a local holomorphic frame. Then
  \[
    {h^*}\in W^{1,2}_{\loc},\qquad (h^*)^{-1/2}\partial h^*,\ (\dbar h^*)(h^*)^{-1/2}\in L^2_{\loc},\qquad |\partial_\xi {h^*}|^2\dV\le C (\idd\tau)(\xi).
  \]
  The last inequality holds in the sense of Hermitian form-valued measures. The constant $C$ can be chosen on each relatively compact coordinate neighborhood.
\end{lemma}
\begin{proof}
  Take concentric coordinate balls $V\Subset W$ and rescale the metric to have ${h^*}\le I$ near $\overline W$.
  Put $\tau_\varepsilon:=\tr h^*_\varepsilon$. The local curvature formula for the Griffiths semi-negative metric $h^*_\varepsilon$ (see \cite[(2.3) and proof of Proposition~1.2]{Rau15}) gives $(\partial_{\bar\xi}h^*_\varepsilon)(h^*_\varepsilon)^{-1}(\partial_\xi h^*_\varepsilon) \le (\idd h^*_\varepsilon)(\xi)$.
  Indeed, at a given point choose a holomorphic dual section $u$ satisfying $u(z)=a,\quad \partial_\xi u(z)=-(h^*_\varepsilon)^{-1}(\partial_\xi h^*_\varepsilon)a$ and expand $(\idd(u^*h^*_\varepsilon u))(\xi)(z)\ge0$ for arbitrary $a$.
  Using $h^*_\varepsilon\le I$ and taking traces, we obtain
  $|\partial_\xi h^*_\varepsilon|^2\le \tr\big((\partial_\xi h^*_\varepsilon)^*(h^*_\varepsilon)^{-1}(\partial_\xi h^*_\varepsilon)\big) \le (\idd\tau_\varepsilon)(\xi)$.
  In particular, $|\nabla h^*_\varepsilon|^2\le C\Delta\tau_\varepsilon$. Choose a nonnegative cutoff function $\chi\in C_c^\infty(W)$ satisfying $1$ on $V$.
  Integrating the trace estimate in the coordinate directions gives
  \[
    \int_V|(h^*_\varepsilon)^{-1/2}\partial h^*_\varepsilon|^2\dV +\int_V|\nabla h^*_\varepsilon|^2\dV\le C\int_W\tau_\varepsilon\Delta\chi\dV\le C'.
  \]
  Thus $h^*\in W^{1,2}_{\loc}$. By the approximation property of convolution,
  \[ h^*_\varepsilon\longrightarrow h^*\quad\text{strongly in }W^{1,2}_{\loc}. \]
  Passing to a subsequence and applying Fatou's lemma gives $(h^*)^{-1/2}\partial h^*\in L^2_{\loc}$.
  Taking conjugate transposes gives the estimate for $(\dbar h^*)(h^*)^{-1/2}$. For fixed $\xi$, the functions $|\partial_\xi h^*_\varepsilon|^2$ converge in local $L^1$ and $(\idd\tau_\varepsilon)(\xi)$ converges in the sense of distributions.
  This proves the measure inequality in every constant direction.
  Comparing the densities of the coefficients with respect to a common dominating measure for a countable dense family of directions, we obtain the assertion for variable directions by continuity.
\end{proof}

\begin{lemma}[Plurisubharmonicity of holomorphically varying averages]\label{lem:holomorphic-average}
  Let $h$ be a Griffiths semi-positive singular Hermitian metric on $\Omega\subset\bb{C}^n$ and put $h^*={}^{t}h^{-1}$ in a fixed holomorphic frame.
  Let $D$ be a complex manifold, $K\subset\bb{C}^n$ a compact set and $\mu$ a finite nonnegative measure on $K$.
  Let $z:D\longrightarrow\Omega$ and $B:D\longrightarrow M_{n\times n}(\bb{C})$ be holomorphic maps and $v$ a holomorphic column vector on $D$.
  Assume that for any $(\zeta,w)\in D\times K$ we have $z(\zeta)+B(\zeta)w\in\Omega$. Then
  \[
    \zeta\longmapsto \log\int_K |v(\zeta)|_{{h^*}(z(\zeta)+B(\zeta)w)}^2\,d\mu(w)
  \]
  is plurisubharmonic, possibly identically $-\infty$.
\end{lemma}
\begin{proof}
  For fixed $w\in K$, the map $\zeta\longmapsto (z(\zeta)+B(\zeta)w,v(\zeta))$ is holomorphic. Hence $\zeta\longmapsto \log|v(\zeta)|_{h^*(z(\zeta)+B(\zeta)w)}^2$ is plurisubharmonic by Griffiths semi-positivity.
  The integrand is upper semicontinuous in $(\zeta,w)$ and locally uniformly bounded above. Applying the result on integrals of log-subharmonic functions \cite[Proposition~3.1]{Mate15} on each holomorphic disc proves the assertion.
\end{proof}

\begin{lemma}[Monotonicity in the matrix variable]\label{lem:matrix-monotonicity}
  Let $0<R\le+\infty$ and put
  \[
    \mathcal P_R:=\{P=P^*>0\mid P<R^2I\},\qquad \mathcal B_R:=\{B\in\mathrm{GL}(n,\bb{C})\mid BB^*\in\mathcal P_R\},
  \]
  with no upper bound if $R=+\infty$.
  Let $H$ be a smooth function on $\mathcal P_R$ with values in the positive definite Hermitian matrices. Assume that for any nonzero constant dual vector $u$, $B\longmapsto\log|u|_{H(BB^*)^*}^2$ is plurisubharmonic on $B_R$.
  Assume also that for any $P_0\in\mathcal P_R$ there exists $c_{P_0}>0$ satisfying $H(P)\ge c_{P_0}I, (0<P\le P_0)$. Then
  \[
    d_PH[T]\le0\quad(T\ge0),\qquad P_1\le P_2\quad\Longrightarrow\quad H(P_1)\ge H(P_2) \quad(P_1,P_2\in\mathcal P_R).
  \]
\end{lemma}
\begin{proof}
  For $P=BB^*\in\mathcal P_R$ and $T=T^*\ge0$, put $A=\tfrac12B^{-1}T(B^*)^{-1}$, $B(\tau)=Be^{\tau A}$, $P(t)=Be^{2tA}B^*$ and $t=\operatorname{Re}\tau$.
  Since $A\ge0$, we have $P(t)\le P$ for $t\le0$, and $P'(0)=T$.
  For $u\ne0$, put $F_u(t)=\log|u|_{H(P(t))^*}^2$. Then $F_u''(t)=4\partial_\tau\partial_{\bar\tau}F_u(\operatorname{Re}\tau)\ge0$ for $t<\epsilon$ with some $\epsilon>0$.
  For $t\le0$ we have $F_u(t)\le\log(c_P^{-1}|u|^2)$. Hence $F_u$ is nondecreasing and convex. Indeed, for any $t_0<\epsilon$ we have $F_u'(t_0)\ge(F_u(t_0)-F_u(t))/(t_0-t)$ for $t<t_0$.
  Letting $t\to-\infty$ gives $F_u'(t_0)\ge0$.
  Thus $u^*d_P(H^*)[T]u=|u|_{H(P)^*}^2F'_u(0)\ge0$. Taking transposes, we obtain
  \[
    0\le d_P(H^{-1})[T]=-H^{-1}d_PH[T]H^{-1}, \qquad d_PH[T]\le0 .
  \]

  Finally, for $P_1\le P_2$ put $P_t=(1-t)P_1+tP_2\in\mathcal P_R$. Then
  \[ H(P_2)-H(P_1)=\int_0^1 d_PH(P_t)[P_2-P_1]\,dt\le0.\]

  \vspace{-4mm}
\end{proof}

\begin{lemma}[Local averages and maximal functions]\label{lem:maximal-average}
  Let $U\Subset V\subset\bb{C}^n$ and ${h^*}\in W^{1,2}(V)$, and fix $0<R_0<\dist(U,\partial V)$. The function
  \[ M_{h^*}(z):=\sup_{0<r\le R_0}\ravg{B(z,r)}|\nabla {h^*}(y)|\dV_y \]
  is the local Hardy--Littlewood maximal function of $|\nabla {h^*}|$ and satisfies $M_{h^*}\!\in L^2(U)$. For almost every $z\in\! U$ and any $0<\!R'\le\! R_0$, we have $\displaystyle \ravg{B(z,R')}\!\!\!|{h^*}(y)-{h^*}(z)|\dV_y\le CR'M_{h^*}(z).$ 

  In particular, if a radially nonincreasing kernel supported in $B(0,R')$ with uniformly bounded mass dominates a positive measure $\mu_z$ after translation of the kernel to $z$, then
  \[ \int |{h^*}(y)-{h^*}(z)|\,d\mu_z(y)\le CR'M_{h^*}(z). \]
\end{lemma}
\begin{proof}
  Extending $|\nabla {h^*}|$ by zero outside $V$, we obtain $M_{h^*}\in L^2(U)$ by the Hardy--Littlewood maximal theorem \cite{Ste70}.
  Let $z$ be a Lebesgue point of ${h^*}$. For $0<R'\le R_0$ put $B_k:=B(z,2^{-k}R')$ and $h^*_B:=|B|^{-1}\int_B {h^*}\dV$.
  By $|B_k|/|B_{k+1}|=2^{2n}$ and the Poincar\'e inequality,
  \[
    |h^*_{B_{k+1}}-h^*_{B_k}|\le\frac{2^{2n}}{|B_k|}\int_{B_k}|{h^*}-h^*_{B_k}|\dV \le C2^{-k}R'M_{h^*}(z).
  \]
  Since $h^*_{B_k}\longrightarrow {h^*}(z)$, summation over $k\ge0$ gives $|h^*_{B_0}-{h^*}(z)|\le CR'M_{h^*}(z)$.
  Applying the Poincar\'e inequality again on $B_0$ yields
  \[
    \frac1{|B_0|}\int_{B_0}|{h^*}(y)-{h^*}(z)|\dV_y \le \frac1{|B_0|}\int_{B_0}|{h^*}-h^*_{B_0}|\dV+|h^*_{B_0}-{h^*}(z)|\le CR'M_{h^*}(z).
  \]
  For the last estimate, express the dominating kernel as an integral of characteristic functions of its superlevel balls and apply the preceding estimate on each ball.
\end{proof}

\begin{lemma}[Normalization of norms of generators]\label{lem:normalize-generators}
  On a neighborhood of a compact set $K$, consider a sequence of coherent ideal sheaves $\mathcal J_{m+1}\subseteq\mathcal J_m$.
  For each $m$, assume that a nonnegative continuous function $\eta_m$ and a finite system of local generators of $\mathcal J_m$, denoted by $F_m$, satisfy $\eta_m\asymp_m|F_m|$ locally, with positive comparison constants depending on $m$.
  Then we can choose positive constants $c_m$ such that $0\le c_{m+1}\eta_{m+1}\le c_m\eta_m\le1$ on $K$.
\end{lemma}
\begin{proof}
  Locally the generators satisfy $F_{m+1}=A_mF_m$ for a holomorphic matrix $A_m$. Taking a finite covering, we use $\sup_K \eta_1<\infty$ and $\eta_{m+1}\le \mathcal{C}_m|F_{m+1}|\le \mathcal{C}_m'|F_m|\le \mathcal{C}_m''\eta_m$ to choose $c_m$ inductively.
\end{proof}

\begin{lemma}[Variable radii and weighted integrability]\label{lem:weighted-ball}
  Let $U\Subset V\subset\bb{C}^n$ and assume that $0\le \eta\le1$ is locally Lipschitz on $V$. If $\eta^2 F^p\in L^1(V)$ ($F\ge0$, $p\ge1$), we can choose $c>0$ sufficiently small that for $z\in U$ and $\eta(z)>0$ we have
  \[
      B_z=B(z,c\eta(z))\Subset V,\quad \eta(y)\ge\frac12\eta(z)\quad(y\in B_z), \quad
      \int_{B_z} F^p\dV\le 4\eta(z)^{-2}\int_V \eta^2F^p\dV .
  \]
\end{lemma}
\begin{proof}
  On a fixed neighborhood of $\overline U$, let the Lipschitz constant of $\eta$ be $L$. Then $\eta(y)\ge \eta(z)-L|y-z|\ge (1-cL)\eta(z)\ge\tfrac12\eta(z)$, which gives the integral estimate.
\end{proof}

\begin{lemma}[Divergence formula for kernels and integration by parts]\label{lem:transport-parts}
  Assume that a kernel $k=k(z,y)$ and a complex direction $D=D(z,y)$ satisfy
  \[
    \partial_\xi^z k=-\operatorname{div}_y(kD),\qquad \operatorname{div}_y V:=\sum_q\partial_{y_q}V_q,
  \]
  where $\partial_D^y=\sum_qD_q\partial_{y_q}$. For any function $F=F(z,y)$ for which the boundary terms vanish, we have
  \[
    \partial_\xi^z\int Fk\dV_y =\int(\partial_\xi^z+\partial_D^y)F\,k\dV_y.
  \]
  We assume that the relevant derivatives and integrals exist and that differentiation under the integral sign is justified.
  Weak derivatives are allowed.
  The divergence identity is invariant under holomorphic changes of coordinates with the corresponding transformations of the density and direction.

  In particular, if $k>0$, $q=c(z)k$ and $c(z)>0$, then $q\partial_\xi^z\log k=-\operatorname{div}_y(qD)$.
  Let $f,g$ and $\ell$ be holomorphic sections and $\chi$ a smooth function of compact support.
  Assume that $h\in W^{1,1}$ near $\supp\chi$.
  Provided the integrals are finite, we have
  \[
    \begin{gathered}
      \int g^*h(f\partial_\xi^z\log k-\ell)q\dV=\int\chi g^*(\partial_Dh)f q\dV+\int g^*h\mathcal R q\dV,\\
      \mathcal R=\chi(\partial_Df-\ell)+(\partial_D\chi)f +(1-\chi)(f\partial_\xi^z\log k-\ell).
    \end{gathered}
  \]
\end{lemma}
\begin{proof}
  The divergence identity and integration by parts \cite[Chapter I, (2.6)]{CADG} yield
  \[
    \partial_\xi^z\int Fk\dV_y =\int\bigl((\partial_\xi^z F)k-F\operatorname{div}_y(kD)\bigr)\dV_y =\int(\partial_\xi^z+\partial_D^y)F\,k\dV_y .
  \]
  In particular, for any test function $\phi\in C_c^\infty$ we have $\int\phi\partial_\xi^zk\dV_y=\int(\partial_D^y\phi)k\dV_y$.
  Writing $\iota_D$ for interior multiplication, we have $d_y\iota_D(k\,\dV_y)=\operatorname{div}_y(kD)\,\dV_y$.
  Invariance under holomorphic coordinate changes therefore results from the commutation of pushforward of currents with exterior differentiation \cite[Chapter~I, Theorem~2.14(b)]{CADG}.
  Finally, by $\partial^y g^*=0$ and $q\partial_\xi^z\log k=-\operatorname{div}_y(qD)$,
  \[
    \int\chi g^*hf\partial_\xi^z\log k\,q\dV_y =\int g^*\partial_D^y(\chi hf)q\dV_y .
  \]
  Differentiating the product and combining the terms outside the cutoff with the term involving $-\ell$ gives the formula.
\end{proof}

\begin{lemma}[Extension of dual metrics across analytic sets]\label{lem:dual-extension}
  Let $h$ be Griffiths semi-positive, $h^*={}^{t}h^{-1}$ the plurisubharmonic representative of its dual metric and $Z$ a proper analytic subset.
  On $X\setminus Z$ let $H$ be a smooth positive definite dual metric satisfying $H\ge {h^*}$ almost everywhere.
  Assume that for any local holomorphic dual section $u$, the function $\log|u|_H^2$ is quasi-plurisubharmonic outside $Z$, becomes plurisubharmonic locally upon addition of a common smooth function, and satisfies
  \[ \limsup_{z\to x,\ z\notin Z}|u(z)|_H^2\le |u(x)|_{h^*}^2\qquad(x\in Z). \]
  Then defining $H|_Z={h^*}|_Z$ gives the quasi-plurisubharmonic extensions of all the functions $\log|u|_H^2$.
\end{lemma}
\begin{proof}
  By the choice of the plurisubharmonic representative and smoothness, $|u|_{h^*}^2\le |u|_H^2$ holds at every point of $X\setminus Z$.
  Since the value of a plurisubharmonic function equals its upper limit off any null set, we have $|u(x)|_{h^*}^2\le\limsup_{z\to x,\ z\notin Z}|u(z)|_H^2\le |u(x)|_{h^*}^2$.
  Apply the extension theorem for plurisubharmonic functions \cite[Chapter~I, Theorem~5.24]{CADG} to the locally bounded above logarithms after adding the smooth function.
\end{proof}

\section{Equisingular approximation preserving Griffiths semi-positivity}\label{sec:griffiths}
In Sections~3 and~4, let $\Omega\subset\bb{C}^n$ be a domain and let $E=\Omega\times\bb{C}^r$. We use the same notation for $Z_m$ and its restrictions.
\subsection{Local averages and multiplier ideal sheaves}\label{sec:generators}

\begin{setup}\label{setting}
  Let $h$ be Griffiths semi-positive and fix concentric balls $U\Subset V\Subset W\Subset\Omega$. Since the diagonal entries of ${h^*}$ have nonnegative plurisubharmonic representatives, ${h^*}$ is locally bounded.
  Rescaling $h$, we may assume the following inequalities near $\overline W$.
  \[ e^\psi I\le {h^*}\le I,\qquad I\le h\le e^{-\psi}I,\qquad \psi=\log\det h^*\le0 . \]
  Indeed, if all eigenvalues of ${h^*}$ are at most one, their product is at most the smallest eigenvalue.
  This normalization leaves the ideal sheaves unchanged.
  We adjust $\delta_m$ by the same factor when returning to the original metric.
  By Lemma~\ref{lem:dual-energy}, we have ${h^*}\in W^{1,2}(V)$.
  We take $0<R=R_0<\dist(U,\partial V)$ and use the function in Lemma~\ref{lem:maximal-average} denoted by $M_{h^*}$.
\end{setup}

\lead{Normalization of the generators}
By coherence of the multiplier ideal sheaf and Cartan's Theorem~A on a ball containing $\overline W$ and relatively compact in $\Omega$, we can choose, near $\overline W$, a finite system of generators of $\scr{I}(m\psi)$ denoted by $F_m=(F_{m,1},\ldots,F_{m,\ell_m})$ (see \cite{Dem12}).
Put $\lambda_m=|F_m|$. Applying Lemma~\ref{lem:normalize-generators} with $K=\overline W$ and $\mathcal J_m=\scr{I}(m\psi)$ and rescaling the generators, we obtain
\[
  0\le\lambda_{m+1}\le\lambda_m\le1,\qquad \int_W \lambda_m^2e^{-2m\psi}\dV<+\infty.
\]
\subsection{Equisingularity and Lelong numbers}
A weighted estimate for the difference of the dual metrics controls the growth of the inverses as follows.

\begin{lemma}[Differences of dual metrics and equisingularity]\label{lem:diff}
  On $U$ let $h,H$ be singular Hermitian metrics on a holomorphic vector bundle. With respect to a fixed smooth Hermitian metric and volume form $dV$, assume that $0<H\le h\le Ce^{-\psi}I$ and $\psi\le0$ almost everywhere.
  We measure operator norms using the fixed metric and its tensor powers.
  Put $h^*={}^{t}h^{-1}$ and $H^*={}^{t}H^{-1}$ and assume that
  \[ \Delta_m(H):=\int_U e^{-m\psi}\|H^*-{h^*}\|\dV<+\infty. \]
  Then for any integer $1\le q\le m-1$ we have
  \[
    \int_U\|h^{\otimes q}-H^{\otimes q}\|\dV\le q C^{q+1}\Delta_m(H), \quad \scr{E}(H^{\otimes q})=\scr{E}(h^{\otimes q}),\quad \scr{E}(S^q H)=\scr{E}(S^q h).
  \]
  In particular, in Setup~\ref{setting}, taking $q=1$ gives $\int_U\|h-H\|\dV\le\Delta_m(H)$.
\end{lemma}
\begin{proof}
  The identity $h-H=h\,{}^{t}(H^*-h^*)H$ gives
  \begin{align*}
    h^{\otimes q}-H^{\otimes q}&=\sum_{j=0}^{q-1}H^{\otimes j}\otimes(h-H)\otimes h^{\otimes(q-1-j)}\ge0,\\
    \|h^{\otimes q}-H^{\otimes q}\|
    &\le q C^{q+1}e^{-(q+1)\psi}\|H^*-{h^*}\|
    \le q C^{q+1}e^{-m\psi}\|H^*-{h^*}\|.
  \end{align*}
  Hence for a local holomorphic section $f$ and $W'\Subset U$ we have
  \[
    0\le\int_{W'}(|f|_{h^{\otimes q}}^2-|f|_{H^{\otimes q}}^2)\dV \le \sup_{W'}|f|^2\,q C^{q+1}\Delta_m(H).
  \]
  The same estimate holds on restriction to symmetric tensors.
\end{proof}

We shall also use the following lemma in the global construction. Here $h_j^*$ denotes the matrix of ${h^*}$ in the $j$-th holomorphic frame and $u_j$ the expression of a dual section $u$ in the corresponding dual frame.
\begin{lemma}\label{lem:lelong}
  Let $m\ge n+1$. Assume that $H$ is smooth and positive definite on $U\setminus Z_m$ and that for any local holomorphic dual section $u$ the function $\log|u|_{H^*}^2$ admits a quasi-plurisubharmonic extension.
  Choose finitely many holomorphic frames near each point and assume that on $z\notin Z_m$ we have
  \[
    |u(z)|_{h^*(z)}^2 \le |u(z)|_{H^*}^2\le \mathcal{C}_m\max_j \sup_{y\in B_z}|u_j(z)|_{h_j^*(y)}^2.
  \]
  Here $B_z=B(z,s(z))$ and $0<s(z)\le \mathcal{C}_m|F_m(z)|^2$. It suffices to assume the upper bound near $Z_m$.
  Then, taking $h_m=H$, we obtain Theorem~\ref{thm:griffiths} \textup{(c)}.
\end{lemma}

\begin{proof}
  Fix $x\in U$ and put $\ell=\min_j\ord_xF_{m,j}$ and $\nu_0=\nu(\psi,x)$. At least one generator vanishes to order exactly $\ell$.
  Hence $\scr{I}(m\psi)_x\not\subseteq\mathfrak m_x^{\ell+1} .$ If $m\nu_0\ge n+\ell$, Skoda's theorem \cite[Lemma~5.6(b)]{Dem12} would give this inclusion.
  Thus $m\nu_0<n+\ell$.

  For a nonzero germ $u$ of a section of $E^\ast$, let $k=\ord_xu$ be the minimum of the vanishing orders of its components and put $\varphi=\log|u|_{h^\ast}^2$ and $\varphi_H=\log|u|_{H^\ast}^2$.
  The eigenvalue bound $ce^\psi I\le {h^*}\le CI$ and the assumed comparison of dual norms give
  \[
    2k\le\nu(\varphi,x)\le 2k+\nu_0,\qquad \nu(\varphi_H,x)\le\nu(\varphi,x).
  \]
  If $x\notin Z_m$, then $\ell=0$ and $\nu(\varphi_H,x)=2k$. The assertion thus results from $m\nu(\psi,x)\le\ell+n$.

  Suppose that $x\in Z_m$. Then $\ell\ge1$ and $\nu_0\le(\ell+n)/m\le\ell$. Put $r_x=|z-x|$. Since $s(z)=O(r_x^{2\ell})$, for sufficiently small $r_x$ we have $B_z\subset B(x,2r_x)$.
  Taylor expansion in each frame gives on $B_z$ the bound $|u(y)-u(z)|\le Cr_x^{k-1+2\ell}$.
  For $k=0$, use local boundedness of the derivatives. Substituting $u(z)=u(y)+(u(z)-u(y))$ into the upper bound in the hypothesis gives
  $e^{\varphi_H(z)}\le C\Big(\sup_{B(x,2r_x)}e^\varphi+r_x^{2k-2+4\ell}\Big)$.

  By the characterization of Lelong numbers in terms of logarithmic growth, for any $c<\nu(\varphi,x)$ we have $\varphi(y)\le c\log|y-x|+O(1)$.
  If $c\ge0$, the estimate on the ball on the right gives $\sup_{B(x,2r_x)} e^\varphi=O(r_x^c)$.
  For $c<0$ the same conclusion holds by local boundedness from above.
  Since $2k-2+4\ell\ge2k+\nu_0\ge\nu(\varphi,x)$, the second term is also $O(r_x^c)$. Thus $\varphi_H(z)\le c\log|z-x|+O(1).$ The quasi-plurisubharmonic extension is given by the upper limit from the complement of $Z_m$, and the estimate extends across $Z_m$.
  The comparison theorem for Lelong numbers gives $\nu(\varphi_H,x)\ge c$. Letting $c\nearrow\nu(\varphi,x)$ yields $\nu(\varphi_H,x)\ge\nu(\varphi,x)$, which, together with the reverse inequality proved above, concludes the proof.
\end{proof}

\subsection{Averaging using norms of generators}
\begin{theorem}[Local approximation preserving Griffiths semi-positivity]\label{thm:griffiths}
  Let $h$ be a Griffiths semi-positive singular Hermitian metric on $E$. For any ball $U\Subset\Omega$ and any sequence of positive numbers $\delta_m$, there exist on $E|_U$ Griffiths semi-positive singular Hermitian metrics $h_m$ ($m\ge n+1$) with the following properties.
  \begin{enumerate}
    \item Each $h_m$ is smooth and positive definite on $U\setminus Z_m$, and $i\Theta_{E,h_m}\ge_{\Gri}0$.
    \item On $U$ we have $h_m\nearrow h$ almost everywhere, and the operator norm in a fixed holomorphic frame satisfies
    \[
      \int_U\|h-h_m\|\dV\le\delta_m,\qquad \scr{E}(h_m)=\scr{E}(h)|_U .
    \]
    \item For any $x\in U$ and any nonzero germ $u\in\cal{O}(E^\ast)_x$, we have
    \[
      0\le\nu(\log|u|_{h^\ast}^2,x)-\nu(\log|u|_{h_m^\ast}^2,x) \le \frac{n}{m}.
    \]
    The difference vanishes at every $x\in Z_m$.
  \end{enumerate}
\end{theorem}

Integrability of $\|h-h_m\|$ makes sense even when the entries of $h$ are not locally integrable. Local integrability of the difference of the squared norms of each holomorphic section gives $\scr{E}(h_m)=\scr{E}(h)|_U$.
Choosing the radius $\tau_m|F_m|^2$ allows us to reduce the construction to a family of radii given by absolute values of holomorphic functions.

\begin{proof}
  Take a nonnegative radial function $\eta\in C_c^\infty(\bb{B}^n)$ of integral one and put $d\mu=\eta\,dV$.
  For $0<\tau_m<R$ define
  \[
    s_m(z)=\tau_m\lambda_m(z)^2,\qquad (h_m^{\Gr})^*(z)=\int_{\bb{B}^n}{h^*}(z+s_m(z)w)\,d\mu(w),\qquad h_m^{\Gr}:=(h_m^{\Gr})^{**}.
  \]
  On $Z_m$ the dual matrix $(h_m^{\Gr})^*$ coincides with $h^*$. Outside $Z_m$, writing the kernel as $s_m^{-2n}\eta((y-z)/s_m)$ shows that the matrix is smooth and positive definite.
  For any constant dual vector $u$, the spherical mean of $|u|_{h^*}^2$, namely $\frac{1}{|\mathbb S^{2n-1}|}\int_{\mathbb S^{2n-1}}|u|_{h^*(z+r\omega)}^2\,dS_\omega$, is nondecreasing in the radius $r$ and tends to the value at the center as the radius tends to zero.
  Integrating in the radial variable and using $\lambda_{m+1}\le\lambda_m$, we obtain for $\tau_m\downarrow0$ the pointwise relation $(h_m^{\Gr})^*\searrow {h^*}$.
  Hence $h_m^{\Gr}\nearrow h$ almost everywhere.

  To prove Griffiths semi-positivity, fix a local holomorphic dual section $u$. For $\upsilon\in\bb{C}^{\ell_m}$ satisfying $|\upsilon|\le1$ put
  \[
    p_\upsilon(z)=\tau_m\Big(\sum_j \upsilon_jF_{m,j}(z)\Big)^2,\qquad P_\upsilon(z)=\int_{\bb{B}^n}|u(z)|_{{h^*}(z+p_\upsilon(z)w)}^2\,d\mu(w).
  \]
  Applying Lemma~\ref{lem:holomorphic-average} to $B(z)=p_\upsilon(z)I$ shows that $\log P_\upsilon$ is plurisubharmonic.

  Fix $z$ and put $A_z(t)=\int_{\bb{B}^n}|u(z)|_{{h^*}(z+tw)}^2\,d\mu(w)$. If $p_\upsilon(z)=te^{i\theta}$, invariance under the rotation $w\mapsto e^{i\theta}w$ of the measure $\mu$ gives $P_\upsilon(z)=A_z(|p_\upsilon(z)|)$.
  The function $A_z(t)$ is a weighted integral of the spherical means of the plurisubharmonic function $y\mapsto |u(z)|_{{h^*}(y)}^2$ over spheres of radius $tr$ for $0\le r\le1$.
  It is nondecreasing in $t$.
  The Cauchy--Schwarz inequality gives $|p_\upsilon(z)|\le\tau_m|\upsilon|^2|F_m(z)|^2\le s_m(z)$.
  If $F_m(z)\ne0$, equality holds for $\upsilon=\overline{F_m(z)}/|F_m(z)|$. If $F_m(z)=0$, all radii vanish.
  Thus $\max_{|\upsilon|\le1}P_\upsilon(z)=A_z(s_m(z))=|u(z)|_{(h_m^{\Gr})^*(z)}^2$ and $\log |u|_{(h_m^{\Gr})^\ast}^2=\max_{|\upsilon|\le1}\log P_\upsilon$.
  Upper semicontinuity in $(z,\upsilon)$ by the reverse Fatou lemma and compactness of $\{|\upsilon|\le1\}$ imply that $\max_{|\upsilon|\le1}\log P_\upsilon$ is upper semicontinuous.
  The upper semicontinuous regularization of the supremum of a locally uniformly bounded above family of plurisubharmonic functions is plurisubharmonic (\cite[Chapter~I, Section~5]{CADG}).
  Here the supremum itself is upper semicontinuous, which proves Griffiths semi-positivity of $h_m^{\Gr}$.

  The support of the average and monotonicity give the hypotheses of Lemma~\ref{lem:lelong}. On the ball in $s_m$ the kernel is bounded by $Cs_m^{-2n}\mathbf{1}_{|w|\le s_m}$.
  Hence the estimate in Lemma~\ref{lem:maximal-average} gives
  \[
    \|(h_m^{\Gr})^*-{h^*}\|\le Cs_m M_{h^*},\qquad \Delta_m(h_m^{\Gr})\le C\tau_m\|M_{h^*}\|_{L^2(U)}\|\lambda_m^2e^{-m\psi}\|_{L^2(U)} .
  \]
  By $\lambda_m\le1$ and $\lambda_m e^{-m\psi}\in L^2(W)$, the coefficient on the right is finite. Choose $\tau_m\downarrow0$ to make the right-hand side at most $\delta_m$.
  We obtain (b) from Lemma~\ref{lem:diff} and (c) from $s_m=\tau_m|F_m|^2$ and Lemma~\ref{lem:lelong}.
\end{proof}

\subsection{Examples concerning the choice of approximation}
\begin{example}[Vanishing conditions and directional Bergman approximation]\label{ex:diag}
  This example explains the need for a variable radius in equisingular approximation by averaging. It also shows that applying Demailly's Bergman approximation in each dual direction need not yield a Hermitian metric.
  On the unit disc $\Delta$, take $h^*=\left(\begin{smallmatrix}1&0\\0&|z|^2\end{smallmatrix}\right)$. Then $\psi=\log|z|^2$ and $\scr{I}(m\psi)=(z^{2m})$.
  With $F_m=z^{2m}$ and $c_\eta=\int|w|^2d\mu(w)$, we obtain on a smaller disc
  \[
    (h_m^{\Gr})^*=\begin{pmatrix}1&0\\0&|z|^2+c_\eta\tau_m^2|z|^{8m}\end{pmatrix},\qquad \scr{E}(h_m^{\Gr})_0=\cal{O}_0\oplus z\cal{O}_0.
  \]
  For any fixed positive radius, the second diagonal entry becomes positive at the origin and the vanishing condition is lost.

  For each dual direction $u\ne0$, consider the exponential of the scalar Bergman approximation at the origin,
  \[ B_m(u)=\Bigl(\sup\Big\{|f(0)|^2\,\Big|\, f\in\cal{O}(\Delta),\ \int_\Delta|f|^2(|u|_{h^*}^2)^{-m}dA\le1\Big\}\Bigr)^{1/m}, \]
  where $dA$ is normalized area measure. Orthogonality of monomials and integrability give
  \[
    B_m(e_1)=1,\quad B_m(e_2)=0,\quad B_m(e_1\pm e_2)=\left(\int_\Delta(1+|z|^2)^{-m}dA\right)^{-1/m}>1 .
  \]
  Hence $B_m(e_1+e_2)+B_m(e_1-e_2)>2B_m(e_1)+2B_m(e_2)$. By the positive lower bounds for the weights and interior estimates, the norms of the evaluation maps are continuous.
  The parallelogram identity thus fails throughout a neighborhood of the origin, precluding representation by a single Hermitian form.
\end{example}

\begin{example}[Convolution of dual metrics and Nakano semi-positivity, cf. \cite{Kon25}]\label{ex:flat}
  Near the origin in $\bb{C}^2$ use the standard column vectors $e_j$ to define $R_j=e_je_1^*$, $A(z)=I+z_1R_1+z_2R_2$ and $h=(A^{-1})^*A^{-1}$.
  Since $\det A=1+z_1$, the metric $h$ is flat and we may take $F_m=1$.
  For a smooth radial probability kernel $\rho$ supported in $\bb{B}^2$, put $d\mu(w)=\rho(w)\dV_w$. For any fixed radius $\varepsilon>0$ for which the average is defined, put $\rho_\varepsilon(w)=\varepsilon^{-4}\rho(w/\varepsilon)$.
  Convolution of the dual metric gives
  \[ h_\varepsilon^*(z):=(h^*\ast\rho_\varepsilon)(z)=\int_{\bb{B}^2}h^*(z+\varepsilon w)\,d\mu(w)={}^{t}(AA^*)+\tau I,\quad \tau=\varepsilon^2\int_{\bb{B}^2}|w_1|^2\,d\mu(w)>0, \]
  by radial symmetry and $\sum_jR_jR_j^*=I$. Writing $h_\varepsilon=(AA^*+\tau I)^{-1}$ and $c=(1+\tau)^{-1}$, we obtain from the differential of the inverse matrix
  $\theta_{j\bar k}(h_\varepsilon)(0)=c^2(R_jR_k^*-cR_jR_k^*)=c^2(1-c)e_je_k^*$.
  Thus for $v_1=e_2$ and $v_2=-e_1$ we have $R_{h_\varepsilon}[v](0)=-2c^2(1-c)<0$. Nakano semi-positivity is lost for every positive radius.
\end{example}

See \cite[Example~4.4]{Hos17} for a singular metric whose usual approximations admit no uniform lower bound on the Nakano curvature, 
and \cite{LXYZ26} for its Nakano semi-positivity and the failure of several regularization procedures.
In Example~\ref{ex:flat}, even for a flat metric, the issue is the sign of the curvature at each stage.


\section{Equisingular approximation preserving Nakano semi-positivity}\label{sec:nak-proof}
As in the preceding section, let $E=\Omega\times\bb{C}^r$.
\begin{theorem}[Local approximation preserving Nakano semi-positivity]\label{thm:nakano}
  Let $h$ be a Nakano semi-positive singular Hermitian metric on $\Omega$. For any ball $U\Subset\Omega$ and sequence of positive numbers $\delta_m$, the conclusions of Theorem~\ref{thm:griffiths} \textup{(a)--(c)} hold on $U$ for Nakano semi-positive singular Hermitian metrics $h_m$ indexed by $m\ge8(2n+1)$.
  In addition, $i\Theta_{E,h_m}\ge_{\Nak}0$ on $U\setminus Z_m$.
\end{theorem}

As in Setup~\ref{setting} and \refsec{sec:generators}, fix concentric balls $U\Subset V\Subset W\Subset\Omega$ and choose near $\overline W$ a finite system of generators of $\scr{I}(m\psi)$ denoted by $F_m$.
Normalize them to satisfy $|F_{m+1}|\le |F_m|\le1$ on $W$.
Denote the approximating metrics in Theorem~\ref{thm:griffiths} and Theorem~\ref{thm:nakano} by $h_m^{\Gr}$ and $h_m^{\Nak}$, respectively.
We compare metrics as quadratic forms on each fiber.
\begin{theorem}[Comparison of two local approximations]\label{thm:comparison}
  Under the assumptions of Theorem~\ref{thm:nakano}, for any positive sequence $\gamma_m\downarrow0$, we can choose the two approximations using the same generators $F_m$ in such a way that
  \[
    e^{-\gamma_m|F_m|^2} h_m^{\Gr} \le h_m^{\Nak}\le h\qquad\text{a.e. on }U.
  \]
  Choosing $\gamma_m$ sufficiently small for each $m$, we may also require the metric on the left to satisfy, for the same $\delta_m$, the conclusions of Theorem~\ref{thm:griffiths}.
\end{theorem}
\subsection{Weighted Bergman spaces and evaluation maps}\label{sec:berg}
Under the assumptions of Theorem~\ref{thm:nakano} let $m\ge8(2n+1)$ and put $F_m=(F_{m,j})_{j=1}^{\ell_m}$ and $\lambda_m=|F_m|$.
Here $\|h\|$ denotes the operator norm in the fixed holomorphic frame.
The normalization of Setup~\ref{setting} gives $\|h\|\le e^{-\psi}$.
Since $\psi\le0$ and $16(2n+1)\le2m$, integrability of the generators yields
\[ \int_W\lambda_m^2\|h\|^{{16(2n+1)}}\dV\le\int_W\lambda_m^2e^{-2m\psi}\dV<\infty. \]
Thus wherever $\lambda_m>0$ we have $h\in L^{{16(2n+1)}}_{\loc}$.

\begin{lemma}\label{lem:weak}
  On any open set where ${h^*}\in W^{1,2}_{\loc}$ and $h={}^{t}(h^*)^{-1}\in L^4_{\loc}$, we have $h\in W^{1,1}_{\loc}$ and the weak derivatives satisfy $\partial h=-h{}^{t}(\partial h^*)h$.
\end{lemma}
\begin{proof}
  Put $h_\varepsilon=({}^{t}h^*+\varepsilon I)^{-1}$. The regularized inverse map has bounded differential on the positive semi-definite cone.
  The Sobolev chain rule gives $\partial h_\varepsilon=-h_\varepsilon{}^{t}(\partial h^*)h_\varepsilon$ and $|\nabla h_\varepsilon|\le C\|h\|^2|\nabla h^*|$.
  Indeed, $0<h_\varepsilon\le h$ and $h_\varepsilon\longrightarrow h$ a.e. The right-hand sides are locally integrable by $h\in L^4_{\loc}$, $\nabla {h^*}\in L^2_{\loc}$ and H\"older's inequality.
  Dominated convergence gives
  \[
    h_\varepsilon\longrightarrow h,\qquad \nabla h_\varepsilon\longrightarrow -h{}^{t}(\nabla h^*)h \quad\text{in }L^1_{\loc}.
  \]
  Closedness of weak differentiation in Sobolev spaces yields $h\in W^{1,1}_{\loc}$ and $\partial h=-h{}^{t}(\partial h^*)h$.
\end{proof}

\lead{Quotient metrics}
Equip $\cal{H}=H^0(V,E)\cap L^2(V,h)$ with the inner product
\[
  \langle f,g\rangle_{\cal{H}}=\int_V\langle f(y),g(y)\rangle_{h(y)}\dV_y, \qquad \|f\|_{\cal{H}}^2=\int_V|f(y)|_{h(y)}^2\dV_y.
\]
By $h\ge I$ and interior estimates for holomorphic functions, $\cal{H}$ is a closed subspace of $L^2(V,h)$.
For any $z\in U\setminus Z_m$ choose $j$ satisfying $|F_{m,j}(z)|\ge\lambda_m(z)/\sqrt{\ell_m}$. Then
\[ \ell_v(y):=\frac{F_{m,j}(y)}{F_{m,j}(z)}v\in\cal{H},\qquad \ell_v(z)=v, \]
by integrability of $\lambda_m^2\|h\|^{16(2n+1)}$. Thus, putting $e_z(f)=f(z)$ and $S_z=\Ker e_z$, we obtain an exact sequence
\[ 0\longrightarrow S_z\longrightarrow\cal{H}\overset{e_z}{\longrightarrow}E_z\longrightarrow0. \]
On a neighborhood where $F_{m,j}(z)\ne0$, the map $v\mapsto\ell_v^\zeta:=F_{m,j}(\cdot)v/F_{m,j}(\zeta)$ is a holomorphic right inverse of $e_\zeta$ ($\ell_v^z=\ell_v$).
Let $B_z$ be a ball contained in a fixed compact subset of $V$.
The choice of generator and interior estimates give
\begin{equation}\label{eq:lift-bound}
  \|\ell_v\|_{\cal{H}}+\|\ell_v\|_{C^2(B_z)}\le\mathcal C_m\lambda_m(z)^{-1}|v|.
\end{equation}
This lift is constructed directly from the generators of the multiplier ideal sheaf without using the Ohsawa--Takegoshi $L^2$-extension theorem \cite{OT87}.

\lead{Holomorphic extensions preserving evaluation}
For any $f\in\cal{H}$ define a local holomorphic section of the Hilbert bundle by
\[ f_\zeta(y):=f(y)-\frac{F_{m,j}(y)}{F_{m,j}(\zeta)}(f(\zeta)-f(z))=f(y)+\ell^\zeta_{f(z)-f(\zeta)}(y). \]
Then
\begin{equation}\label{eq:eval-extension}
  f_z=f,\qquad e_\zeta(f_\zeta)=f(z),\qquad
  \left.\partial_\xi^\zeta f_\zeta\right|_{\zeta=z}=-\ell_a,
  \quad a=\partial_\xi^y f(z).
\end{equation}
In particular, $f\in S_z$ implies $f_\zeta\in S_\zeta$.
For $w=y-z$, $s>0$ and $\nu>0$ put
\[
  \kappa_\nu(w,s)=(s^2+|w|^2)^{-n-\nu},\qquad k_\nu(w,s)=c_\nu s^{2\nu}\kappa_\nu(w,s).
\]
Here $c_\nu>0$ is chosen to satisfy $\int_{\bb{C}^n} k_\nu(w,s)\dV_w=1$. Substitution of $w=su$ gives $c_\nu^{-1}=\int_{\bb{C}^n}(1+|u|^2)^{-n-\nu}\dV_u$, and $k_\nu$ is an approximate identity as $s\downarrow0$.
For sections vanishing at the center we use the local integrability of $|w|\kappa_\nu\le |w|^{1-2n-2\nu}$ when $\nu<1/2$.

We use $\alpha=1/4$ for the metric and $\beta=1/8$ for curvature estimates. For $P=BB^*>0$, transport by $y=z+Bu$ the kernel $k_\alpha(u,1)\dV_u$ and define the corresponding inner product and quotient metric by
\[
  \begin{gathered}
    k_P^{\Nak}(w)=\frac{c_\alpha}{\det P}(1+w^*P^{-1}w)^{-n-\alpha},\quad \langle f,g\rangle_{\mathcal G(z,P)}=\int_V\langle f(y),g(y)\rangle_h k_P^{\Nak}(y-z)\dV_y,\\
    |v|_{Q(z,P)}^2=\min_{e_zf=v}\|f\|_{\mathcal G(z,P)}^2=\int_V |f_v(y)|_{h(y)}^2 k_P^{\Nak}(y-z)\dV_y.
  \end{gathered}
\]
For $P=s^2I$ we have $k_P^{\Nak}=k_\alpha(\cdot,s)$ and write $\mathcal G(z,s),Q(z,s)$ for short.
On compact parameter sets, the kernel is bounded below by a positive constant and all its derivatives are uniformly bounded.
Thus $\mathcal G$ is smooth in operator norm, and interior estimates imply that $e_z$ is holomorphic.
Denoting the adjoint for the original inner product by $e_z^*$, we deduce from $f_v\perp_{\mathcal G} S_z$ that $Q=(e_z\mathcal G^{-1}e_z^*)^{-1}, f_v=\mathcal G^{-1}e_z^*Qv .$ Both expressions are therefore smooth wherever evaluation is surjective.
If $\|B\|\le C$, we can choose $r>0$ uniformly with $z+B(r\bb{B}^n)\subset V$. The mean value inequality gives
\[ \|f\|_{\mathcal G(z,P)}^2\ge c_r\int_{|u|<r}|f(z+Bu)|^2\dV_u\ge c|f(z)|^2 . \]
Hence $Q(z,P)\ge cI$, where $c$ is independent of the smallest singular value of $B$. We also order $P$ as quadratic forms.

\begin{lemma}\label{lem:Hilbert}
  Suppose that the center $z$ and the invertible matrix $B$ depend holomorphically on a complex domain $S$ with parameter $x$.
  Then the trivial Hilbert bundle with fiber $\cal{H}$ endowed with the metric $\mathcal G(z,BB^*)$ is Nakano semi-positive.
  Its quotient metric $Q(z,BB^*)$ is Griffiths semi-positive wherever evaluation is surjective.
  For fixed center, $Q(z,P)$ is nonincreasing with respect to the order on $P=BB^*$.
\end{lemma}
\begin{proof}
  \pstep{Curvature of the Hilbert bundle.}
  Let $z=\!z(x)$, $B=\!B(x)$ and $P=BB^*\!$, and put
  \[
    \varPhi(x,y)=-\log k_P^{\Nak}(y-z) =\log|\det B|^2+(n+\alpha)\log(1+|B^{-1}(y-z)|^2)-\log c_\alpha.
  \]
  Put $\mathcal K=L^2(V,h)$ and consider over the parameter domain $S$ the trivial Hilbert bundles
  \[
    \mathscr L=S\times\mathcal K,\qquad \mathscr H=S\times\mathcal H\subset\mathscr L.
  \]
  At $x\in S$ equip $\mathcal K$ with the weight $e^{-\varPhi(x,\cdot)}$ and denote the orthogonal projection onto $\cal{H}$ by $\rom{pr}_x$.
  Since $h(y)$ is independent of $x$ and we can differentiate the inner product under the integral sign, compatibility with the metric gives the $(1,0)$-part of the Chern connection as $D'_{\mathscr L}=\partial_x-\partial_x\varPhi$.
  By the formulas for the Chern connection and second fundamental form of a subbundle (cf.~\cite[Section~2]{Ber09}), for a section of $\mathscr H$ denoted by $f$ we have
  \[
    D'_{\mathscr H}f=\partial_x f-\rom{pr}_x((\partial_x\varPhi)f),\qquad \mathrm{II}(f)=-(I-\rom{pr}_x)((\partial_x\varPhi)f).
  \]
  This curvature computation involves no differentiation of $h$ with respect to $y$. For $u=(u_j)$ and $u_j\in\cal{H}$ put $\mathcal U=\sum_j\varPhi_{x_j}u_j$.
  By Berndtsson's curvature formula for subbundles \cite[Sections~2--3]{Ber09}, we obtain
  \[
    R_{\mathcal G}[u]=\int_V\sum_{j,k}\varPhi_{x_j\bar x_k}\langle u_j,u_k\rangle_h e^{-\varPhi}\dV -\|(I-\rom{pr}_x)\mathcal U\|_{he^{-\varPhi}}^2 .
  \]

  Put $D_j:=z_{x_j}+B_{x_j}B^{-1}(y-z)$. For the holomorphic map $F(x,y):=B^{-1}(y-z)$ we have $(\partial_{x_j}+\partial_{D_j}^{y})F=0$.
  Since $\log|\det B|^2$ is pluriharmonic, the direction $(e_j,D_j)$ belongs to the kernel of the Levi form of $\varPhi$.
  Hence $\varPhi_{x_j\bar y_q}=-\sum_p\varPhi_{y_p\bar y_q}D_j^p$ and $\varPhi_{x_j\bar x_k}=\sum_{p,q}\varPhi_{y_p\bar y_q}D_j^p\overline{D_k^q}$.
  Put $Y_p:=\sum_jD_j^p u_j$ and $(P_yY)_q:=\sum_p\varPhi_{y_p\bar y_q}Y_p$.
  By holomorphicity of $u_j$ and the two identities above, we have 
  \[
    \dbar_y\,\mathcal U=-P_yY,\qquad \sum_{j,k}\varPhi_{x_j\bar x_k}\langle u_j,u_k\rangle_h=\langle P_yY,Y\rangle_h.
  \]
  For fixed $x$, the function $\varPhi$ is smooth and strictly plurisubharmonic in $y$. On $V$ its derivatives and $P_y^{-1}$ are bounded.
  Since $(I-\rom{pr}_x)\,\mathcal U$ is the solution of $\dbar_y v=-P_yY$ of minimal norm, inserting the standard factor of type $(n,0)$ and applying Definition~\ref{def:optimal-nakano} gives
  \[
    \|(I-\rom{pr}_x)\,\mathcal U\|_{he^{-\varPhi}}^2 \le\int_V\langle P_y^{-1}P_yY,P_yY\rangle_h e^{-\varPhi}\dV =\int_V\langle P_yY,Y\rangle_h e^{-\varPhi}\dV .
  \]
  The right-hand side coincides with the integral in the curvature formula. Thus $R_{\mathcal G}[u]\ge0$.

  The dual of the quotient bundle is a holomorphic subbundle of a Griffiths semi-negative bundle. Hence $Q$ is Griffiths semi-positive.
  For fixed center, $B\longmapsto\log|u|_{Q(z,BB^*)^*}^2$ is psh and $Q(z,P)\ge c_{P_0}I, (0<P\le P_0)$.
  Applying Lemma~\ref{lem:matrix-monotonicity} gives $d_PQ[T]\le0$ for $T\ge0$.
\end{proof}

\begin{lemma}[Comparison of quotient metrics]\label{lem:quot-bound}
  Assume that $e_z$ is surjective. Let $P=BB^*>0$ and consider the ellipsoid $D_z=z+R'B\bb{B}^n\Subset V$ ($R'>0$).
  Put $k=k_P^{\Nak}(y-z)$ and $\mu_z=\int_{D_z}k\dV>0$. Then we have
  \[ Q(z,P)^*\le\mu_z^{-2}\int_{D_z}{h^*}(y)k\dV_y. \]
  If $z$ is a Lebesgue point of $h$ in a region where the latter is locally integrable and evaluation is surjective, then for any positive definite matrix $P_0$ and $s>0$ we have $Q(z,s^2P_0)\le h(z)$.
\end{lemma}
\begin{proof}
  For a constant vector $u$ and $f\in\cal{H}$ make the change of variables $y=z+Bw$. By radial symmetry of the kernel and the spherical mean identity
  $\frac1{|\mathbb S^{2n-1}|}\!\int_{\mathbb S^{2n-1}}\!\!{}^{t}u f(z+Br\omega)\,dS_\omega={}^{t}u f(z)$
  \[
    \int_{D_z}{}^{t}u f(y)k\dV_y ={}^{t}u f(z)|\mathbb S^{2n-1}|\int_0^{R'}k_\alpha(r,1)r^{2n-1}dr =\mu_z{}^{t}u f(z).
  \]
  Using $|{}^{t}u f(y)|^2\le |u|_{{h^*}(y)}^2|f(y)|_{h(y)}^2$ and the Cauchy--Schwarz inequality and minimizing subject to $f(z)=v$, we obtain
  \[
    \mu_z^2|{}^{t}u v|^2\le \left(\int_{D_z}|u|_{h^*}^2 k\dV\right) \inf_{f\in\cal{H},\, f(z)=v}\|f\|_{\mathcal G}^2 =\left(\int_{D_z}|u|_{h^*}^2 k\dV\right)|v|_Q^2 .
  \]
  Taking the dual norm $|u|_{Q^*}^2=\sup_{v\ne0}|{}^{t}u v|^2/|v|_Q^2$ proves the first assertion.

  For the second assertion, fix $P_0$ and put $k_s=k_{s^2P_0}^{\Nak}(y-z)$. Denoting by $\delta_z$ the Dirac measure at $z$, i.e., the Dirac $\delta$-distribution, we have $k_s\dV\longrightarrow\delta_z$.
  For any lift $\ell_v\in\cal{H}$,
  \[
    |v|_{Q(z,s^2P_0)}^2 \le\int_V |\ell_v(y)|_h^2 k_s\dV_y .
  \]
  As $s\downarrow0$, the right-hand side converges to $|v|_{h(z)}^2$ since $|\ell_v|_h^2$ is integrable and $z$ is a Lebesgue point.
  Indeed, a linear transformation taking the fixed ellipsoid to a ball reduces this to convergence for a radially decreasing approximate identity.
  By monotonicity in Lemma~\ref{lem:Hilbert} we obtain $|v|_{Q(z,s^2P_0)}^2\le\limsup_{s'\downarrow0}|v|_{Q(z,(s')^2P_0)}^2\le |v|_{h(z)}^2$.
  The exceptional set is independent of $P_0,s,v$.
\end{proof}

In particular, take $P=s^2I$ and use the logarithmic coordinate $\sigma=\log s^2$ for the independent radius $s>0$.
Keeping the center fixed, we define $Q_\sigma$ as follows
and $\mathcal G_\sigma$ similarly:
\[Q_\sigma(z,s):=\left.\frac{d}{d\tau}Q(z,e^{\tau/2})\right|_{\tau=\log s^2}=\frac{s}{2}\partial_s Q(z,s)\le0.\] 

\lead{Passage to a variable radius}
Fix $t>0$ and a positive integer $N$ and substitute $s=\rho(\zeta):=t\lambda_m(\zeta)^N$. In this section we use the same notation for the composite function $\sigma(\zeta)=\log\rho(\zeta)^2$, whereas $Q_\sigma$ denotes differentiation in the radial variable before substitution.
For fixed $z\in U\setminus Z_m$ write $\sigma_j=\partial_j\sigma$, take $\varrho(\zeta)=\rho(z)\exp\bigl(\sum_j\sigma_j(z)(\zeta_j-z_j)\bigr)$ and put
\[
  Q_\rho(\zeta):=Q(\zeta,\rho(\zeta)),\qquad Q_\varrho(\zeta):=Q(\zeta,|\varrho(\zeta)|).
\]
For the same radii put $\mathcal G_\rho(\zeta)=\mathcal G(\zeta,\rho(\zeta))$ and $\mathcal G_\varrho(\zeta)=\mathcal G(\zeta,|\varrho(\zeta)|)$.
Since the actual radius $\rho$ is generally not holomorphic, we cannot apply Lemma~\ref{lem:Hilbert} directly.
We apply Lemma~\ref{lem:Hilbert} to the holomorphic variation $B=\varrho I$ of the ellipsoid. The metrics agree to first order at $z$, i.e., $\mathcal G_\rho(z)=\mathcal G_\varrho(z)$ and $\partial\mathcal G_\rho(z)=\partial\mathcal G_\varrho(z)$.
Thus their Chern connections and orthogonal projections agree there, as do their second fundamental forms.
To transfer the curvature estimate for $\varrho$ to $\rho$, we compute the difference of the curvatures.

\begin{lemma}[Variation of radii and ellipsoids]\label{lem:radius}
  Let $P(\zeta)$ be a smooth positive definite matrix and $B(\zeta)$ an invertible holomorphic matrix. Assume that $P(\zeta)$ and $B(\zeta)B(\zeta)^*$ agree to first order at $z$.
  For any smooth metric $H(\zeta,P)$ put $H_P(\zeta)=H(\zeta,P(\zeta))$ and $H_B(\zeta)=H(\zeta,B(\zeta)B(\zeta)^*)$.
  At this point,
  \[
    \theta_{j\bar k}(H_P)-\theta_{j\bar k}(H_B) =-d_PH[P_{j\bar k}-P_jP^{-1}P_{\bar k}].
  \]
  Here $d_PH$ is the complex-linear extension of the differential in Hermitian directions. In particular, for $P=\rho^2I$ and $B=\varrho I$ in the local construction we have
  \[ \theta_{j\bar k}(Q_\rho)=\theta_{j\bar k}(Q_\varrho)-\sigma_{j\bar k} Q_\sigma . \]
  The last term on the right is Nakano semi-positive.
\end{lemma}
\begin{proof}
  Since $B_j=P_j(B^*)^{-1}$, we have $(BB^*)_{j\bar k}=B_j B_k^*=P_jP^{-1}P_{\bar k}$. Agreement to first order and the chain rule give $(H_P)_{j\bar k}-(H_B)_{j\bar k} =d_PH[P_{j\bar k}-(BB^*)_{j\bar k}]$.
  The second terms in the curvature formula $\theta_{j\bar k}(H)=-H_{j\bar k}+H_{\bar k}H^{-1}H_j$ coincide, proving the first identity.
  In the local case,
  $P_{j\bar k}-P_jP^{-1}P_{\bar k}=\sigma_{j\bar k}P$,
  and $d_PQ[P]=Q_\sigma$. Finally, $\sigma=\log t^2+N\log|F_m|^2$ is plurisubharmonic and Lemma~\ref{lem:Hilbert} implies $-Q_\sigma\ge0$.
  The tensor product of the positive semi-definite matrices $(\sigma_{j\bar k})$ and $-Q_\sigma$ is positive semi-definite.
\end{proof}

\subsection{Second fundamental forms of kernels of evaluation maps}\label{sec:curv}

On $U\setminus Z_m$ denote the kernel of evaluation $e$ by $S=\Ker e$. This $S$ is distinct from the parameter domain in Lemma~\ref{lem:Hilbert}.
We have $S_z=\{f\in\cal{H}\mid f(z)=0\}$.
The holomorphic right inverse makes $S$ a holomorphic subbundle of the trivial bundle $(U\setminus Z_m)\times\cal{H}$.
Equip the latter with the metric
\[
  \mathcal G_\rho(z):=\mathcal G(z,\rho(z)),\qquad \langle f,g\rangle_{\mathcal G_\rho(z)} =\int_V\langle f(y),g(y)\rangle_{h(y)}k_\alpha(y-z,\rho(z))\dV_y.
\]
Identifying the quotient via $e$ with $E$, we obtain the quotient metric $Q_\rho$. The map $e_z$ is an isometry from $S_z^\perp$ onto $E_z$.

For $\xi\in T_z^{1,0}U$ and $f\in S_z$, use \eqref{eq:eval-extension} to take a local holomorphic section of $S$ denoted by $\zeta\mapsto f_\zeta$.
We write the second fundamental form of $S$ as a map into the quotient bundle,
\[ \mathcal A_\xi f:=e_z\!\left(\left.D'_{\mathcal G_\rho,\xi} f_\zeta\right|_{\zeta=z}\right)\in E_z. \]
The difference of two extensions vanishes at $z$ and its covariant derivative belongs to $S_z$. Hence the expression is independent of the extension.

In general, for a metric $\mathcal G$ and its quotient metric $Q$ put $\mathcal A_j=\mathcal A_{\partial/\partial z_j}$ and $\bm{f}=(f_{v_j})$.
By the quotient curvature formula (see \cite[Chapter~V, (14.7)]{CADG}),
\[ R_Q[v]=R_{\mathcal G}[\bm{f}]+\sum_{j,k}\langle \mathcal A_k^*v_j,\mathcal A_j^*v_k\rangle_S. \]
Here $v=(v_1,\dots,v_n)$, $\langle\cdot,\cdot\rangle_S$ denotes the inner product of $\mathcal G|_S$, $f_{v_j}$ is the lift of minimal norm and $\mathcal A_j^*$ is the adjoint with respect to $\mathcal G|_S$ and $Q$.
The crossed indices in the second term prevent us from determining its sign in general.
We use the following lemma in both constructions.
\begin{lemma}[Curvature correction by the second fundamental form]\label{lem:quot-curv}
  Let $\mathcal G$ be a Nakano semi-positive metric on a Hilbert bundle and $Q$ the induced metric on a holomorphic quotient.
  Let a semi-positive $(1,1)$-form $\mathcal T=i\sum_{j,k}\mathcal T_{j\bar k}dz_j\wedge d\bar z_k$ and $c\ge0$ be given.
  At a fixed point consider the operator $\mathcal A_\xi$ with norm $\|\mathcal A_\xi\|$ for the metrics $\mathcal G|_S$ and $Q$ on the domain and quotient, respectively.
  If $\|\mathcal A_\xi\|^2\le c\sum_{j,k}\mathcal T_{j\bar k}\xi_j\overline{\xi_k}$ for every $\xi$, then $i\Theta_Q\ge_{\Nak}-nc\mathcal T\otimes\Id$ at this point, where $n$ is the dimension of the base.
  In particular, if $\idd T=\mathcal T$, then $e^{-ncT}Q$ is Nakano semi-positive there.
\end{lemma}
\begin{proof}
  At the given point diagonalize $\mathcal T$ in a basis orthonormal for the background Hermitian form and denote its eigenvalues by $\mu_j$.
  The mixed term in the quotient curvature formula is $\bigl|\sum_{j,k}\langle\mathcal A_k^*v_j,\mathcal A_j^*v_k\rangle_S\bigr|\le c(\sum_j\sqrt{\mu_j}|v_j|_Q)^2\le nc\sum_j\mu_j|v_j|_Q^2$.
  The lower bound results from $R_{\mathcal G}[\bm{f}]\ge0$. Replacing the metric by $e^{-ncT}Q$ adds $nc\idd T\otimes\Id$.
\end{proof}
We use the vanishing of $f\in S_z$ at the center to estimate $\mathcal A_\xi$. Fix $m$. The constant $\mathcal C_m$ may depend on $m$, $F_m$ and the chosen balls, and $\mathcal C_{m,N}$ may also depend on $N$.
Both are independent of $z$ and $t$.

\lead{Uniform bounds for sections of minimal norm}
Fix $z\in U\setminus Z_m$ and put $w=y-z$ and $\rho=t\lambda_m(z)^N$. We evaluate $\kappa_\alpha$ at $(w,\rho)$ and abbreviate $\lambda_m(z)$ to $\lambda_m$.
Put $r_0=c_{F_m}\lambda_m(z)$ and require that the ball $B=B(z,2r_0)$ be contained in a fixed relatively compact subset of $V$ and that on $B$ we have $\lambda_m(y)\ge\lambda_m(z)/2$.
Choose $c_{F_m}>0$ sufficiently small for this purpose.
This is possible by Lemma~\ref{lem:weighted-ball} applied to $\eta=\lambda_m$. Taking $0<t<\min(1,c_{F_m}/4,R)$ gives $\rho\le r_0/4$.

\begin{lemma}[Integral estimates and comparison of mixed kernels]\label{lem:mixed}
  Let $\alpha=1/4$, $\beta=1/8$ and $0<s\le1$. Evaluate the kernels at $(w,s)$. For fixed $R>0$, on any measurable subset of $|w|\le R$ and for any nonnegative measurable function $F$ we have
  \begin{align*}
    \int |w|^2\frac{\kappa_\alpha^2}{k_\beta}F\dV
    &\le Cs^{-1/4}\int |w|\kappa_\alpha F\dV,\\
    \int |w|^2\frac{k_\alpha^2}{k_\beta}F\dV
    &\le Cs^{1/4}\int |w|k_\alpha F\dV
    =C' s^{3/4}\int |w|\kappa_\alpha F\dV .
  \end{align*}
  The constants are independent of $s$ and $F$.
  Assume also that $d=2n$ and $p>4n$.
  \[
    \begin{gathered}
      \int_{|w|\ge R} k_\alpha(w,s)\dV\le C(s/R)^{2\alpha},\qquad \int_{|w|\le R}|w|\kappa_\alpha F\dV\le C_p\|F\|_{L^p},\\
      \int_{|w|\le R} k_\alpha F\dV\le C_ps^{-d/p}\|F\|_{L^p}.
    \end{gathered}
  \]
  The last two constants $C_p$ may depend on $p$ and can be chosen uniformly when $p\ge4n+1$. Suppose further that $\lambda$ satisfies the hypotheses of Lemma~\ref{lem:weighted-ball} and that $\lambda^2 F^p\in L^1(V)$.
  For the ball $B_z=B(z,c_m\lambda(z))$ given by that lemma,
  \begin{equation}\label{eq:weighted-kernel}
    \begin{aligned}
      \int_{B_z}|w|\kappa_\alpha F\dV_y&\le C_p\|F\|_{L^p(B_z)}\le\mathcal C_{m,p}\lambda(z)^{-2/p},\\
      \int_{B_z}k_\alpha F\dV_y&\le C_ps^{-d/p}\|F\|_{L^p(B_z)}\le\mathcal C_{m,p}\lambda(z)^{-2/p}s^{-d/p}.
    \end{aligned}
  \end{equation}
  We use $\lambda=\lambda_m$ locally and $\lambda=\widetilde\lambda_m$ globally.
\end{lemma}
\begin{proof}
  By the definitions of the kernels and $k_\alpha=c_\alpha s^{1/2}\kappa_\alpha$,
  \[
    \frac{|w|\kappa_\alpha}{k_\beta} =Cs^{-1/4}\frac{|w|}{(s^2+|w|^2)^{1/8}} \le Cs^{-1/4},\qquad \frac{|w|k_\alpha}{k_\beta}\le Cs^{1/4}.
  \]
  Multiply by $|w|\kappa_\alpha F$ and $|w|k_\alpha F$, respectively, and integrate. We also have
  \[
    \int_{|w|\ge R}k_\alpha(w,s)\dV \le C\int_{R/s}^{\infty}r^{-1-2\alpha}dr\le C(s/R)^{2\alpha}.
  \]
  Writing $p'=p/(p-1)$, we obtain $|w|\kappa_\alpha\le |w|^{1/2-d}$, $(d-1/2)p'<d$, $\||w|\kappa_\alpha\|_{L^{p'}(B(0,R))}\le C_p$ and $\|k_\alpha(\cdot,s)\|_{L^{p'}}\le C_ps^{-d/p}$.
  If $p\ge4n+1$, then $(d-1/2)p'$ stays uniformly away from $d$, giving uniform constants in both estimates.
  Applying H\"older's inequality together with Lemma~\ref{lem:weighted-ball} proves \eqref{eq:weighted-kernel}.
\end{proof}

Put $p_0\!=\!4(2n+1)\!>\!2d$. Since $\lambda_m^2\|h\|^{4p_0}\!\in\! L^1(V)$, taking $F\!=\!\|h\|^4$ and $p=p_0$ in \eqref{eq:weighted-kernel} gives
\[ \int_B |w|\kappa_\alpha\|h\|^4\dV\le\mathcal C_m\lambda_m^{-2/p_0}\le\mathcal C_m\lambda_m^{-1}. \]
By $h\ge I$, we may replace $\|h\|^4$ by $\|h\|$.

\begin{lemma}[Extension of plurisubharmonic functions and radial averages]\label{lem:plurisubharmonic-average}
  Let $U\Subset V$ be concentric balls and let $\varphi$ be a bounded nonnegative plurisubharmonic function on $V$. Put $\beta=1/8$.
  There exists a nonnegative plurisubharmonic function of logarithmic growth agreeing near $\overline U$ with $\varphi$, denoted by $\widetilde \varphi$ on $\bb{C}^n$. Put
  \[
    \varPhi(x,s)=\int_{\bb{C}^n}\widetilde \varphi(x+su)k_\beta(u,1)\dV_u, \qquad \sigma=\log s^2.
  \]
  Then on $U\times(0,1]$ the function $\varPhi$ is smooth and $0\le \varPhi\le C,\quad 0\le \varPhi_\sigma=\tfrac{s}{2}\partial_s \varPhi\le C$.
  For a smooth function $s=s(x)>0$ put $\sigma(x)=\log s(x)^2$, $w=y-x$, $D=\xi+\sigma_\xi w$ and $\varPhi_s(x)=\varPhi(x,s(x))$. Then
  \begin{equation}\label{eq:radial-levi}
    (\idd \varPhi_s)(\xi)(x)
    =\int_{\bb{C}^n} k_\beta(w,s)(\idd \widetilde \varphi)(D)(x+w)
    + \varPhi_\sigma(\idd \sigma)(\xi) .
  \end{equation}
  The first term is the integral against the measure obtained by contracting the Levi form with $D$ and is nonnegative.
\end{lemma}
\begin{proof}
  Take concentric balls $U\Subset V_1\Subset V_2\Subset V$ with center $y_0$. Choose $\psi_{y_0}=C_1\log|y-y_0|+C_0$ ($C_1>0$) negative on $V_1$ and, near $\partial V_2$, greater than $\sup_V \varphi$.
  On $V_2$ take $\max(\varphi,\psi_{y_0})$ and elsewhere take $\psi_{y_0}$.
  Monotonicity of spherical means and radial symmetry give $\varPhi_\sigma\ge0$. Also,
  \[
    \varPhi(x,s)=\int\widetilde \varphi(y)k_\beta(y-x,s)\dV_y, \qquad |\partial_\sigma k_\beta|\le Ck_\beta.
  \]
  Logarithmic growth and polynomial decay of the kernel imply that $\varPhi$ is uniformly bounded and justify differentiation under the integral sign for $s>0$.
  Thus $|\varPhi_\sigma|\le C\varPhi\le C$. At a point $x$ put $\varrho(\zeta)=s(x)\exp(\sum_{k=1}^n\!\sigma_k(x)(\zeta_k-x_k))$.
  Then $\left.\partial_\xi(\zeta+\varrho(\zeta)u)\right|_x\!=D$.
  The functions $\log|\varrho|^2$ and $\sigma$ agree to first order at $x$. Putting $\varPhi_{|\varrho|}(\zeta)=\varPhi(\zeta,|\varrho(\zeta)|)$, we obtain by the chain rule
  \begin{align*}
    (\idd \varPhi_s)(\xi)(x)
    &=(\idd \varPhi_{|\varrho|})(\xi)(x)+\varPhi_\sigma(\idd \sigma)(\xi),\\
    (\idd \varPhi_{|\varrho|})(\xi)(x)
    &=\int k_\beta(w,s)(\idd \widetilde \varphi)(D)(x+w).
  \end{align*}
  To verify the second equality, first regularize $\widetilde \varphi$. On relatively compact parameter ranges with $s$ bounded away from zero, the parameter derivatives of the kernel up to order two are bounded by $C(1+|y|)^{-2n-2\beta}$.
  Logarithmic growth and local $L^1$ convergence give convergence of the averages in $C^2_{\loc}$.
  Local weak convergence of the Levi measures and the bound $\partial\dbar\psi_{y_0}=O(|y|^{-2})$ at infinity give convergence on the right as well.
\end{proof}

\begin{lemma}[Estimates for minimal-norm sections]\label{lem:min}
  Put $b_0=2n+2$. For $0<\lambda\le1$ and fixed $c_m>0$ let $B_z=B(z,c_m\lambda)\Subset V$, where $B_z$ is contained in a fixed compact subset of $V$.
  Let $\gamma$ be a positive definite matrix satisfying $cI\le \gamma\le CI$ uniformly and put $\kappa_\gamma(w,s)=(s^2+w^*\gamma w)^{-n-\alpha}, 0<s\le1$.
  Assume that there exists a lift $\ell_v\in\cal{H}$ with $\ell_v(z)=v$ satisfying $\|\ell_v\|_{\cal{H}}+\|\ell_v\|_{C^1(B_z)}\le\mathcal C_m\lambda^{-1}|v|$ and $\int_{B_z}|w|\kappa_\gamma\|h\|\dV_y\le\mathcal C_m\lambda^{-1}$.
  Then for the section of minimal norm with respect to $\kappa_\gamma$, denoted by $f_v$, we have
  \[ \|f_v\|_{\cal{H}}+\|f_v\|_{C^1(B_z)}\le\mathcal C_m\lambda^{-b_0}|v|. \]
  The constant $\mathcal C_m$ may depend on $m$ and the fixed data and is independent of $s,z,v$.
\end{lemma}
\begin{proof}
  Put $\langle f,u\rangle_{\kappa_\gamma}=\int_V\langle f,u\rangle_h\kappa_\gamma\dV$ and denote the corresponding norm by $\|\cdot\|_{\kappa_\gamma}$.
  The orthogonal decomposition with respect to $S_z=\Ker e_z$ is
  \[
    \ell_v=f_v+(\ell_v-f_v),\qquad f_v\perp_{\kappa_\gamma} S_z,\qquad \ell_v-f_v\in S_z.
  \]
  For $u\in S_z$ and $\|u\|_{\kappa_\gamma}\le1$, the bounds $\kappa_\gamma\ge c>0$ and $h\ge c'I$ and interior estimates yield $\|u\|_{\cal{H}}+\|u\|_{C^2(B_z)}\le C$ and $|u(y)|\le C|w|$. Hence
  \begin{align*}
    \biggl|\int_{B_z}u^*h\ell_v\kappa_\gamma\dV\biggr|
    &\le \mathcal{C}_m\lambda^{-1}|v|\int_{B_z}|w|\kappa_\gamma\|h\|\dV
    \le \mathcal{C}_m\lambda^{-2}|v|,\\
    \biggl|\int_{V\setminus B_z}u^*h\ell_v\kappa_\gamma\dV\biggr|
    &\le \mathcal{C}_m\lambda^{-2n-2\alpha}\|u\|_{\cal{H}}\|\ell_v\|_{\cal{H}}
    \le \mathcal{C}_m\lambda^{-2n-2\alpha-1}|v|.
  \end{align*}
  This gives the formula and bound for the norm of the orthogonal projection, $\|\ell_v-f_v\|_{\kappa_\gamma}=\sup_{u\in S_z,\,\|u\|_{\kappa_\gamma}\le1}|\langle\ell_v,u\rangle_{\kappa_\gamma}|\le\mathcal C_m\lambda^{-b_0}|v|$.
  Here we used $\alpha=1/4$ and $\lambda\le1$. By $\kappa_\gamma\ge c$ and interior estimates, the section $\ell_v-f_v$ satisfies the same bound in the $\cal{H}$ and $C^1(B_z)$ norms.
  The triangle inequality proves the assertion.
\end{proof}

The $\kappa_\alpha$-norm of $\ell_v$ may diverge as $\rho\downarrow0$. Estimating only the projection onto $S_z$ introduces the factor $|w|$ into the integral.
Consequently, the bound for Lemma~\ref{lem:min} contains no negative power of $\rho$.

\lead{Simultaneous variation of the center and ellipsoid}
We write $\partial_\xi^z$ for differentiation of the center and ellipsoid with $y$ fixed and put $\partial_D^y=\sum_q D_q\partial_{y_q}$.

Given a smooth positive definite matrix $P(z)$, realize $P=BB^*$ to first order at the fixed point by a holomorphic matrix $B$ and put $\mathcal V_\xi=(\partial_\xi P)P^{-1}, D=D_\xi=\xi+\mathcal V_\xi(y-z)$.
The holomorphic first jet satisfies $\partial_\xi B=\mathcal V_\xi B$.
Viewing $k_P$ as the pushforward of a fixed radial density by $y=z+Bu$, we obtain for any compactly supported test function $\phi$
\[
  \partial_\xi^z\int\phi(y)k_P(y-z)\dV_y =\int(\partial_D^y\phi)k_P\dV_y =-\int\phi(y)\sum_q\partial_{y_q}(k_P D_q)\dV_y.
\]
Hence $\partial_\xi^z k_P=-\operatorname{div}_y(k_P D)$. When $P=\rho^2I$, we have $\mathcal V_\xi=\sigma_\xi I$ and $D(y)=\xi+\sigma_\xi(y-z)$.
Here the divergence is the complex divergence of Lemma~\ref{lem:transport-parts}, which we use for integration by parts throughout.

\begin{lemma}[A common estimate for the second fundamental form]\label{lem:commonA}
  Under the assumptions of Lemma~\ref{lem:min} suppose that $h\ge cI$ and ${h^*}\in W^{1,2}_{\loc}$. Put $d=2n$, $b_0=d+2$, $P=s^2\gamma^{-1}$ and $k=k_P^{\Nak}$ and assume that
  \[
    |\mathcal V_\xi|\le \mathcal{C}_{m,N}\lambda^{-1}|\xi|,\qquad \int_{B_z}|w|\kappa_\gamma\|h\|^4\dV\le \mathcal{C}_m\lambda^{-1}.
  \]
  Use the lift $\ell_v$ defined by the ratio of generators. On $B_z$ assume $h\in L^4$. Let $\mathcal A_\xi$ denote, with respect to $\mathcal G(z,P(z))$, the second fundamental form of $S$.
  In analogy with the Dirichlet energy, define the weighted energy of the derivative of $h^*$ in the direction $D$ by
  \[ \mathcal E_D(\xi):=|\xi|^2+\int_{B_z}|\partial_D^y h^*|^2 k_\beta(w,s)\dV_w. \]
  Then, with a constant independent of $s,z$,
  \begin{equation}\label{eq:commonA}
    \|\mathcal A_\xi\|\le \mathcal{C}_{m,N}\left(
    s^{1/8}\lambda^{-b_0-1/2}\sqrt{\mathcal E_D(\xi)}
    +s^{1/4}\lambda^{-2b_0}|\xi|\right).
  \end{equation}
\end{lemma}
\begin{proof}
  Let $|\xi|=1$, $f\in S_z$ and $\|f\|_{\kappa_\gamma}=1$. Taking the holomorphic extension in \eqref{eq:eval-extension} gives $f_\zeta\in S_\zeta$, and for $a=\partial_\xi^yf(z)$ we have $\left.\partial_\xi^\zeta f_\zeta\right|_{\zeta=z}=-\ell_a$.
  By the connection formula in Lemma~\ref{lem:Hilbert}, namely $D^{\prime}_{\mathcal G}=\partial^z+\rom{pr}_z((\partial^z\log k)\cdot)$, and $f_v\perp_{\mathcal G} S_z$,
  \[ \langle \mathcal A_\xi f,v\rangle_Q=\int_V f_v^*h(f\partial_\xi^z\log k-\ell_a)k\dV . \]
  In general, for a smooth positive function $b$ we have $D^{\prime}_{b\mathcal G}=D^{\prime}_{\mathcal G}+\partial\log b\otimes\Id$, and for $f\in S_z$ we have $e_z((\partial_\xi\log b)f)=0$.
  Thus the second fundamental form $\mathcal A_\xi$ is invariant under multiplication of the metric by a positive function.
  Its operator norm is also invariant since the domain and quotient metrics change by the same factor. Removing the common factor in $k=c_\alpha s^{1/2}\det\gamma\,\kappa_\gamma$, put $Q^0=Q/(c_\alpha s^{1/2}\det\gamma)$.
  In $B_z$ take a cutoff $0\le\chi\le1$ equal to $1$ on the concentric ball of half the radius and satisfying $|d\chi|\le \mathcal{C}_m/\lambda$.
  By Lemma~\ref{lem:weak} and \ref{lem:transport-parts},
  \[
    \begin{gathered}
      \langle \mathcal A_\xi f,v\rangle_{Q^0}=J+\langle\mathcal R,f_v\rangle_{\kappa_\gamma},\qquad J:=\int\chi f_v^*(\partial_D^yh)f\kappa_\gamma\dV,\\
      \mathcal R:=\chi(\partial_D^yf-\ell_a)+(\partial_D^y\chi)f+(1-\chi)(f\partial_\xi^z\log k-\ell_a).
    \end{gathered}
  \]
  By $\kappa_\gamma\ge c$ and interior estimates we have $\|f\|_{\cal{H}}+\|f\|_{C^2(B_z)}\le C$ and $|f(y)|\le C|w|$.
  Using $\partial_D f(z)=\ell_a(z)$ and $|D|\le \mathcal{C}_{m,N}$ on $B_z$ gives $|\chi(\partial_D f-\ell_a)+(\partial_D\chi)f|\le \mathcal{C}_{m,N}|w|/\lambda$.
  On the outer region $\supp(1-\chi)$ we have $\kappa_\gamma\le \mathcal{C}_m\lambda^{-d-1/2}$ and, by the definition of the kernel,
  $|\partial_\xi^z\log k|\le C(\|\mathcal V_\xi\|+|w|^{-1})\le \mathcal{C}_{m,N}/\lambda$.
  Applying the integral estimate in Lemma~\ref{lem:min} on the inner region and Cauchy--Schwarz in $\cal{H}$ on the outer region gives
  \[
    |\langle\mathcal R,f_v\rangle_{\kappa_\gamma}| \le \mathcal{C}_{m,N}|v|\lambda^{-b_0-1}(\lambda^{-1}+\lambda^{-d-1/2}) \le \mathcal{C}_{m,N}|v|\lambda^{-2b_0}.
  \]
  On the other hand, by $\partial_D h=-h{}^{t}(\partial_D h^*)h$ and $\kappa_\gamma\asymp \kappa_\alpha$, using Lemma~\ref{lem:mixed} we obtain
  \[ |J|\le \mathcal{C}_m|v|\lambda^{-b_0}\sqrt{\mathcal E_D(\xi)} \left(\int_{B_z}|w|^2\frac{\kappa_\gamma^2}{k_\beta}\|h\|^4\dV\right)^{1/2}  \le \mathcal{C}_m|v|\lambda^{-b_0-1/2}s^{-1/8}\sqrt{\mathcal E_D(\xi)} . \]
  By $Q\ge cI$ we have $|v|_{Q^0}\ge cs^{-1/4}|v|$. Dividing both terms by $|v|_{Q^0}$ and taking the supremum over $v,f$ proves \eqref{eq:commonA}.
\end{proof}

\begin{proposition}[Local curvature correction]\label{prop:second}
  Let $N\ge8(4n+5)$ and $\rho=t\lambda_m^N$. On $U\setminus Z_m$ there exists a smooth plurisubharmonic function $T$ satisfying
  \[
    0\le T\le C\lambda_m^2,\qquad \|\mathcal A_\xi\|^2\le \mathcal{C}_{m,N}t^{1/4}(\idd T)(\xi).
  \]
  The first constant is independent of $m,t,z$ and the second of $t,z$.
  If $a\ge n\mathcal{C}_{m,N}t^{1/4}$, then $e^{-aT}Q_\rho$ is Nakano semi-positive.
\end{proposition}
\begin{proof}
  Put $\gamma=I$, $s=\rho$, $\lambda=\lambda_m(z)$ and $B_z=B$. In view of \eqref{eq:lift-bound}, the estimate immediately after Lemma~\ref{lem:mixed} and the bound
  \[
    \sigma=\log t^2+N\log|F_m|^2,\qquad \mathcal V_\xi=\sigma_\xi I,\qquad |\sigma_\xi|\le \mathcal{C}_{m,N}\lambda^{-1}|\xi|
  \]
  we can apply Lemma~\ref{lem:commonA}. Extend $\tau=\tr h^*$ by Lemma~\ref{lem:plurisubharmonic-average} to $\widetilde\tau$ and take $B$ in the region of agreement.
  Denote the average in that lemma by $\varPhi$ and put
  \[ \mathcal L(x)=|x|^2+\varPhi(x,\rho(x)),\qquad T=\lambda_m^2e^{\mathcal L} . \]
  Since $\sigma$ is plurisubharmonic and $\varPhi_\sigma\ge0$, we obtain from \eqref{eq:radial-levi} and Lemma~\ref{lem:dual-energy}
  \begin{align*}
    (\idd \mathcal L)(\xi)&\ge |\xi|^2+\int_B k_\beta(w,\rho)(\idd\tau)(D)
    \ge c\mathcal E_D(\xi),\qquad D=\xi+\sigma_\xi w,\\
    (\idd T)(\xi)&=T\big((\idd\log T)(\xi)+|\partial_\xi\log T|^2\big)
    \ge\lambda^2 (\idd \mathcal L)(\xi).
  \end{align*}
  By $0\le \mathcal L\le C$ we have $T\le C\lambda^2$. From $N/8-2b_0\ge1$ we obtain
  \[
    \|\mathcal A_\xi\|\le \mathcal{C}_{m,N}\rho^{1/8}\lambda^{-2b_0}\sqrt{(\idd \mathcal L)(\xi)} \le \mathcal{C}_{m,N}t^{1/8}\lambda\sqrt{(\idd \mathcal L)(\xi)} .
  \]
  Recall that the metrics corresponding to the holomorphic variation $\varrho$ and the actual radius $\rho$ agree to first order at $z$.
  Their Chern connections, orthogonal projections and second fundamental forms therefore agree there.
  By Lemma~\ref{lem:Hilbert}, \ref{lem:quot-curv} and \ref{lem:radius},
  \[
    i\Theta_{Q_\rho}\ge_{\Nak}i\Theta_{Q_\varrho} \ge_{\Nak}-n\mathcal{C}_{m,N}t^{1/4}\idd T\otimes\Id_E .
  \]
  Multiplication by $e^{-aT}$ adds $a\idd T\otimes\Id_E$ to the curvature.
\end{proof}

\begin{example}[Mixed terms in quotient curvature]\label{ex:quotient}
  On $\bb{C}^2$ take the quotient of the flat bundle $\bb{C}\oplus\bb{C}^2$ by the map $(t,v)\mapsto v-zt$.
  The quotient metric is $H=(I+z\,{}^{t}\,\bar z)^{-1}$.
  At the origin we have $\theta_{j\bar k}(H)=e_j {}^{t}\,\overline{e_k}$, and for $v_1=e_2$ and $v_2=-e_1$ we obtain $R_H[v]=-2$.
  Indeed, the generator $(1,z)$ of the kernel gives $\cal{A}_j(t)=t e_j$, and the crossed term in the quotient curvature formula preceding Lemma~\ref{lem:quot-curv} is also $-2$.
  This explains the need to bound its absolute value.
\end{example}

\subsection{Comparison of the two local approximations}\label{sec:end}

\begin{proof}[Proofs of Theorems~\ref{thm:nakano} and~\ref{thm:comparison}]
  \textbf{Step 1. (Construction of a lower bound with the required singularities).}
  In the proof of Theorem~\ref{thm:griffiths} take the kernel $\eta$ supported in $1/2<|w|<1$. To ensure $\Delta_m(h_m^{\Gr})\le\delta_m/2$ choose $\tau_m$ as in that proof.
  For the given $\gamma_m\downarrow0$ choose $0<\theta_m\le\min(1,\gamma_m)$ decreasing to zero and put $H_m^-=e^{-\theta_m\lambda_m^2}h_m^{\Gr}$.
  By $(h_m^{\Gr})^*\le I$ and $e^x-1\le ex$ for $0\le x\le1$, \[\begin{gathered}\|(H_m^-)^*-(h_m^{\Gr})^*\|=(e^{\theta_m\lambda_m^2}-1)\|(h_m^{\Gr})^*\|\le e\theta_m\lambda_m^2,\\
  \Delta_m(H_m^-)\le\Delta_m(h_m^{\Gr})+e\theta_m\int_U\lambda_m^2 e^{-m\psi}\dV\le\delta_m/2+\delta_m/2 .
\end{gathered}\]
The last integral is finite by $\lambda_m e^{-m\psi}\in L^2(W)$. To bound the second term by $\delta_m/2$ we successively decrease $\theta_m$.
The smooth plurisubharmonic functions $\theta_m\lambda_m^2$ decrease to zero.
Thus for a holomorphic dual section $u$, the function $\log|u|_{(H_m^-)^*}^2=\theta_m\lambda_m^2+\log|u|_{(h_m^{\Gr})^*}^2$ is plurisubharmonic with unchanged Lelong numbers.
We also have $H_m^-\nearrow h$ almost everywhere. Equisingularity and the integral estimate result from $\Delta_m(H_m^-)\le\delta_m$ and Lemma~\ref{lem:diff}.
Smoothness results from $h_m^{\Gr}$.
Thus $H_m^-$ satisfies the conclusions of Theorem~\ref{thm:griffiths}.
If the prescribed $\gamma_m$ is sufficiently small at every stage, we may take $\theta_m=\gamma_m$.

\par\smallskip\noindent\textbf{Step 2. (Comparison by the mean value property).}
On the region where $\lambda_m>0$, the metric $h$ is locally integrable and evaluation is surjective. Thus Lemma~\ref{lem:quot-bound} gives $Q(z,s)\le h(z)$ almost everywhere ($s>0$).
Fix $N=8(4n+5)$ and let $0<t_m<\tau_m/2$. On $z\notin Z_m$ put
\[
  \rho=\rho_m(z)=t_m\lambda_m(z)^N,\qquad R_z=\tau_m\lambda_m(z)^2/2,\qquad \mu_z=\int_{|w|<R_z}k_\alpha(w,\rho)\dV_w.
\]
The spherical mean of $|u|_{h^*}^2$ is nondecreasing in the radius. The average defining the dual of $h_m^{\Gr}$ is supported at radii at least $R_z$.
Hence by Lemma~\ref{lem:quot-bound},
\[
  Q(z,\rho)^*\le\mu_z^{-2}\int_{|w|<R_z}{h^*}(z+w)k_\alpha(w,\rho)\dV_w \le\mu_z^{-1}(h_m^{\Gr})^*(z).
\]
Consequently,
$\mu_z h_m^{\Gr}(z)\le Q(z,\rho)\le h(z)$ almost everywhere.

The tail bound in Lemma~\ref{lem:mixed} together with $2\alpha=1/2$ and $N\ge6$ gives
\[
  1-\mu_z\le C(\rho/R_z)^{1/2} \le C(t_m/\tau_m)^{1/2}\lambda_m^{(N-2)/2} \le C(t_m/\tau_m)^{1/2}\lambda_m^2 .
\]
For the correction in Proposition~\ref{prop:second}, define $T_m$ for all $m$ using the same $\widetilde\tau$.
Let $a_m=t_m^{1/8}$ and put
\[ h_m^{\Nak}=e^{-a_mT_m}Q(z,\rho_m(z))\qquad\text{on } U\setminus Z_m . \]
If $\mu_z\ge1/2$, then $-\log \mu_z\le2(1-\mu_z)$ and $T_m\le C\lambda_m^2$. In addition to the conditions imposed in \refsec{sec:curv} on $t$, namely $0<t<\min(1,c_{F_m}/4,R)$ and $\mu_z\ge1/2$, choose $t_m\downarrow0$ sufficiently small to satisfy two further inequalities.
Namely, require $n\mathcal{C}_{m,N}t_m^{1/4}\le t_m^{1/8}$ and $C\big(t_m^{1/8}+(t_m/\tau_m)^{1/2}\big)\le\theta_m$.
The former and Proposition~\ref{prop:second} imply Nakano semi-positivity of $h_m^{\Nak}$.
The latter gives $a_m T_m-\log \mu_z\le\theta_m\lambda_m^2$. Hence
\begin{align*}
  e^{-\gamma_m\lambda_m^2}h_m^{\Gr}
  &\le e^{-\theta_m\lambda_m^2}h_m^{\Gr}=H_m^-
  \le e^{-(a_mT_m-\log\mu_z)}h_m^{\Gr}=e^{-a_mT_m}\mu_z h_m^{\Gr}\\
  &\le e^{-a_mT_m}Q(z,\rho_m(z))=h_m^{\Nak}\le Q(z,\rho_m(z))\le h.
\end{align*}
Outside $\bigcup_m Z_m$ we have $\rho_{m+1}\le\rho_m$. By Lemma~\ref{lem:Hilbert} and monotonicity of the average in Lemma~\ref{lem:plurisubharmonic-average},
we have $Q(z,\rho_{m+1})\ge Q(z,\rho_m)$ and $a_{m+1}T_{m+1}\le a_mT_m$.
Thus $h_m^{\Nak}$ increases and, by $H_m^-\nearrow h$, its limit is $h$ almost everywhere.

\par\smallskip\noindent\textbf{Step 3. (Extension across $Z_m$).}
Write $h_m=h_m^{\Nak}$. By $Q_\rho\ge cI$ and $T_m\le C$ we have $h_m\ge c'I$. The comparison in Step 2 gives, outside $Z_m$, the inequality ${h^*}\le h_m^*\le (H_m^-)^*=e^{\theta_m\lambda_m^2}(h_m^{\Gr})^*$.
The function $(h_m^{\Gr})^*$ has a plurisubharmonic representative and on $Z_m$ we have $(h_m^{\Gr})^*={h^*}$. Hence $\limsup_{z\to x,\ z\notin Z_m}|u(z)|_{h_m^*}^2\le |u(x)|_{h^*}^2\quad(x\in Z_m)$.
By Lemma~\ref{lem:dual-extension}, defining $h_m^*|_{Z_m}={h^*}|_{Z_m}$ makes $h_m$ Griffiths semi-positive.

Since $h_m$ is locally uniformly positive definite and smooth and Nakano semi-positive on $U\setminus Z_m$, we argue as in \cite[Proof of Theorem~4.13]{Wat26a}.
The extension of $\dbar$-equations across analytic subsets \cite[Lemma~6.9]{Dem82} gives the optimal estimates of Definition~\ref{def:optimal-nakano} in $L^2$.

Finally we transfer the estimates in Step 1. Passing to the dual metrics in the comparison of Step 2 gives
$0\le (h_m^{\Nak})^*-{h^*}\le (H_m^-)^*-{h^*}$ and $\Delta_m(h_m^{\Nak})\le \Delta_m(H_m^-)\le\delta_m.$
By Lemma~\ref{lem:diff} we obtain equisingularity. For a holomorphic dual section $u$ write $\nu_H=\nu(\log|u|_{H^*}^2,x)$.
The order of the dual norms holds pointwise for the plurisubharmonic representatives. Hence
\[
  \nu_{h_m^{\Gr}}=\nu_{H_m^-}\le\nu_{h_m^{\Nak}}\le\nu_h,\qquad 0\le\nu_h-\nu_{h_m^{\Nak}}\le\nu_h-\nu_{h_m^{\Gr}}\le n/m .
\]
The first equality uses the smoothness of the correction factor. At $x\in Z_m$ the two extreme terms agree by Theorem~\ref{thm:griffiths} (c).
\end{proof}

\begin{remark}
  In Theorem~\ref{thm:nakano} assume that $E_+(\psi)\cap U=\emptyset$. Then $Z_m=\varnothing$. For any positive sequence $\tau_m\downarrow0$, putting $\widehat h_m:=e^{-\tau_m|z|^2}h_m^{\Nak}$ gives on all of $U$ an increasing sequence of smooth Nakano positive metrics $\widehat h_m\nearrow h$ a.e. on $U$.
  In general $Z_m$ need not be empty. This differs from the smooth approximation on the entire polydisc requested in \cite[Question~7.1]{Ina22}.
\end{remark}

\section{Equisingular approximation on compact complex manifolds}\label{sec:global-proof}
\subsection{Approximation radii and local metrics}\label{sec:global}
Throughout this section, let $X$ be a compact complex manifold equipped with a smooth Hermitian form $\omega$.
We do not assume that $\omega$ is closed.
On $E$ we use the smooth Hermitian metric $h_0$ fixed in \refsec{sec:intro} and put $dV_\omega=\omega^n/n!$.

Our aim is to construct a global approximation $h_m$ from the local approximations $H_j:=H_{j,m}$ on coordinate neighborhoods $U_j$ of the points $x_j$ and a single global correction function $T_m$.
Put $H=\sum_j\chi_jH_j$ and $h_m=e^{-T_m}H$.
The curvature estimates take the form
\begin{align*}
  i\Theta_H&\ge_\bullet-C\big((1+\beta_m)\max_j\vartheta_j\,\omega
  +(s^{1/5}+s^{1/4})\cal{D}\big)\otimes\Id_E,\\
  i\Theta_{H_j}&\ge_\bullet-C\big((1+\beta_m)\vartheta_j\omega+s^{1/5}\cal{D}\big)\otimes\Id_E,\qquad
  \idd T_m\ge c s^{1/10}\cal{D}-Cs^{1/12}\omega .
\end{align*}
Here $\cal{D}$ is the global Hermitian form corresponding to the differential energy $\mathcal E_D(\xi)$ introduced in \refsec{sec:nak-proof} (see \refsec{sec:energy} for the definition).
The terms $(1+\beta_m)\vartheta_j\omega$, $s^{1/5}\cal{D}$ and $s^{1/4}\cal{D}$ arise from the variation of the ellipsoids, the second fundamental form and the gluing procedure, respectively.
Since $s^{-1/10}(s^{1/5}+s^{1/4})=s^{1/10}+s^{3/20}\longrightarrow0$, we can absorb the negative terms without assuming a uniform bound on $\cal{D}$.
We first choose the radii and local metrics and study the variation of the ellipsoids.
We then derive integral estimates, compare the local metrics, glue them together and prove equisingularity.

\begin{lemma}\label{lem:radius-global}
  There exists a continuous function $\widetilde{\lambda}_m$ on $X$, vanishing on $Z_m$ and smooth and positive elsewhere, satisfying $0\le\widetilde{\lambda}_{m+1}\le\widetilde{\lambda}_m\le1$.
  For any finite system $F_m$ of local generators of $\scr{I}(m\psi)$, we have locally
  \[
    \widetilde{\lambda}_m\asymp_m |F_m|,\quad |d\widetilde{\lambda}_m|\le \mathcal{C}_m,\quad \idd\log\widetilde{\lambda}_m^2\ge-Cm\omega\quad (X\setminus Z_m).
  \]
\end{lemma}
\begin{proof}
  Put $\psi_0=\log(\det h^*/\det h_0^*)-\mathrm{const.}\le0$. This is a global quasi-plurisubharmonic function differing from $\psi$ by a smooth function in each holomorphic frame.
  We fix $\psi_0$ throughout.
  Take finitely many coordinate balls $U_j\Subset W_j\Subset V_j$ centered at $x_j$ such that $U_j$ cover $X$.
  Choose $C_j$ such that $\phi_j=\psi_0+C_j|z_j|^2$ is plurisubharmonic on $V_j$. Denote the norm of the evaluation functional on the scalar Bergman space by
  \[
    b_j(x)=\sup\bigg\{|f(x)|\ \bigg|\ f\in\cal{O}(V_j),\ \int_{V_j}|f|^2e^{-2m\phi_j}\dV\le1\bigg\}.
  \]
  As in \cite[proof of Lemma~3.6]{Dem92}, we verify that for $x\in\overline W_j\cap\overline W_k$ we have $b_j(x)\le e^{Cm}b_k(x)$ with $C$ independent of $x$ and $m$.
  For any $f$ in the above unit ball, take a cutoff function $\chi$ supported in the overlap and equal to $1$ near $x$.
  With the weight $2m\phi_k+n\log|z_k-z_k(x)|^2+|z_k|^2$, H\"ormander's $L^2$ estimate \cite{Hor65} gives a solution $u$ of $\dbar u=f\dbar\chi$.
  The logarithmic pole implies $u(x)=0$. Hence $g=\chi f-u\in\cal{O}(V_k)$ satisfies
  \[
    g(x)=f(x),\quad \int_{V_k}|g|^2e^{-2m\phi_k}\dV\le e^{Cm},\quad |f(x)|\le e^{Cm/2}b_k(x).
  \]
  Indeed, the smooth difference $\phi_k-\phi_j$ and the derivatives $d\chi$ are uniformly bounded, and the distance between $\supp d\chi$ and $x$ is bounded below by a positive constant.
  We take the supremum and interchange $j,k$.

  An orthonormal basis $(s_k)$ of the weighted Bergman space generates $\scr{I}(m\psi)$ by \cite[Proposition~5.7]{Dem12}.
  Combining this with the finite sum estimate in \cite[Proof of Theorem~2.2.1, Step~2]{DPS01}, we obtain locally, for some $k_0$,
  \[
    |F_m|^2\le \mathcal{C}_m b_j^2=\mathcal{C}_m\sum_{k\ge1}|s_k|^2 \le \mathcal{C}'_m\sum_{k=1}^{k_0}|s_k|^2\le \mathcal{C}''_m|F_m|^2 .
  \]

  Let $\eta_j$ be a smooth function on $W_j$ satisfying $-1\le\eta_j\le0$, $\eta_j|_{U_j}=0$ and $\eta_j=-1\ \text{near }\partial W_j$.
  On the overlaps outside $Z_m$, write $|\log b_j-\log b_k|\le C_1m$ and choose $A>C_1+2$.
  Put $u_j=\log b_j+Am\eta_j$. Near $\partial W_j$, whenever $x\in U_k$, we have $u_j(x)\le\log b_k(x)+(C_1-A)m<u_k(x)-2.$ Hence the regularized maximum $\varPhi_m=\operatorname{Max}_1(u_j)_j$ is smooth on $X\setminus Z_m$ and preserves the lower bound $\idd u_j\ge-Cm\omega$ by \cite[Chapter~I, Lemma~5.18]{CADG}.
  By $|\varPhi_m-\max_j u_j|\le1$ and the comparison of the kernels, for $c_m>0$ we have
  \[
    \widetilde\lambda_m=c_m e^{\varPhi_m}\asymp_m b_j\asymp_m|F_m|, \qquad\idd\log\widetilde\lambda_m^2\ge-Cm\omega .
  \]
  The chain rule for the regularized maximum gives

  \[ d\widetilde{\lambda}_m =\widetilde{\lambda}_m\,d\varPhi_m  =\sum_j\frac{\partial\operatorname{Max}_1}{\partial u_j} \bigg(\frac{\widetilde{\lambda}_m}{b_j}db_j +Am\widetilde{\lambda}_m\,d\eta_j\bigg), \]
  where $u_j=\log b_j+Am\eta_j$ and $\frac{\partial\operatorname{Max}_1}{\partial u_j}\ge0, \sum_j\frac{\partial\operatorname{Max}_1}{\partial u_j}=1$.
  As the norm of a holomorphic evaluation functional, $b_j$ is locally Lipschitz continuous. For the indices contributing to the derivative, we have $|db_j|\le \mathcal{C}_m, \frac{\widetilde{\lambda}_m}{b_j}\le \mathcal{C}_m$.
  The boundedness of $\widetilde{\lambda}_m$ and $|d\eta_j|$ thus gives $|d\widetilde{\lambda}_m|\le \mathcal{C}_m$.
  By $\widetilde{\lambda}_m\asymp_m|F_m|$, the function extends continuously across $Z_m$ with value $0$. The bound $|d\widetilde{\lambda}_m|\le \mathcal{C}_m$ and continuity imply local Lipschitz continuity by decomposing the complement of $Z_m$ on each coordinate line segment into intervals.
  Applying Lemma~\ref{lem:normalize-generators} to $K=X$ and $\mathcal J_m=\scr{I}(m\psi)$ and multiplying by a suitable positive constant at each stage, we may arrange that $0\le\widetilde{\lambda}_{m+1}\le\widetilde{\lambda}_m\le1$.
\end{proof}

\lead{Choice of radii and constants}
Let $d=2n$ be the real dimension and put $\delta_0=10^{-3}$. Fix an integer $N\ge10^4(d+10)$ independently of $m$.
Assume $m\ge N$ and, for $0<t<1$, put
\[ \widetilde{\lambda}:=\widetilde{\lambda}_m,\qquad s=t\widetilde{\lambda}^N,\qquad \sigma=\log s^2. \]
Here $\mathcal{C}_m$ may depend on $m$ and is independent of $t,z$, whereas $C$ is independent of $m,t,z$.
Since $\delta_0N>2d+5$, for $0\le a\le 2d+5$ we have
\[
  \mathcal{C}_m\widetilde{\lambda}^{-a}s^{\delta_0} =\mathcal{C}_m t^{\delta_0}\widetilde{\lambda}^{N\delta_0-a} \le \mathcal{C}_m t^{\delta_0}\le1 \quad\big(t\le \mathcal{C}_m^{-1/\delta_0}\big).
\]
Thus we may impose finitely many conditions of the form $\mathcal{C}_m\widetilde{\lambda}^{-a}\le s^{-\delta_0}$ simultaneously.
The bound $\beta_m=Cm$ in $\idd\sigma\ge-\beta_m\omega$ cannot be improved by decreasing $t$.
On any region where a better lower bound for $\idd\sigma$ is available, we use the corresponding nonnegative value of $\beta_m$.

In particular, $|d\sigma|\le \mathcal{C}_m\widetilde{\lambda}^{-1}$. Taking $t$ sufficiently small, we may assume $1+m+|d\sigma|\le Cs^{-\delta_0}$.
We impose all such finite collections of restrictions simultaneously.

\lead{Local metrics defined by ellipsoids}
Choose a finite family of concentric coordinate balls $U_j\Subset V_j\Subset W_j$ such that $U_j$ form a covering.
Fix local coordinates $\varphi_j$ and a holomorphic frame near each $W_j$.
In the Nakano semi-positive case, we choose each $V_j$ such that the optimal $L^2$ estimate in Definition~\ref{def:optimal-nakano} holds there.
We work on a fixed neighborhood of $\bar U_j$ and indicate the index $j$ only when necessary. By Cartan's Theorem~A, we can choose a finite family $F_m$ on $W_j$ generating $\scr{I}(m\psi)$ near $\overline V_j$.
By $h\le Ce^{-\psi}I$ and the estimate in Lemma~\ref{lem:radius-global}, we obtain
\[ \int_{V_j}\widetilde{\lambda}^{\,2}\|h\|^{2m}\dV \le \mathcal{C}_m\int_{V_j}|F_m|^2e^{-2m\psi}\dV  <+\infty . \]
At a point where $\widetilde{\lambda}(z)>0$, choose a component satisfying $|F_{m,l}(z)|\ge c_m\widetilde{\lambda}(z)$ and put $\ell_v(y)=F_{m,l}(y)v/F_{m,l}(z)$.
By Lemma~\ref{lem:radius-global}, we have $\widetilde\lambda_m\asymp_m|F_m|$, which together with \eqref{eq:lift-bound} gives
\begin{equation}\label{eq:lift-global}
  \|\ell_v\|_{\cal{H}}+\|\ell_v\|_{C^2(B_z)}\le\mathcal C_m\widetilde\lambda(z)^{-1}|v|.
\end{equation}
Here $\cal{H}=H^0(V_j,E)\cap L^2(V_j,h)$ and $B_z$ is a ball contained in a fixed compact subset of $V_j$.
The balls and holomorphic frames used to define the metrics are independent of $m$.

In each coordinate chart write $|w|_\omega^2=w^*\gamma(z)w$, where $cI\le\gamma\le CI$. Put $P=P(z)=s(z)^2\gamma(z)^{-1}$ and $w=y-z$.
For $\mathcal V_\xi=(\partial_\xi P)P^{-1}$ and $|\xi|_\omega=1$ we have $|\mathcal V_\xi|\le\mathcal{C}_m\widetilde\lambda^{-1}$.
Indeed, $\mathcal V_\xi=(\partial_\xi\sigma)I+(\partial_\xi\gamma^{-1})\gamma$. For the moment, regard $P$ as an independent positive definite matrix.
In addition to the kernel $k_P^{\Nak}$ defined in \refsec{sec:berg}, we use $k_P^{\Gr}(w)=(\det P)^{-1}\eta_0({}^{t}\,\overline{w}P^{-1}w)$.
Let $\eta_0(|u|^2)$ be a smooth nonnegative radial function supported in $1/2<|u|<1$ with integral $1$. Writing $P=BB^*$ and making the change of variables $y=z+Bu$, we obtain
\[
  {}^{t}\overline w P^{-1}w=|u|^2,\qquad \dV_y=|\det B|^2\dV_u=(\det P)\dV_u.
\]
Hence the definitions of the kernels give
\[
  k_P^{\Gr}(y-z)\dV_y=\eta_0(|u|^2)\dV_u,\qquad k_P^{\Nak}(y-z)\dV_y=k_\alpha(u,1)\dV_u.
\]
The factor $(\det P)^{-1}$ in each kernel cancels the Jacobian $\det P$ of the change of variables.

In the Griffiths case, we replace the balls in the local approximation of \refsec{sec:griffiths} by the ellipsoids determined by the Hermitian form $\omega$.
For $B(z)B(z)^*=P(z)$, we define
\[
  H_j(z)^*=\int_{\bb{B}^n}h_j^*(z+B(z)u)\eta_0(|u|^2)\dV_u =\int_{V_j}h_j^*(y)k_P^{\Gr}(y-z)\dV_y.
\]
Denote the right-hand side by $(H^{\Gr}(z,P))^*$. In the Nakano case, as in \refsec{sec:berg}, put $H^{\Nak}(z,P)=Q(z,P)$.
In the Griffiths case, we take $\overline U_j\subset U_j'\Subset V_j$ and $0<r_0<\dist(U_j',\partial V_j)$ and impose $z\in U'_j$ and $0<P<r_0^2I$ to retain the full mass of the kernel.
In the Nakano case, we do not renormalize the kernel on $V_j$.
Write $H=H^\bullet$ ($\bullet=\Gr,\Nak$) and $H_j(z)=H(z,P(z))=:H_P(z)$. For sufficiently small $t$, the matrix $P=s^2\gamma^{-1}$ is in the above range, $H_j$ is smooth outside $Z_m$ and $H_j\ge cI$.

\subsection{Variation of ellipsoids and curvature errors}\label{sec:shape}
The relative rate of change $\vartheta_j$ in the radial direction enters the curvature error in Proposition~\ref{prop:global-curv} as $\beta_m\vartheta_j$.
\begin{lemma}\label{lem:slope}
  For fixed center, $H(z,P)$ is nonincreasing in $P$ (in the range $0<P<r_0^2I$ in the Griffiths case). Keeping the shape fixed, we differentiate with respect to $\sigma=\log s^2$.
  More precisely, for fixed $z$, put
  \[H_\sigma:=\frac{\partial}{\partial\sigma}H(z,e^\sigma \gamma(z)^{-1})=d_PH\left[\frac{\partial P}{\partial\sigma}\right]=d_PH[P]\le0.\]
  For $H_j=H$ and a constant dual vector $v$, put
  \[
    \vartheta_j:=\sup_{v\ne0}\partial_\sigma\log|v|_{H(z,e^\sigma \gamma(z)^{-1})^*}^2 =\|H^{-1/2}(-H_\sigma)H^{-1/2}\|_{\rm op}.
  \]
  For each $m$, choose $t=t_m$ sufficiently small and put $s_m(z):=t_m\widetilde{\lambda}_m(z)^N$. Then the relative rate of change $\vartheta_j$ of the corresponding local metric $H_j$ satisfies $\vartheta_j\le C/m, m\vartheta_j\to0$ a.e., where $C$ is a positive constant independent of $m,j,z$.
\end{lemma}
\begin{proof}
  The Nakano case is a consequence of Lemma~\ref{lem:Hilbert}. In the Griffiths case, Lemma~\ref{lem:holomorphic-average} implies that for any local holomorphic dual section $u$ the function
  \[
    \log|u|_{(H^{\Gr}(z,BB^*))^*}^2 =\log\int_{\bb{B}^n}|u|_{h_j^*(z+Bw)}^2\eta_0(|w|^2)\dV_w
  \]
  is plurisubharmonic in $(z,B)$. Since $h_j^*\le CI$ implies $H^{\Gr}\ge C^{-1}I$, applying Lemma~\ref{lem:matrix-monotonicity} with $R=r_0$ gives $d_PH^{\Gr}[T]\le0$ for $T\ge0$.

  Put $w=H^{-1/2}\overline v$. By $|v|_{H^*}^2={}^{t}vH^{-1}\overline v$ and $\partial_\sigma H^{-1}=-H^{-1}H_\sigma H^{-1}$ we have
  \[
    \partial_\sigma\log|v|_{H^*}^2 =\frac{w^*H^{-1/2}(-H_\sigma)H^{-1/2}w}{w^*w}.
  \]
  The supremum on the right is the operator norm of the corresponding positive semi-definite matrix.
  Fix the center $z$ and the shape $\gamma(z)^{-1}$ of the ellipsoid. For any nonzero constant dual vector $v$, put
  \[
    F_v(\sigma):=\log|v|_{H(z,e^\sigma \gamma(z)^{-1})^*}^2 =\log|v|_{H^*}^2.
  \]
  Replacing $B$ by $e^\tau B$ gives $P\mapsto e^{2\operatorname{Re}\tau}P, \sigma\mapsto\sigma+2\operatorname{Re}\tau$.
  As in the proof of Lemma~\ref{lem:matrix-monotonicity}, $F_v(\sigma)$ is nondecreasing and convex.
  For fixed sufficiently small $s_0>s$, put $\sigma_0=\log s_0^2$. In the Griffiths case, we also require $s_0^2\gamma^{-1}<r_0^2I$.
  By $H(z,P)\le\|H(z,P)\|I$, if $|v|=1$, then
  \[
    \frac{1}{\|H(z,P)\|}\le |v|_{H(z,P)^*}^2,\qquad |v|_{H(z,s_0^2\gamma(z)^{-1})^*}^2\le c^{-1}.
  \]
  Hence, we have
  \[ 0\le F_v'(\sigma) \le\frac{F_v(\sigma_0)-F_v(\sigma)}{\sigma_0-\sigma}  \le\frac{-\log c+\log\|H(z,P)\|}{\log(s_0^2/s^2)} \le\frac{C+\log^+\|H(z,P)\|}{\log(s_0^2/s^2)}. \]
  where $\log^+x:=\max\{\log x,0\}$. Taking the supremum over $|v|=1$, we obtain
  \begin{equation}\label{eq:slope}
    \vartheta_j=\sup_{|v|=1} F_v'(\sigma)
    \le\frac{C+\log^+\|H(z,P)\|}{\log(s_0^2/s^2)}.
  \end{equation}
  Choose a sufficiently small constant $c'_m$ and put $r_z:=c'_m\widetilde{\lambda}(z)$ such that on $B(z,4r_z)$ we have $\widetilde{\lambda}(y)\ge\widetilde{\lambda}(z)/2$ and $|\ell_a(y)|\le C|a|$.
  This is possible by the estimate in Lemma~\ref{lem:radius-global} and the first derivative bounds for the holomorphic generators.
  For $s\ll r_z$, the operator convexity of inversion \cite[Section~1.5]{Bha07} in the Griffiths case and the use of $\ell_a$ as a competitor in the Nakano case give
  \begin{equation}\label{eq:H-bound}
    \|H(z,P)\| \le \mathcal{C}_m\left(\widetilde{\lambda}^{-1/m}s^{-d/(2m)} +s^{1/2}\widetilde{\lambda}^{-d-5/2}\right)  \le \mathcal{C}_m s^{-(d+2)/(2m)}.
  \end{equation}
  Indeed, on $B(z,r_z)$ we have $k_P\le Ck_\alpha$. Taking $F=\|h\|$ and $p=2m$ in \eqref{eq:weighted-kernel} and using $|\ell_a(y)|\le C|a|$, we obtain $\int_{B(z,r_z)}\|h\|k_P\dV_y\le\mathcal C_m\widetilde\lambda^{-1/m}s^{-d/(2m)}$.
  Outside the ball the Griffiths kernel vanishes.
  In the Nakano case, the estimate
  \[
    k_P^{\Nak}\le Cs^{1/2}r_z^{-d-1/2},\qquad \|\ell_a\|_{\cal{H}}\le \mathcal{C}_m\widetilde{\lambda}^{-1}|a|
  \]
  together with \eqref{eq:lift-global} and $r_z=c'_m\widetilde{\lambda}(z)$ gives the second term. The last inequality results from $s=t\widetilde{\lambda}^N\le\widetilde{\lambda}\le1$ and $N/2>d+5/2$.

  Taking $t_m$ sufficiently small with $\log(1/t_m)\ge m(1+\log^+ \mathcal{C}_m)$, we deduce from the convexity estimate \eqref{eq:slope} for $F_v$ and from \eqref{eq:H-bound} that
  \[ \vartheta_j\le\frac{C+\log^+ \mathcal{C}_m+\frac{d+2}{2m}\log(1/s)}{\log(s_0^2/s^2)}  \le\frac{C+\log^+ \mathcal{C}_m}{m(1+\log^+ \mathcal{C}_m)}+\frac{d+2}{2m}\le\frac{C'}m. \]
  Here we used $\log(s_0^2/s^2)\ge\log(1/s)$ in view of $s\le t_m\le s_0^2$.

  We also have $H\le h$ almost everywhere. In the Griffiths case this is the mean value inequality. In the Nakano case we apply the second assertion of Lemma~\ref{lem:quot-bound} to $P_0=\gamma^{-1}(z)$.
  Imposing $t_m\le e^{-m^2}$ gives $s=s_m(z)=t_m\widetilde{\lambda}_m(z)^N\le e^{-m^2}$ and $\log(s_0^2/s^2)\ge2m^2+\log s_0^2$.
  Thus \eqref{eq:slope} yields 
  $\displaystyle 0\le m\vartheta_j\le\frac{m(C+\log^+\|h(z)\|)}{2m^2+\log s_0^2}\longrightarrow0$ almost everywhere.
\end{proof}

\lead{Curvature terms arising from the variation of the ellipsoids}
For a Hermitian matrix $R$ satisfying $-aP\le R\le aP$, monotonicity and the expression for $\vartheta_j$ give $-a \vartheta_j H\le d_PH[R]\le a \vartheta_j H$.
We extend $d_PH$ by complex linearity to all complex matrices using their Hermitian real and imaginary parts.

At a fixed point $z_0$, choose an invertible matrix $B_0$ satisfying $B_0B_0^*=P(z_0)$ and define a holomorphic matrix $B(z)$ by the affine polynomial
$B(z):=B_0+\sum_p(z_p-z_{0,p})P_p(z_0)(B_0^*)^{-1}.$ 
Then $B$ is invertible near $z_0$. At $z_0$ we have $BB^*=P$ and $B_p=P_p(B^*)^{-1}$. Thus $BB^*$ and $P$ agree to first order.
Here $p,q$ index the coordinates of the center.
Writing $W:=\gamma^{-1}$ and using $P=s^2W=e^\sigma W$, we obtain at $z_0$
\[
  P_{p\bar q}-(BB^*)_{p\bar q}=P_{p\bar q}-P_pP^{-1}P_{\bar q} =\sigma_{p\bar q}P+s^2(W_{p\bar q}-W_pW^{-1}W_{\bar q}).
\]

This generalizes the passage to a variable radius in Section~4 under the correspondence
\[ \rho^2I\longleftrightarrow P=s^2\gamma^{-1},\qquad |\varrho|^2I\longleftrightarrow BB^*,\qquad Q_\rho\longleftrightarrow H_P,\qquad Q_\varrho\longleftrightarrow H_B. \]
In general, the actual variation $P$ cannot be expressed as $P=BB^*$ with $B$ holomorphic. To apply the curvature estimate for holomorphic variations of ellipsoids in Section~4, we introduce the auxiliary metric $H_B(z):=H(z,B(z)B(z)^*)$.
Since $BB^*$ and $P$ agree to first order at the given point, the same holds for $H_B$ and $H_P$.
Thus the difference of their curvatures is determined by the difference of their second derivatives. Indeed, by Lemma~\ref{lem:radius} and the complex linearity of $d_PH$, at the given point we have
\[ \theta_{p\bar q}(H_P)-\theta_{p\bar q}(H_B) =-d_PH[P_{p\bar q}-(BB^*)_{p\bar q}]  =\sigma_{p\bar q}(-H_\sigma)-d_PH[s^2R_{p\bar q}], \]
where $R_{p\bar q}:=W_{p\bar q}-W_pW^{-1}W_{\bar q}$. For the first term, $\idd\sigma\ge-\beta_m\omega$ and the estimate $0\le-H_\sigma\le\vartheta_j H$ in Lemma~\ref{lem:slope} give
\[ \idd\sigma\otimes(-H_\sigma)\ge_{\Nak}-\beta_m\vartheta_j\,\omega\otimes H. \]
For the second term, the uniform boundedness of $R_{p\bar q}$ and the identity $P=s^2W$ imply that the Hermitian real and imaginary parts of $s^2R_{p\bar q}$ lie between $-CP$ and $CP$.
By the expression for $\vartheta_j$ in Lemma~\ref{lem:slope} and the monotonicity of $d_PH$ we obtain
\[ \|H^{-1/2}d_PH[s^2R_{p\bar q}]H^{-1/2}\|_{\rm op}\le C\vartheta_j. \]
Summing over the finitely many indices gives, for any $v\in T^{1,0}_{z_0}X\otimes E_{z_0}$,
\begin{equation}\label{eq:curvature-ellipsoid}
  R_{H_P}[v]\ge R_{H_B}[v]-C(1+\beta_m)\vartheta_j|v|_{\omega\otimes H}^2,
\end{equation}
where $H=H_P(z_0)=H_B(z_0)$.

By \eqref{eq:curvature-ellipsoid}, in the Nakano case it remains to estimate the second fundamental form appearing in Lemma~\ref{lem:quot-curv}.

\subsection{Differential energy and common kernel estimates}\label{sec:energy}
Let $\{\chi_j\}$ be a smooth nonnegative partition of unity satisfying $\supp\chi_j\Subset U_j$. We estimate directional derivatives for $|\xi|_\omega=1$.
In each chart put $\tau_j:=\tr h_j^*$ and fix a uniformly small $R>0$.
We use the kernel $k_\beta$ of \refsec{sec:berg} with $\beta=1/8$.
By Lemma~\ref{lem:dual-energy},
\begin{equation}\label{eq:energy-global}
  |\partial_\xi h_j^*|^2\dV\le C(\idd \tau_j)(\xi),\qquad
  \int_{|w|<R}|w|^2|\nabla h_j^*(z+w)|^2k_\beta(w,s)\dV_w\le C.
\end{equation}
The first inequality is an inequality of Hermitian form-valued measures, with the sum of the squared absolute values of the matrix entries on the left.
For the second inequality, we use the derivative bounds
\[ |w||\nabla k_\beta|\le C k_\beta,\qquad |w|^2|\Delta k_\beta|\le C k_\beta, \]
and integrate by parts with a fixed cutoff function, using the boundedness of $\tau_j$. Indeed, for a fixed cutoff $\chi$ we have $|\Delta(\chi|w|^2 k_\beta)|\le C k_\beta$.
Since $h_j^*$ is Hermitian, the antiholomorphic derivatives satisfy the same estimates.

To construct a global counterpart of the differential energy $\mathcal E_D(\xi)$ introduced in \refsec{sec:nak-proof}, extend $\xi$ as a constant vector in each chart and consider the Hermitian forms
\[
  \cal{D}_j(\xi)=\int_{|w|<R}|\partial_\xi h_j^*(z+w)|^2 k_\beta(w,s)\dV_w,\qquad \cal{D}(\xi)=|\xi|_\omega^2+\sum_j\chi_j\cal{D}_j(\xi).
\]
On an overlap, the two constant extensions differ by $O(|w|)$. Indeed, write the holomorphic transition map from chart $j$ to chart $k$ as
\[
  \varphi:=\varphi_k\circ\varphi_j^{-1}\colon \varphi_j(U_j\cap U_k)\longrightarrow\varphi_k(U_j\cap U_k),
\]
and denote its Jacobian matrix by $J_\varphi:=d\varphi$ (extending the map to $W_j\cap W_k$ when necessary).
Write the transformation law for the dual metric as $h_j^*(y)=G(y)^*h_k^*(\varphi(y))G(y)$.
Here $G$ is the invertible holomorphic matrix taking components in the $j$-th dual frame to components in the $k$-th dual frame.
Putting $\xi_k=J_\varphi(z)\xi$ gives
\[
  \partial_\xi h_j^*(y) =G(y)^*h_k^*(\varphi(y))(\partial_\xi G)(y) +G(y)^*(\partial_{J_\varphi(y)\xi}h_k^*)(\varphi(y))G(y) .
\]
Since $J_\varphi(y)\xi-\xi_k=O(|w|)$ and since $G$, its derivatives and $h_k^*$ are bounded, we have
\[
  |\partial_\xi h_j^*(y)|^2 \le C\bigl(1+|\partial_{\xi_k}h_k^*(\varphi(y))|^2 +|w|^2|\nabla h_k^*(\varphi(y))|^2\bigr).
\]
The kernels and volume elements are uniformly comparable. Thus the preceding integral estimate involving $|w|^2$ gives $\cal{D}_j\le C(1+\cal{D}_k)$ on the overlap.
Outside a common fixed small ball, the integral is uniformly bounded by $h_j^*\in W^{1,2}_{\loc}$.
Taking the weighted sum over $k$ gives
$\cal{D}_j\le C\cal{D}$. This comparison also applies when derivatives contribute at points where $\chi_j(z)=0$.

\lead{Transformation of kernels and directions of differentiation}
On an overlap we use either chart $j$ or chart $k$ and its holomorphic frame as the common coordinates and frame.
Let $k_P$ denote either kernel defining the local metrics. The holomorphic matrix $B$ chosen in the curvature calculation realizes the first derivatives of $P$ at the center.
Put $w=y-z$ and
\[
  \mathcal V_\xi=(\partial_\xi P)P^{-1},\qquad D=D_\xi=\xi+\mathcal V_\xi w,\qquad |\mathcal V_\xi|\le Cs^{-\delta_0}.
\]
The divergence identity in \refsec{sec:curv} gives $\partial_\xi^z k_P=-\operatorname{div}_y(k_PD)$.

Let $\varphi$ be the holomorphic transition map from the common coordinates to chart $k$, with Jacobian matrix $J_\varphi=d\varphi$.
Denote the direction of differentiation in chart $k$ by $D_k$. Put
\[
  \widehat k_k(y,z):=k_{P_k}(\varphi(y)-\varphi(z))|\det J_\varphi(y)|^2, \qquad \widehat D_k(y):=J_\varphi(y)^{-1}D_k(\varphi(y)).
\]
By the divergence identity in \refsec{sec:curv} and its invariance under coordinate changes in Lemma~\ref{lem:transport-parts}, we have
$\partial_\xi^z\widehat k_k=-\operatorname{div}_y(\widehat k_k\widehat D_k).$
\[
  \begin{gathered}
    P_k=J_\varphi(z)P J_\varphi(z)^*,\qquad \mathcal V_{\xi,k}=(\partial_\xi J_\varphi)(z)J_\varphi(z)^{-1}+J_\varphi(z)\mathcal V_\xi J_\varphi(z)^{-1},\\
    J_\varphi(y)\widehat D_k=J_\varphi(z)\xi+\mathcal V_{\xi,k}(\varphi(y)-\varphi(z)).
  \end{gathered}
\]
Evaluate the derivatives of $J_\varphi$ at the center $z$. Taylor expansion gives
\begin{align*}
  J_\varphi(y)\widehat D_k&=J_\varphi(z)\xi+(\partial_\xi J_\varphi)w+J_\varphi(z)\mathcal V_\xi w+O(s^{-\delta_0}|w|^2),\\
  J_\varphi(y)D&=J_\varphi(z)\xi+(\partial_w J_\varphi)\xi+J_\varphi(z)\mathcal V_\xi w+O(s^{-\delta_0}|w|^2).
\end{align*}
Symmetry of the second derivatives of $\varphi$ implies $(\partial_\xi J_\varphi)w=(\partial_w J_\varphi)\xi$, and hence
\begin{equation}\label{eq:kernel-direction-compare}
  |\widehat D_k-D|\le Cs^{-\delta_0}|w|^2,\qquad
  |\widehat k_k-k_P|\le C|w|k_\alpha(w,s).
\end{equation}
To compare the kernels, we use the identities $J_\varphi(z)^{-1}(\varphi(y)-\varphi(z))=w+O(|w|^2)$ and the expansion
$|\det J_\varphi(y)/\det J_\varphi(z)|^2=1+O(|w|)$. In the case of $k_P^{\Gr}$ we use $|w|\le Cs$ on the union of the two supports and the boundedness of $\eta_0^\prime$.
These comparisons hold on a common fixed small ball about the center.

\lead{Integral estimates for both constructions}
Decrease the radius $r_z=c'_m\widetilde{\lambda}(z)$ chosen in the proof of Lemma~\ref{lem:slope} if necessary to ensure that $B_z=B(z,2r_z)$ is contained in a fixed small ball common to both charts.
By Lemma~\ref{lem:weighted-ball}, we have
\[ \int_{B_z}\|h\|^{2m}\dV\le \mathcal{C}_m\widetilde{\lambda}(z)^{-2}. \]
In particular, $h\in L^{2m}(B_z)$. Hence Lemma~\ref{lem:weak} gives $h\in W^{1,1}(B_z)$ and $\partial h=-h{}^{t}(\partial h^*)h$.
This argument does not require integrability of $h$ on a region containing $Z_m$.

For $A=h,{h^*}$ put $J_\xi(A):=|\partial_\xi A|+|w||\nabla A|$.
\begin{lemma}
\label{lem:overlap-moments}
  With the above notation we have
  \[
    \begin{gathered}
      \int_{B_z}|w|k_\alpha\|h\|\dV\le Cs^{1/2-\delta_0},\qquad \int_{B_z}k_\alpha J_\xi(A)\dV\le Cs^{-\delta_0}\sqrt{\cal{D}(\xi)},\\
      \int_{B_z}|w|k_\alpha J_\xi(A)\dV\le Cs^{3/8-\delta_0}\sqrt{\cal{D}(\xi)}.
    \end{gathered}
  \]
\end{lemma}
\begin{proof}
  We evaluate the kernels at $(w,s)$. Taking $F\!=\!1+\|h\|^4$ and $p=m/2\!>\!2d$ in \eqref{eq:weighted-kernel} gives
  \begin{equation}\label{eq:overlap-weighted-moments}
    \begin{aligned}
      \int_{B_z}|w|\kappa_\alpha(1+\|h\|^4)\dV
      &\le \mathcal{C}_m\widetilde{\lambda}^{-4/m}\le Cs^{-\delta_0},\\
      \int_{B_z}k_\alpha(1+\|h\|^4)\dV
      &\le \mathcal{C}_m\widetilde{\lambda}^{-4/m}s^{-2d/m}\le Cs^{-2\delta_0} .
    \end{aligned}
  \end{equation}
  The last inequality uses $2d/m+4/(Nm)<2\delta_0$. Since $k_\alpha/k_\beta\le C$, the second estimate in Lemma~\ref{lem:mixed} gives
  \[
    \int_{B_z}|w|^2\frac{k_\alpha^2}{k_\beta}(1+\|h\|^4)\dV \le Cs^{3/4}\int_{B_z}|w|\kappa_\alpha(1+\|h\|^4)\dV\le Cs^{3/4-\delta_0}.
  \]
  Combining $k_\alpha=c_\alpha s^{1/2}\kappa_\alpha$ with the first integral estimate gives the first assertion.
  By $\partial h=-h{}^{t}(\partial h^*)h$ we have $J_\xi(h)\le C\|h\|^2J_\xi(h^*)$.
  Thus Lemma~\ref{lem:dual-energy}, \eqref{eq:energy-global} and the definition of $\cal{D}$ give
  \begin{equation}\label{eq:energy-J}
    \int_{B_z}k_\beta J_\xi(h^*)^2\dV_y \le 2\int_{B_z}k_\beta\bigl(|\partial_\xi h^*|^2+|w|^2|\nabla h^*|^2\bigr)\dV_y  \le C\bigl(\cal{D}_j(\xi)+1\bigr)\le C\cal{D}(\xi).
  \end{equation}
  In particular, the Cauchy--Schwarz inequality gives
  \[
    \begin{aligned}
      \int_{B_z}|w|k_\alpha J_\xi(h)\dV &\le C\left(\int_{B_z}|w|^2\frac{k_\alpha^2}{k_\beta}\|h\|^4\dV\right)^{1/2}\left(\int_{B_z}k_\beta J_\xi({h^*})^2\dV\right)^{1/2}\\
      &\le Cs^{3/8-\frac12\delta_0}\sqrt{\cal{D}(\xi)}.
    \end{aligned}
  \]
  Using also $k_\alpha/k_\beta\le C$ and $s^{-\delta_0}\ge1$, we have
  \[
    \int_{B_z} k_\alpha J_\xi(A)\dV\le Cs^{-\delta_0}\sqrt{\cal{D}(\xi)},\qquad \int_{B_z}|w| k_\alpha J_\xi(A)\dV\le Cs^{3/8-\delta_0}\sqrt{\cal{D}(\xi)} .
  \]

  \vspace{-4mm}
\end{proof}
By $D=\xi+\mathcal V_\xi w$, $|\mathcal V_\xi|\le Cs^{-\delta_0}$ and \eqref{eq:kernel-direction-compare} we have $|D-\xi|+|\widehat D_k-\xi|\le Cs^{-\delta_0}|w|$.
Therefore,
\begin{equation}\label{eq:direction-J}
  |\partial_D A|,\ |\partial_{\widehat D_k}A| \le |\partial_\xi A|+Cs^{-\delta_0}|w||\nabla A|  \le Cs^{-\delta_0}J_\xi(A),\qquad A=h,h^*.
\end{equation}
\subsection{Comparison of local metrics and second fundamental forms}\label{sec:compare}
We compare the local metrics in a fixed common holomorphic frame at points of $\supp\chi_j\cap\supp\chi_k$ outside $Z_m$.
Either chart may serve as the common coordinates.
Let $\xi$ be a unit vector with respect to $\omega$.
When differentiating $\chi_k$ in the gluing procedure, we use $\sum_k\chi_k=1$ to obtain $\sum_k(\partial\chi_k)H_k=\sum_k(\partial\chi_k)(H_k-H_j)$ for a fixed index $j$.
Since second derivatives also involve $\partial(H_k-H_j)$, we estimate both differences.
\begin{proposition}\label{prop:overlap}
  In both the Griffiths and Nakano semi-positive cases, for sufficiently small $t$ we have
  \[
    \begin{aligned}
      \|H_j-H_k\|&\le Cs^{1/3},& \|\partial_\xi(H_j-H_k)\|&\le Cs^{1/4}\sqrt{\cal{D}(\xi)},\\
      \|H_j\|&\le Cs^{-\delta_0},& \|\partial_\xi H_j\|&\le Cs^{-8\delta_0}\sqrt{\cal{D}(\xi)} .
    \end{aligned}
  \]
  Identifying $\cal{D}$ with the corresponding $(1,1)$-form, for each $H_k$ we also have
  \[
    i\Theta_{H_k}\ge_\bullet -C\big((1+\beta_m)\vartheta_k\omega+s^{1/5}\cal{D}\big)\otimes\Id_E.
  \]
  Here $\bullet$ denotes the curvature positivity relevant to each construction.
\end{proposition}

\lead{Differentiating the evaluation constraint}
We first consider $k_P^{\Nak}$. In chart $k$, write arbitrary sections $f,g$ of $\cal{H}$ in the common holomorphic frame near the center.
Let $G_k$ be the holomorphic change of frame from the common frame to frame $k$.
Write $\widehat f:=G_k^{-1}f$ in the common frame, and similarly for $\widehat g,\widehat\ell_a$.
As in \eqref{eq:eval-extension}, define a holomorphic extension preserving the value in the common frame by
\[ f_\zeta=f+\ell^\zeta_{G_k(\zeta)(\widehat f(z)-\widehat f(\zeta))}. \]
The right-hand side is in frame $k$. Putting $a=\partial_\xi^y \widehat f(z)$ and writing $\ell_a:=\ell^z_{G_k(z)a}$ gives $f_z=f$, $\widehat f_\zeta(\zeta)=\widehat f(z)$ and $\partial_\xi^\zeta f_\zeta\big|_{\zeta=z}=-\ell_a$.
Indeed, $\widehat f(z)-\widehat f(\zeta)$ vanishes at $z$ and its $\xi$-derivative is $-a$. Put $\mathcal G_\zeta=\mathcal G(\zeta,P_k(\zeta))$ (evaluating the center and $P_k$ in chart $k$) and define
\[ \delta_{k,\xi}(f,g):=\left.\partial_\xi^\zeta\langle f_\zeta,g\rangle_{\mathcal G_\zeta}\right|_{\zeta=z}  =\int_{V_k}g^* h\bigl(f\,\partial_\xi^z\log k_{P_k}^{\Nak}-\ell_a\bigr)k_{P_k}^{\Nak}\dV_y. \]
On the right we integrate in chart $k$ and frame $k$, moving the center along $\xi$ in the common coordinates.
In integrals over $V_k$, the symbols $h,dV_y$ refer to the metric and volume element in frame and chart $k$, and in integrals over $B_z$ to their counterparts in the common frame and coordinates.
Take $\chi$ supported in $B(z,r_z)$, with $1$ on $B(z,r_z/2)$ and $|d\chi|\le C/r_z$.
We insert this cutoff only after differentiating.
In the common coordinates put
\[
  Q_0=\int\chi h k_P^{\Nak}\dV_y,\qquad Q_1=\int\chi(\partial_D h) k_P^{\Nak}\dV_y,\qquad W=\|f\|_{\cal{H}}\|g\|_{\cal{H}}.
\]
Both $Q_0,Q_1$ are matrix-valued functions.

\begin{lemma}
\label{lem:forms}
  With the above notation, write
  \[
    \langle f,g\rangle_{\mathcal G}=\widehat g(z)^*Q_0\widehat f(z)+R_0,\qquad \delta_{k,\xi}(f,g)=\widehat g(z)^*Q_1\widehat f(z)+R_1.
  \]
  Then we have
  \[
    |R_0|\le Cs^{1/2-\delta_0} W,\qquad |R_1|\le Cs^{3/8-2\delta_0}\sqrt{\cal{D}(\xi)} W .
  \]
\end{lemma}

\begin{proof}
  By homogeneity, we may assume $\|f\|_{\cal{H}}=\|g\|_{\cal{H}}=1$. By $h\ge cI$ and interior estimates, both sections have uniformly bounded $C^2$ norms on a fixed small ball.
  By \eqref{eq:lift-global}, $|a|\le C$ and the conditions on the radius in \refsec{sec:global}, we obtain
  \begin{equation}\label{eq:overlap-lift-kernel}
    \begin{gathered}
      \|\ell_a\|_{\cal{H}}+\|\ell_a\|_{C^2(B_z)}\le Cs^{-\delta_0},\\
      k_{P_k}^{\Nak}\le Cs^{1/2-\delta_0},\quad
      |\partial_\xi^z\log k_{P_k}^{\Nak}|\le Cs^{-\delta_0}\quad (|w|\ge cr_z).
    \end{gathered}
  \end{equation}
  The last two estimates hold in the outer region $|w|\ge cr_z$. We used the kernel bound $Cs^{1/2}r_z^{-d-1/2}$, the logarithmic derivative bound $C(1+|\partial\sigma|+r_z^{-1})$ and the conditions on the radius in \refsec{sec:global}.
  Smoothness of $G_k^{-1}$ also gives $\|\widehat\ell_a\|_{C^2(B_z)}\le Cs^{-\delta_0}$.
  We suppress the integration variable $y$. The values $\widehat f(z)$ and $\widehat g(z)$ at the center $z$ are constant with respect to $y$.
  On $V_k$, the function $\chi$ is the cutoff in the common coordinates transported to this chart and extended by zero.

  \lead{Estimate for $R_0$}
  Write $R_0=\sum_{\nu=1}^3R_{0,\nu}$, where
  \[
    \begin{gathered}
      R_{0,1}:=\int_{V_k}(1-\chi)g^*hf k_{P_k}^{\Nak}\dV_y,\quad R_{0,2}:=\int_{B_z}\chi\bigl(\widehat g^*h\widehat f-\widehat g(z)^*h\widehat f(z)\bigr)\widehat k_k\dV_y,\\
      R_{0,3}:=\int_{B_z}\chi\,\widehat g(z)^*h\widehat f(z)(\widehat k_k-k_P^{\Nak})\dV_y .
    \end{gathered}
  \]
  By \eqref{eq:overlap-lift-kernel} and the Cauchy--Schwarz inequality in $\cal{H}$, we obtain $|R_{0,1}|\le Cs^{1/2-\delta_0}$.
  The interior estimate $|\widehat f-\widehat f(z)|+|\widehat g-\widehat g(z)|\le C|w|$, together with $\widehat k_k\le Ck_\alpha$, \eqref{eq:kernel-direction-compare} and Lemma~\ref{lem:overlap-moments}, gives
  \[ |R_{0,2}|+|R_{0,3}|\le C\int_{B_z}|w|k_\alpha\|h\|\dV_y\le Cs^{1/2-\delta_0}. \]
  Hence $|R_0|\le\sum_{\nu=1}^3|R_{0,\nu}|\le Cs^{1/2-\delta_0}$.

  \lead{Estimate for $R_1$}
  Integration by parts as in Lemma~\ref{lem:transport-parts} gives $R_1=\sum_{\nu=1}^5R_{1,\nu}$, where
  \[
    \begin{gathered}
      R_{1,1}\!:=\!\!\int_{V_k}\!(1-\chi)g^*h\bigl(f\partial_\xi^z\log k_{P_k}^{\Nak}-\ell_a\bigr)k_{P_k}^{\Nak}\dV_y,\\
      R_{1,2}\!:=\!\!\int_{B_z}\!\widehat g^*h\bigl\{\chi(\partial_{\widehat D_k}\widehat f-\widehat\ell_a)+(\partial_{\widehat D_k}\chi)\widehat f\bigr\}\widehat k_k\dV_y,\\
      R_{1,3}\!:=\!\int_{B_z}\!\chi\bigl\{\widehat g^*(\partial_{\widehat D_k}h)\widehat f-\widehat g(z)^*(\partial_{\widehat D_k}h)\widehat f(z)\bigr\}\widehat k_k\dV_y,\\
      R_{1,4}\!:=\!\int_{B_z}\!\chi\,\widehat g(z)^*(\partial_{\widehat D_k}h)\widehat f(z)(\widehat k_k-k_P^{\Nak})\dV_y,\\
      R_{1,5}\!:=\!\int_{B_z}\!\chi\,\widehat g(z)^*(\partial_{\widehat D_k}h-\partial_Dh)\widehat f(z)k_P^{\Nak}\dV_y.
    \end{gathered}
  \]

  By \eqref{eq:overlap-lift-kernel} and the Cauchy--Schwarz inequality, $|R_{1,1}|\le Cs^{1/2-2\delta_0}$.
  Since $\widehat D_k(z)=\xi$ and $\widehat\ell_a(z)=\partial_\xi\widehat f(z)$, we deduce $|\partial_{\widehat D_k}\widehat f-\widehat\ell_a|\le Cs^{-\delta_0}|w|$ from \eqref{eq:kernel-direction-compare}, interior estimates and \eqref{eq:overlap-lift-kernel}.
  On the support of the derivative of the cutoff function, $1\le C|w|/r_z$ implies $|\partial_{\widehat D_k}\chi|\le C(r_z^{-2}+s^{-\delta_0}r_z^{-1})|w|\le Cs^{-2\delta_0}|w|$.
  Thus Lemma~\ref{lem:overlap-moments} gives
  \[ |R_{1,2}|\le Cs^{-2\delta_0}\int_{B_z}|w|k_\alpha\|h\|\dV_y\le Cs^{1/2-3\delta_0}. \]
  By interior estimates for the sections, \eqref{eq:kernel-direction-compare}, \eqref{eq:direction-J} and Lemma~\ref{lem:overlap-moments}, we have
  \[ |R_{1,3}|+|R_{1,4}|\le Cs^{-\delta_0}\int_{B_z}|w|k_\alpha J_\xi(h)\dV_y\le Cs^{3/8-2\delta_0}\sqrt{\cal{D}(\xi)}. \]
  Finally, \eqref{eq:kernel-direction-compare} and Lemma~\ref{lem:overlap-moments} give
  \[ |R_{1,5}|\le Cs^{-\delta_0}\int_{B_z}|w|^2k_\alpha|\nabla h|\dV_y  \le Cs^{-\delta_0}\int_{B_z}|w|k_\alpha J_\xi(h)\dV_y\le Cs^{3/8-2\delta_0}\sqrt{\cal{D}(\xi)}. \]
  Hence $\delta_0=10^{-3}$, $0<s<1$ and $\cal{D}(\xi)\ge1$ yield $|R_1|\le\sum_{\nu=1}^5|R_{1,\nu}|\le Cs^{3/8-2\delta_0}\sqrt{\cal{D}(\xi)}$.
  Homogeneity gives the general case.
  The estimates for $R_{0,1}$ and $R_{1,1}$ involve only the norm of $\cal{H}$ and do not require integrability of $\|h\|$ on all of $V_k$.
\end{proof}

\begin{proof}[Proof of Proposition~\ref{prop:overlap} (curvature estimates)]
  In the Griffiths case, the metric $H_B$ associated with a holomorphic variation of ellipsoids is Griffiths semi-positive.
  Thus \eqref{eq:curvature-ellipsoid} gives the desired curvature estimate.
  Consider the Nakano case.
  Putting $\kappa_\gamma(w,s)=(s^2+w^*\gamma w)^{-n-\alpha}$ gives $k_P^{\Nak}=c_\alpha s^{2\alpha}\det\gamma\,\kappa_\gamma$, and hence the minimizing sections coincide.
  By $cI\le\gamma\le CI$, the weight $\kappa_\gamma$ is uniformly comparable to $\kappa_\alpha(w,s)=(s^2+|w|^2)^{-n-\alpha}$.
  The holomorphic lift satisfies \eqref{eq:lift-global}.
  By \eqref{eq:overlap-weighted-moments} we also have
  \[ \int_{B_z}|w|\kappa_\gamma(\|h\|+\|h\|^4)\dV_y\le \mathcal{C}_m\widetilde{\lambda}^{-1}. \]
  Thus Lemma~\ref{lem:min} gives
  \begin{equation}\label{eq:min-lift-global}
    \|f_v\|_{\cal{H}}\le \mathcal{C}_m\widetilde{\lambda}^{-d-2}|v|\le Cs^{-\delta_0}|v|.
  \end{equation}

  The bound $|\mathcal V_\xi|\le\mathcal{C}_m\widetilde\lambda^{-1}$ in \refsec{sec:global} and the preceding integral estimate allow us to apply Lemma~\ref{lem:commonA} in chart $k$ with $\lambda=\widetilde\lambda$.
  For $|\xi|_\omega=1$, the definition of the differential energy $\mathcal E_D(\xi)$, together with \eqref{eq:energy-J} and \eqref{eq:direction-J}, gives
  \[
    \mathcal E_D(\xi)\le C\left(1+s^{-2\delta_0}\int_{B_z}k_\beta J_\xi(h^*)^2\dV_y\right) \le Cs^{-2\delta_0}\cal{D}(\xi).
  \]
  Since $2b_0=2d+4<N\delta_0$, decreasing $t$ gives $\mathcal{C}_{m,N}\widetilde\lambda^{-2b_0}\le s^{-\delta_0}$.
  Hence \eqref{eq:commonA} implies
  \[
    \|\mathcal A_\xi\|^2\le Cs^{1/4-4\delta_0}\cal{D}(\xi)\le Cs^{1/5}\cal{D}(\xi) \qquad(1/4-4\delta_0>1/5).
  \]

  As in the proof of Proposition~\ref{prop:second}, the holomorphic and actual variations of ellipsoids agree to first order.
  Their second fundamental forms therefore coincide.
  Denote the Hilbert bundle metric for the holomorphic variation by $\mathcal G_B(z):=\mathcal G(z,B(z)B(z)^*)$.
  By Lemma~\ref{lem:Hilbert}, the metric $\mathcal G_B$ is Nakano semi-positive and its quotient metric is $H_B$.
  Applying Lemma~\ref{lem:quot-curv} with $\mathcal G=\mathcal G_B$ and $Q=H_B$ gives $i\Theta_{H_B}\ge_{\Nak}-Cs^{1/5}\cal{D}\otimes\Id_E$.
  The curvature estimate of the proposition now results from \eqref{eq:curvature-ellipsoid}.
\end{proof}

\begin{proof}[Proof of Proposition~\ref{prop:overlap} (estimates for metrics and first derivatives)]
  \textbf{Nakano semi-positive case.}
  Fix a constant vector $v$ in the common frame and let $f_v$ be the minimizing section at $z$. The holomorphic extension $(f_v)_\zeta$ constructed above satisfies $\widehat{(f_v)_\zeta}(\zeta)=v$ in the common frame.
  By the definition of the quotient metric,
  \[
    \inf_{\substack{f\in\cal{H}, \widehat f(\zeta)=v}}\|f\|_{\mathcal G_\zeta}^2 =|v|_{H_k(\zeta)}^2\le\|(f_v)_\zeta\|_{\mathcal G_\zeta}^2,
  \]
  with equality at $z$. Thus the difference of the two sides of the inequality has vanishing first derivatives at $z$.
  By the holomorphic dependence of $(f_v)_\zeta$ on $\zeta$ and the definition of $\delta_{k,\xi}$, we obtain
  \[
    \partial_\xi|v|_{H_k}^2 =\left.\partial_\xi^\zeta\|(f_v)_\zeta\|_{\mathcal G_\zeta}^2\right|_{\zeta=z} =\left.\partial_\xi^\zeta\langle(f_v)_\zeta,f_v\rangle_{\mathcal G_\zeta}\right|_{\zeta=z} =\delta_{k,\xi}(f_v,f_v).
  \]

  Assume $|v|=1$. Since \eqref{eq:min-lift-global} gives $W=\|f_v\|_{\cal{H}}^2\le Cs^{-2\delta_0}$, the estimates for $R_0$ and $R_1$ in Lemma~\ref{lem:forms} yield
  \[
    {}^{t}\overline{v}H_k v={}^{t}\overline{v}Q_0v+O(s^{1/2-3\delta_0}),\quad \partial_\xi({}^{t}\overline{v}H_k v)={}^{t}\overline{v}Q_1v+O(s^{3/8-4\delta_0})\sqrt{\cal{D}(\xi)} .
  \]
  The expressions $Q_0,Q_1$ are defined in the common coordinates and frame and are independent of $j,k$ once these are fixed.
  Thus only the errors remain upon subtraction.
  By \eqref{eq:direction-J} and Lemma~\ref{lem:overlap-moments} we have $\|Q_1\|\le Cs^{-2\delta_0}\sqrt{\cal{D}(\xi)}$.
  Complex polarization gives, for any complex square matrix $A$,
  \begin{equation}\label{eq:polarization-norm}
    \|A\|\le2\sup_{|v|=1}|v^*Av|.
  \end{equation}
  Applying this to $H_j-H_k$ and $\partial_\xi(H_j-H_k)$, we obtain
  \[
    \|H_j-H_k\|\le Cs^{1/2-3\delta_0},\qquad \|\partial_\xi(H_j-H_k)\|\le Cs^{3/8-4\delta_0}\sqrt{\cal{D}(\xi)}.
  \]
  Since the cutoff $\chi$ in the definitions of $Q_0$ and $Q_1$ was inserted after differentiation, we need not differentiate $Q_0$.

  \pstep{Griffiths semi-positive case.}
  Since sections transform by $v_k=G_k v$, a dual vector $u$ at the center has components $ {}^{t}(G_k(z)^{-1})u$ in frame $k$.
  Extending this column as a constant in frame $k$ and returning to the common frame gives
  \[
    U(z,y)={}^{t}(G_k(z)^{-1}G_k(y))u,\qquad U(z,z)=u,\qquad (\partial_\xi^z+\partial_\xi^y)U(z,y)|_{y=z}=0 .
  \]
  Hence \eqref{eq:kernel-direction-compare} and $D-\xi=\mathcal V_\xi w$ imply
  \begin{equation}\label{eq:dual-column-variation}
    U-u=O(|w|),\qquad
    (\partial_\xi^z+\partial_{\widehat D_k}^y)U=O(s^{-\delta_0}|w|).
  \end{equation}
  To compare the dual metrics, put in the common coordinates and frame
  \[
    \widetilde Q_0:=\int_{B_z} h^*k_P^{\Gr}\dV_y,\qquad \widetilde Q_1:=\int_{B_z}(\partial_D^yh^*)k_P^{\Gr}\dV_y.
  \]
  The supports of $k_P^{\Gr}$ and $\widehat k_k$ are contained in the region where $\chi=1$, allowing us to omit $\chi$.
  We have
  \[ u^*H_k^*(z)u=\int_{B_z}U^*h^*U\widehat k_k\dV_y . \]
  Applying Lemma~\ref{lem:transport-parts} to $F=U^*h^*U$ gives
  \[
    u^*(\partial_\xi H_k^*)u =\int_{B_z}(\partial_\xi^z+\partial_{\widehat D_k}^y)(U^*h^*U)\widehat k_k\dV_y .
  \]
  Since $U^*$ is antiholomorphic, $(\partial_\xi^z+\partial_{\widehat D_k}^y)(U^*h^*U) =U^*h^*\bigl((\partial_\xi^z+\partial_{\widehat D_k}^y)U\bigr) +U^*(\partial_{\widehat D_k}^yh^*)U$.
  For $|u|=1$, the bound \eqref{eq:dual-column-variation} implies $|U^*h^*U-u^*h^*u|\le C|w|\|h^*\|$. Thus \eqref{eq:dual-column-variation}, \eqref{eq:kernel-direction-compare}, \eqref{eq:direction-J} and Lemma~\ref{lem:overlap-moments} give the following estimates for $H_k^*-\widetilde Q_0$ and $\partial_\xi(H_k^*)-\widetilde Q_1$.
  \begin{align*}
    |u^*(H_k^*-\widetilde Q_0)u|&\le C\int_{B_z}|w|k_\alpha\|{h^*}\|\dV
    \le Cs^{1/2-\delta_0},\\
    |u^*(\partial_\xi(H_k^*)-\widetilde Q_1)u|&\le Cs^{-\delta_0}\int_{B_z}|w|k_\alpha(\|{h^*}\|+J_\xi({h^*}))\dV
    \le Cs^{3/8-2\delta_0}\sqrt{\cal{D}(\xi)} .
  \end{align*}
  Like $Q_0,Q_1$, the matrices $\widetilde Q_0,\widetilde Q_1$ are independent of $j,k$ once the common coordinates and frame are fixed.
  Subtracting and applying \eqref{eq:polarization-norm} gives in particular
  $\|H_j^*-H_k^*\|\le Cs^{1/2-3\delta_0}$ and $\|\partial_\xi(H_j^*-H_k^*)\|\le Cs^{3/8-4\delta_0}\sqrt{\cal{D}(\xi)}$.
  By \eqref{eq:H-bound} and $(d+2)/(2m)<\delta_0$, for small $t_m$ we have $\|H_k\|\le Cs^{-\delta_0}$. By \eqref{eq:direction-J} and Lemma~\ref{lem:overlap-moments} we also have $\|\widetilde Q_1\|\le Cs^{-2\delta_0}\sqrt{\cal{D}(\xi)}$.
  The above estimates and \eqref{eq:polarization-norm} yield $\|\partial_\xi(H_k^*)\|\le Cs^{-2\delta_0}\sqrt{\cal{D}(\xi)}$, whence $\|H_j-H_k\|\le Cs^{1/2-5\delta_0}$ and $\|\partial_\xi(H_j-H_k)\|\le C(s^{3/8-6\delta_0}+s^{1/2-8\delta_0})\sqrt{\cal{D}(\xi)}$.
  Indeed, $H_k^{-1}={}^{t}H_k^*$ and transposition preserves the operator norm.
  By $H_j-H_k=H_j(H_k^{-1}-H_j^{-1})H_k$ and $\partial H_k=-H_k(\partial H_k^{-1})H_k$,
  \[ \partial_\xi(H_j-H_k)  =-(H_j-H_k)(\partial_\xi(H_j^{-1}))H_j  -H_k\partial_\xi(H_j^{-1}-H_k^{-1})H_j-H_k(\partial_\xi(H_k^{-1}))(H_j-H_k). \]
  Hence $\|\partial_\xi(H_j-H_k)\|\le C(s^{1/2-5\delta_0}s^{-2\delta_0}s^{-\delta_0}+s^{-2\delta_0}s^{3/8-4\delta_0})\sqrt{\cal{D}(\xi)}$.

  In the Nakano case, \eqref{eq:H-bound} likewise implies $\|H_k\|\le Cs^{-\delta_0}$. Combining $\|Q_1\|\le Cs^{-2\delta_0}\sqrt{\cal{D}(\xi)}$ with the first derivative estimate gives $\|\partial_\xi H_k\|\le Cs^{-8\delta_0}\sqrt{\cal{D}(\xi)}$.
  In the Griffiths case, differentiation of the inverse gives the same bound. Finally, substituting $\delta_0=10^{-3}$ yields all the estimates in Proposition~\ref{prop:overlap}.
\end{proof}

\subsection{Global gluing and correction functions}\label{sec:paste}
\begin{lemma}\label{lem:correction-global}
  There exists a smooth function $T_m$ on $X\setminus Z_m$ satisfying, for constants $c,C>0$ independent of $m$,
  \[
    0\le T_m\le Cs^{1/10},\qquad \idd T_m\ge c s^{1/10}\cal{D}-C s^{1/10-2\delta_0}\omega.
  \]
  We can write $T_m(z)=T(z,s_m(z))$, where $T$ is independent of $m$ and for each $z$ the function $T(z,\cdot)$ is nondecreasing.
\end{lemma}
\begin{proof}
  By Lemma~\ref{lem:plurisubharmonic-average}, take a nonnegative plurisubharmonic function $\widetilde\tau_j$ of logarithmic growth on $\bb{C}^n$ agreeing with the plurisubharmonic function $\tau_j=\tr h_j^*$ near $\overline U_j$.
  Fix this function independently of $m$.
  Choose $R>0$ in \refsec{sec:energy} such that for $z\in\supp\chi_j$ we have $\widetilde\tau_j=\tau_j$ on $B(z,R)$. Define
  \[
    \varPhi_j(z,s)=\int_{\bb{C}^n}\widetilde\tau_j(z+su) k_\beta(u,1)\dV_u, \quad\varPsi(z,s)=1+\sum_j\chi_j(z)\varPhi_j(z,s).
  \]
  Put $T(z,s)=s^{1/10}\varPsi(z,s)$ and $T_m(z)=T(z,s_m(z))$. Write $s=s_m$, abbreviating $\varPhi_j(z)=\varPhi_j(z,s(z))$ and $\varPsi(z)=\varPsi(z,s(z))$.
  With the center $z$ fixed, denote the partial derivative with respect to $\sigma=\log s^2$ by $(\varPhi_j)_\sigma:=\frac{s}{2}\partial_s\varPhi_j(z,s)\big|_{s=s_m(z)}$.
  By Lemma~\ref{lem:plurisubharmonic-average}, we have $0\le \varPhi_j\le C$ and $0\le(\varPhi_j)_\sigma\le C$. Hence $T(z,\cdot)$ is nondecreasing.
  Assume $|\xi|_\omega=1$ and put $D^0=\xi+\sigma_\xi w$. Using \eqref{eq:radial-levi}, \eqref{eq:energy-global} and $\partial_{D^0}h_j^*=\partial_\xi h_j^*+\sigma_\xi\partial_w h_j^*$, we obtain
  \[ (\idd\varPhi_j)(\xi)\ge c\cal{D}_j(\xi)-C(1+m+|\sigma_\xi|^2). \]
  By the chain rule, $\partial_\xi\varPhi_j=(\partial_\xi^z\varPhi_j)(z,s)+(\varPhi_j)_\sigma\sigma_\xi$. Near the center we use $|\partial_\xi\tau_j|=|\tr(\partial_\xi h_j^*)|\le C|\partial_\xi h_j^*|$ and the Cauchy--Schwarz.
  Away from the center we use the kernel derivative estimates in \refsec{sec:energy} and the logarithmic growth of $\widetilde\tau_j$.
  This gives
  $|\partial_\xi\varPhi_j|\le C(1+\sqrt{\cal{D}_j(\xi)}+|\sigma_\xi|)$.

  Since $s^{1/10}=e^{\sigma/20}$, the product rule gives
  \[ s^{-1/10}(\idd T_m)(\xi)  =(\idd\varPsi)(\xi)+\frac1{10}\operatorname{Re}(\overline{\sigma_\xi}\partial_\xi\varPsi) +\left(\frac1{20}(\idd\sigma)(\xi)+\frac1{400}|\sigma_\xi|^2\right)\varPsi. \]
  Taylor expansion for a nonnegative smooth function yields $|\partial_\xi\chi_j|\le C\sqrt{\chi_j}$. Hence
  \[
    \begin{aligned}
      (\idd\varPsi)(\xi)  &=\sum_j\left\{\chi_j(\idd\varPhi_j)(\xi) +2\operatorname{Re}(\overline{\partial_\xi\chi_j}\partial_\xi\varPhi_j) +\varPhi_j(\idd\chi_j)(\xi)\right\}\\
      &\ge c\sum_j\chi_j\cal{D}_j(\xi)-C(1+m+|\sigma_\xi|^2)-C\sum_j\sqrt{\chi_j\cal{D}_j(\xi)}\\
      &\ge c\cal{D}(\xi)-C(1+m+|\sigma_\xi|^2+\sqrt{\cal{D}(\xi)}),
    \end{aligned}
  \]
  and $|\partial_\xi\varPsi|\le C(1+\sqrt{\cal{D}(\xi)}+|\sigma_\xi|)$. The condition $1+m+|\sigma_\xi|\le Cs^{-\delta_0}$ on the radius in \refsec{sec:global} gives
  \[ \frac1{10}\operatorname{Re}(\overline{\sigma_\xi}\partial_\xi\varPsi) \ge -C|\sigma_\xi|(1+\sqrt{\cal{D}(\xi)}+|\sigma_\xi|)  \ge -C(s^{-2\delta_0}+s^{-\delta_0}\sqrt{\cal{D}(\xi)}). \]
  Young's inequality gives $Cs^{-\delta_0}\sqrt{\cal{D}(\xi)}\le\frac c2\cal{D}(\xi)+C's^{-2\delta_0}$. Combining this with $1\le\varPsi\le C$ and $\idd\sigma\ge-Cm\omega$ yields
  \[ s^{-1/10}(\idd T_m)(\xi) \ge c\cal{D}(\xi)-C(s^{-2\delta_0}+s^{-\delta_0}\sqrt{\cal{D}(\xi)})  \ge\frac c2\cal{D}(\xi)-C's^{-2\delta_0}. \]
  This proves the desired Levi form estimate $\idd T_m\ge c's^{1/10}\cal{D}-Cs^{1/10-2\delta_0}\omega$.
\end{proof}

\begin{proposition}\label{prop:global-curv}
  On $X\setminus Z_m$ put $H=\sum_j\chi_j H_j$ and $h_m=e^{-T_m}H$, where $T_m$ is the function in Lemma~\ref{lem:correction-global}. Then
  \[
    i\Theta_{h_m}\ge_\bullet -C\{(1+\beta_m)\max_j \vartheta_j+s^{1/12}\} \omega\otimes\Id_E.
  \]
  The maximum is taken over the indices for which the point in question belongs to $\supp\chi_j$.
\end{proposition}
\begin{proof}
  We choose a frame in which the connection matrix of one local metric vanishes at the given point and use the bounds on differences of first derivatives in Proposition~\ref{prop:overlap}.

  At the point $x$ choose an index satisfying $\chi_{j_0}(x)>0$ and put $H_\circ=H_{j_0}$. Diagonalize $\cal{D}$ in an $\omega$-orthonormal basis and denote its eigenvalues by $\mu_p\ge1$. A linear change of holomorphic coordinates makes this the coordinate basis at $x$.
  In the fixed frame, to make the Chern connection matrix of the reference metric $H_\circ$ vanish at $x$, take the holomorphic change of frame
  $F(z):=I-\sum_p(z_p-x_p)(H_\circ^{-1}\partial_pH_\circ)(x).$ 
  Then $F$ is holomorphic and invertible near $x$, and $\widehat H_j=F^*H_jF$ agrees at $x$ with $H_j$. We have $F(x)=I$ and $\partial_pF(x)=-(H_\circ^{-1}\partial_pH_\circ)(x)$.
  All calculations below are at $x$.
  Then $\partial_p\widehat H_\circ=0$, and Proposition~\ref{prop:overlap} gives
  \begin{align*}
    \partial_p\widehat H_j
    &=\partial_p(H_j-H_\circ)-(H_j-H_\circ)H_\circ^{-1}\partial_pH_\circ,\\
    \|\partial_p\widehat H_j\|
    &\le C(s^{1/4}+s^{1/3-8\delta_0})\sqrt{\mu_p}\le Cs^{1/4}\sqrt{\mu_p}.
  \end{align*}

  Putting $\widehat H=F^*HF=\sum_j\chi_j\widehat H_j$, we obtain from the local expression for the curvature
  \begin{align*}
    \theta_{p\bar q}(\widehat H) &=\sum_j\chi_j\theta_{p\bar q}(\widehat H_j) +(\partial_q\widehat H)^*H^{-1}\partial_p\widehat H  -\sum_j\chi_j(\partial_q\widehat H_j)^*H_j^{-1}\partial_p\widehat H_j -U_{p\bar q},\\
    U_{p\bar q}
    &=\sum_j\{(\chi_j)_{p\bar q}(H_j-H_\circ)
    +(\chi_j)_p(\partial_q\widehat H_j)^*
    +(\chi_j)_{\bar q}\partial_p\widehat H_j\}.
  \end{align*}
  Since $\sum_j\partial_p\chi_j=0$, we have
  $\partial_p\widehat H=\sum_j\{\chi_j\partial_p\widehat H_j+(\partial_p\chi_j)(H_j-H_\circ)\}$ and $\|\partial_p\widehat H\|\le Cs^{1/4}\sqrt{\mu_p}$.
  Using the first derivative estimates in the new frame and $H^{-1},H_j^{-1}\le CI$, we obtain at $x$
  \[
    \bigl\|\theta_{p\bar q}(\widehat H)-\sum_j\chi_j\theta_{p\bar q}(\widehat H_j)\bigr\| \le Cs^{1/4}\sqrt{\mu_p\mu_q}.
  \]
  By the transformation law for curvature and $F(x)=I$, at $x$ we have
  \[ R_{\widehat H}[v]=R_H[v],\qquad R_{\widehat H_j}[v]=R_{H_j}[v],\qquad \widehat H(x)=H(x). \]
  Hence the Cauchy--Schwarz inequality gives
  \[
    \Bigl|R_H[v]-\sum_j\chi_jR_{H_j}[v]\Bigr| \le Cs^{1/4}\Big(\sum_p\sqrt{\mu_p}|v_p|\Big)^2 \le C's^{1/4}\sum_p\mu_p|v_p|_H^2.
  \]
  Thus the loss of curvature due to gluing alone is at most $Cs^{1/4}\cal{D}\otimes\Id_E$. In the Griffiths case we restrict to $v_p=\xi_p v$.

  In applying the curvature estimate of Proposition~\ref{prop:overlap}, we have $\sum_j\chi_j\vartheta_j H_j\le(\max_j\vartheta_j)H$ and $\sum_j\chi_j\cal{D}\otimes H_j=\cal{D}\otimes H$.
  Thus, denoting the eigenvalues of $\cal{D}$ by $\mu_p$, we obtain
  \[ \sum_j\chi_j R_{H_j}[v]\ge -C\Big\{(1+\beta_m)\max_j\vartheta_j\sum_p|v_p|_H^2+s^{1/5}\sum_p\mu_p|v_p|_H^2\Big\}. \]
  Combining the gluing estimate with Lemma~\ref{lem:correction-global} gives
  \[
    \begin{aligned}
      i\Theta_H &\ge_\bullet-C\Big\{(1+\beta_m)\max_j\vartheta_j\,\omega+s^{1/5}\cal{D}\Big\}\otimes\Id_E,\\
      i\Theta_{h_m} &=i\Theta_H+\idd T_m\otimes\Id_E\\
      &\ge_\bullet\Big\{(c's^{1/10}-Cs^{1/5})\cal{D} -C\bigl((1+\beta_m)\max_j\vartheta_j+s^{1/10-2\delta_0}\bigr)\omega\Big\}\otimes\Id_E\\
      &\ge_\bullet-C\Big\{(1+\beta_m)\max_j\vartheta_j+s^{1/12}\Big\}\omega\otimes\Id_E.
    \end{aligned}
  \]
  The last inequality uses $c's^{1/10}-Cs^{1/5}\ge0$ for sufficiently small $s$ and the inequality $1/10-2\delta_0>1/12$.
\end{proof}

\lead{A continuous curvature error}
In the general case take $\beta_m=Cm$ in the curvature estimate of Proposition~\ref{prop:global-curv}.
Choose a cutoff $0\le\zeta_j\le1$ supported in the coordinate neighborhood and equal to $1$ on $\supp\chi_j$.
We bound the error in Proposition~\ref{prop:global-curv} on $X\setminus Z_m$ from above by
\[ r_m=C\Big((1+Cm)\sum_j\zeta_j \vartheta_j+s^{1/12}\Big). \]
By Lemma~\ref{lem:slope}, we have $\vartheta_j\le C/m$ and $m\vartheta_j\longrightarrow0$ a.e. Hence $0\le r_m\le C_0$ and $r_m\longrightarrow0$ a.e.

Take an open neighborhood $V_m$ of $Z_m$ satisfying $\operatorname{Vol}_\omega(V_m)<2^{-m}$ and choose $\eta_m\in C_c^\infty(V_m)$ with $0\le\eta_m\le1$ and value $1$ near $Z_m$.
\[
  \varepsilon_m=(1-\eta_m)r_m+\eta_m C_0\quad(X\setminus Z_m),\qquad \varepsilon_m|_{Z_m}=C_0 .
\]
This function is continuous and satisfies $r_m\le\varepsilon_m\le C_0$. By $\sum_m\operatorname{Vol}_\omega(V_m)<\infty$, at almost every point we have $\varepsilon_m=r_m$ for all sufficiently large $m$.
This proves Theorem~\ref{thm:global} (b).
Dominated convergence also gives $\|\varepsilon_m\|_{L^p(X)}\longrightarrow0$ ($1\le p<\infty$).

\subsection{Proof of the global equisingular approximation theorem}\label{sec:glue}
\begin{proof}[Proof of Theorem~\ref{thm:global}]
  \pstep{Monotone convergence.}
  Choose $t_m\searrow0$. By Lemma~\ref{lem:radius-global}, we have $\widetilde\lambda_{m+1}\le\widetilde\lambda_m$ and hence $s_{m+1}\le s_m$.
  In either construction $H_j$ depends on $m$ only through the radius.
  Indeed, the Hilbert space used for minimization in the Nakano case is independent of $m$.
  Putting $P_m=s_m^2\gamma^{-1}$ gives $P_{m+1}\le P_m$. By the monotonicity in Lemma~\ref{lem:matrix-monotonicity},
  \[ H_j(z,P_m)\le H_j(z,P_{m+1}). \]
  Since $T(z,\cdot)$ in Lemma~\ref{lem:correction-global} is nondecreasing, $T_{m+1}(z)\le T_m(z)$. Thus on $X\setminus\bigcup_m Z_m$ we have $h_m\le h_{m+1}$.
  Put $s=s_m(z)$, $P=P_m(z)$ and $w=y-z$. In the Griffiths case use the original kernel $k_P^{\Gr}$. In the Nakano case restrict $k_P^{\Nak}$ to the ellipsoid $D_z:=\{y\mid w^*\gamma(z)w<s\}$ and divide by its mass $\mu_s:=\int_{w^*\gamma(z)w<s}k_P^{\Nak}(w)\,\dV_w$.
  The radius of this ellipsoid with respect to $\gamma(z)$ is $\sqrt s$. In the Griffiths case put $\mu_s=1$.
  In the Nakano case, Lemma~\ref{lem:mixed} bounds the discarded mass by $1-\mu_s\le C(s/\sqrt s)^{2\alpha}=Cs^{1/4}$.

  Denote the normalized measure by $\mu_{j,z}$. In the Nakano case, $d\mu_{j,z}(y):=\mu_s^{-1}\mathbf1_{D_z}(y)k_P^{\Nak}(y-z)\,\dV_y$.
  Write $h_j,h_j^*$ for the matrices in frame $j$ representing $h,h^*$.
  As observed in the proof of Lemma~\ref{lem:slope}, we have $H_j\le h_j$ a.e.
  By Lemma~\ref{lem:quot-bound} in the Nakano case and by definition in the Griffiths case,
  \begin{equation}\label{eq:dual-local}
    h_j^*(z)\le H_j^*(z)\le\mu_s^{-1}\int h_j^*(y)\,d\mu_{j,z}(y).
  \end{equation}
  The left inequality holds at every point outside $Z_m$ by the mean value inequality for plurisubharmonic functions. Passing to the common frame and using $T_m\ge0$ and the operator convexity of inversion \cite[Section~1.5]{Bha07} gives
  \begin{equation}\label{eq:dual-global}
    h^*\le e^{T_m}h^*\le e^{T_m}\Big(\sum_j\chi_jH_j\Big)^*
    =h_m^*\le e^{T_m}\sum_j\chi_jH_j^*.
  \end{equation}
  At a fixed point, let $s\downarrow0$. The quadratic form evaluated on each constant dual vector is plurisubharmonic. Upper semicontinuity and the mean value inequality imply that its averages converge to its value at the center.
  Hence \eqref{eq:dual-local} and \eqref{eq:dual-global} yield $h_m^*\searrow {h^*}$ at every point outside $\bigcup Z_m$.
  Even at points of degeneracy, the definition of the norm induced by the dual metric allows us to interchange the supremum over dual directions with the increasing limit, giving $|v|_{h_m}\nearrow|v|_h$.

  \pstep{Extension of the dual metric across the analytic subset.}
  Fix $m$. As $z\to x\in Z_m$, we have $s(z)\to0$. By \eqref{eq:dual-local}, \eqref{eq:dual-global}, the boundedness of $h_j^*$ and upper semicontinuity of the plurisubharmonic representative,
  $\limsup_{z\to x,\ z\notin Z_m}|u(z)|_{h_m^*}^2\le |u(x)|_{h^*}^2$.
  By the curvature estimate in Proposition~\ref{prop:global-curv}, the function $\log|u|_{h_m^*}^2+C|z|^2$ is plurisubharmonic outside $Z_m$.
  By Lemma~\ref{lem:dual-extension}, we may define $h_m^*|_{Z_m}={h^*}|_{Z_m}$.

  \pstep{Equisingularity.}
  In each chart take the Hardy--Littlewood maximal function $M_j=M_{h_j^*}$ and apply the estimate of Lemma~\ref{lem:maximal-average} to $\mu_{j,z}$.
  Indeed, $\mu_{j,z}$ is dominated by the radially nonincreasing kernel $Ck_\alpha(w,s)\mathbf{1}_{|w|\le C\sqrt{s}}$ of uniformly bounded mass. Hence
  \[
    \begin{aligned}
      \biggl\|\int h_j^*(y)\,d\mu_{j,z}(y)-h_j^*(z)\biggr\| \le C\!\!\sup_{0<r\le C\sqrt{s}}\ravg{B(z,r)}\!\!\|h_j^*(y)-h_j^*(z)\|\dV_y\le C\sqrt{s}M_j(z).
    \end{aligned}
  \]

  For sufficiently small $s$ we have $\mu_s\ge1/2$. Since $0\le T_m\le Cs^{1/10}$, both $e^{T_m}$ and $\mu_s^{-1}$ are uniformly bounded.
  Expressing the averages in the common frame at the center $z$ and taking norms with respect to the background metric $h_0^*$, we deduce from \eqref{eq:dual-local} and \eqref{eq:dual-global} that
  \[
    \|h_m^*-h^*\| \le e^{T_m}\mu_s^{-1}\sum_j\chi_j \biggl\|\int h_j^*(y)\,d\mu_{j,z}(y)-h_j^*(z)\biggr\| +(e^{T_m}\mu_s^{-1}-1)\|h^*\|\le Cs^{1/10}M_0.
  \]
  Here $M_0=1+\sum_j M_j\in L^2(X)$ and we used $0\le e^{T_m}\mu_s^{-1}-1\le C's^{1/10}$. We extend each $M_j$ by zero outside $U_j$.
  The assertion $M_j\in L^2(X)$ is a consequence of $h_j^*\in W^{1,2}_{\loc}$ and the $L^2$ boundedness of the maximal operator.
  By $N/10\ge1$ and the Cauchy--Schwarz inequality,
  \begin{equation}\label{eq:weighted-dual-global}
    \int_X e^{-m\psi_0}\|h_m^*-h^*\|\dV_\omega
    \le Ct_m^{1/10}\|\widetilde\lambda_m e^{-m\psi_0}\|_{L^2(X)}\|M_0\|_{L^2(X)}.
  \end{equation}

  Here $\psi_0$ is the global quasi-psh function defined in the proof of Lemma~\ref{lem:radius-global}. Both norms on the right are finite by the estimate in Lemma~\ref{lem:radius-global} and integrability of the generators with respect to the weight.
  Applying Lemma~\ref{lem:diff} with the norms defined by $q=1$ and $h_0$ yields
  \[
    \int_X\|h-h_m\|_{h_0}\dV_\omega \le C\int_X e^{-m\psi_0}\|h_m^*-{h^*}\|\dV_\omega, \qquad \scr{E}(h_m)=\scr{E}(h).
  \]
  Decreasing $t_m$ gives the required estimate for $\delta_m$.

  \pstep{Lelong numbers.}
  In a coordinate neighborhood, each average in \eqref{eq:dual-local} is supported in $B(z,C\!\sqrt{s})$. By the estimate in Lemma~\ref{lem:radius-global} and $N\!\ge4$, we have $C\sqrt{s}\!=\!C\!\sqrt{t_m}\,\widetilde{\lambda}_m^{N/2}\!\!\le\! C\widetilde{\lambda}_m^2\!\le\!\mathcal{C}_m|F_m|^2$.
  Thus the hypothesis on the radius in Lemma~\ref{lem:lelong} is satisfied.
  Bounding each average by the supremum over its support gives the two-sided estimate of Lemma~\ref{lem:lelong}.
  Applying Lemma~\ref{lem:lelong} in each holomorphic frame occurring on the overlaps proves Theorem~\ref{thm:global} \textup{(c)}.

  We specify the order of the choices. First normalize all $\widetilde{\lambda}_m$ monotonically. For each $m$ require $t_m\le e^{-m^2}$, imposing also $t_m\le t_{m-1}/2$ from the second index onwards.
  The conditions in Lemma~\ref{lem:slope}, Proposition~\ref{prop:overlap}, Proposition~\ref{prop:global-curv} and the weighted integral estimate for the difference of the dual metrics hold for all sufficiently small $t_m>0$.
  Hence we can satisfy them simultaneously.
\end{proof}

\begin{remark}\label{rem:relatively-compact-approximation}
    As can be seen from the proof of Theorem~\ref{thm:global}, the conclusion holds on any relatively compact open subset even when the ambient manifold is noncompact.
\end{remark}

\begin{proof}[Proof of Corollary~\ref{cor:global-nakano}]
    To prove the global optimal $L^2$ estimate, take any Stein coordinate neighborhood $S$ on which $E$ is holomorphically trivial.
    Since $S$ is Stein, it admits an exhaustion $\{S_\nu\}_{\nu\in\bb{N}}$ by relatively compact Stein open subsets satisfying $S_\nu\Subset S_{\nu+1}\Subset S, S=\bigcup_{\nu\in\bb{N}}S_\nu$.
    By Remark~\ref{rem:relatively-compact-approximation}, we can construct a monotone equisingular approximation of $h$ as in Theorem~\ref{thm:global} on a neighborhood of each $\overline{S_\nu}$.
    In particular, $h|_S$ admits a representative which is Nakano semi-positive in the sense of approximation in \cite[Definition~2.4]{IM26}.
    As in the proofs of \cite[Theorem~4.7]{Wat25} and \cite[Theorem~1.2]{IM26}, taking weak limits of solutions first along the approximating metrics and then along the exhaustion gives the desired global optimal $L^2$ estimate.
\end{proof}

\section{Uniform curvature error estimates and equisingularity of induced metrics}\label{sec:uniform}
Uniform convergence of the curvature error requires control of the product $\beta_m\max_j \vartheta_j$ in the curvature estimate of Proposition~\ref{prop:global-curv}.
The general bound $\beta_m=O(m), \max_j \vartheta_j=O(1/m)$ gives only uniform boundedness of this product.
In Theorem~\ref{thm:uniform} \textup{(i)} we vary the bound $\beta_m$ from region to region. In \textup{(ii)} we improve the estimate for $\max_j \vartheta_j$ itself.

\subsection{Finite positive Lelong upper level sets}
\begin{proof}[Proof of Theorem~\ref{thm:uniform} \textup{(i)}]
  Assume that $E_c:=\{x\in X:\nu(\psi,x)\ge c\}$ is finite for every $c>0$. Skoda's theorem \cite{Sko72} gives $Z_m\subset E_{1/m}\subset E_{1/m^2}$.
  We modify $\widetilde{\lambda}_m$ to make the function $\sigma=\log s^2$ defining the approximation radius plurisubharmonic near the singularities.

  Take pairwise disjoint coordinate balls $B(x,r_x)$ centered at the points of $E_{1/m^2}$ and put
  \[
    \log\widehat{\lambda}_m^2:=\log\widetilde{\lambda}_m^2 +Am\sum_{x\in E_{1/m^2}} |z_x|^2\chi\left(\frac{|z_x|^2}{r_x^2}\right).
  \]
  Here $A>0$ is a constant, $z_x$ denotes coordinates vanishing at the center, and $\chi$ is a smooth cutoff equal to $1$ on $[0,1/4]$ and to $0$ on $[1,\infty)$.
  Since each summand can be written as $|z_x|^2\chi(|z_x|^2/r_x^2)=r_x^2|z_x/r_x|^2\chi(|z_x/r_x|^2)$, its second derivatives are uniformly bounded independently of $r_x$.
  Translating coordinates from a fixed covering makes this bound independent of the number of balls as well.
  Indeed, by the Levi form estimate of Lemma~\ref{lem:radius-global}, on the inner ball $B(x,r_x/2)$ we have
  \[
    \idd\log\widehat{\lambda}_m^2\ge -Cm\omega +Am\idd|z_x|^2\ge m(cA-C)\omega\ge0,
  \]
  for a uniformly large choice of $A>0$. Write $\widehat{s}:=t\widehat{\lambda}_m^N$ and $\widehat{\sigma}:=\log\widehat{s}^{\,2}$ for the modified radius and its logarithmic parameter. Since
  $\idd\widehat{\sigma}=N\idd\log\widehat{\lambda}_m^2$, the function $\widehat{\sigma}$ is plurisubharmonic on the inner balls of radius $r_x/2$, and globally $\idd\widehat{\sigma}\ge -Cm\omega$.
  Multiplication by a smooth positive function preserves both the local comparison $\widehat{\lambda}_m\asymp_m|F_m|$ of Lemma~\ref{lem:radius-global} and the first derivative bound.
  By Lemma~\ref{lem:normalize-generators}, multiplying by suitable positive constants gives the normalization $0\le\widehat{\lambda}_{m+1}\le\widehat{\lambda}_m\le1$.
  We then choose $t_m$.

  On the inner balls we may use $\beta_m=0$ and $\vartheta_j\le C/m$ in the curvature estimate of Proposition~\ref{prop:global-curv}. Skoda's theorem and $h\le Ce^{-\psi}I$ imply that $\|h\|^{2m^2}$ is integrable near the compact subset $K_m:=X\setminus\bigcup_{x\in E_{1/m^2}}B(x,r_x/2)$.
  Indeed, for every $y\in K_m$ we have $\nu(m^2\psi,y)=m^2\nu(\psi,y)<1$. Here $\min_{K_m}\widehat{\lambda}_m>0$.
  Put $\widehat{s}(z)=t_m\widehat{\lambda}_m(z)^N$ and $P=\widehat{s}(z)^2\gamma(z)^{-1}$.
  Taking $p=2m^2$ in \eqref{eq:weighted-kernel} and using the positive lower bound for $\widehat\lambda_m$, we obtain as in \eqref{eq:H-bound}
  \[
    \sup_{z\in K_m\cap U_j} \left\{\widehat{s}(z)^{d/(2m^2)}\|H_j(z,P)\|\right\}\le\mathcal{C}_m.
  \]
  In the convexity estimate \eqref{eq:slope} for $F_v$, decrease $t_m$ until the contribution of $\log^+\mathcal{C}_m$ is at most $1/m^2$.
  Then $\vartheta_j\le C/m^2$.
  Requiring $\widehat{s}^{1/12}\le1/m$, we obtain
  \[
    (1+\beta_m)\max_j\vartheta_j\le
    \begin{cases}
      C/m & (X\setminus K_m),\\
      (1+Cm)C/m^2 & (K_m).
    \end{cases}.
  \]
  By Proposition~\ref{prop:global-curv} we obtain the same order of error $O(m^{-1})$ in both regions.
\end{proof}

\subsection{Determinant weights with logarithmic poles}
\begin{proof}[Proof of Theorem~\ref{thm:uniform} \textup{(ii)}]
  Assume that locally $\psi=c\log\sum_\ell|f_\ell|^2+v$ for $c>0$, $f_\ell\in\cal{O}$ and $v\in C^\infty$, and let $Z$ be the polar locus.
  If $Z$ is empty, the preceding case applies.
  The logarithmic poles give $E_+(\psi)=Z$ and a finite covering gives $\inf_{x\in Z}\nu(\psi,x)>0$.
  Thus the inclusion $E_{n/m}\subseteq Z_m\subseteq E_+(\psi)$ given by Skoda's integrability theorem (see \cite[Lemma~5.6]{Dem12}) implies $Z_m=Z$ for all sufficiently large $m$.

  Put $d_z:=\min\{1,\dist_\omega(z,Z)\}$. For sufficiently small $c_0>0$, every $y\in B(z,c_0d_z)$ satisfies $d_y\ge C^{-1}d_z$.
  The {\L}ojasiewicz inequality for the holomorphic functions $F=(f_\ell)_\ell$ (see \cite[Theorem~6.4]{BM88}) gives $|F(y)|^2=\sum_\ell|f_\ell(y)|^2\ge C^{-1}d_z^a$ for some $a>0$.
  Together with $\psi=c\log|F|^2+v$ and $h\le Ce^{-\psi}I$ this implies $\|(h^*)^{-1}\|=\|h\|\le Ce^{-\psi}\le C'd_z^{-ac}$. Since
  \[
    \partial\dbar\psi=c\left( \frac{\partial\dbar|F|^2}{|F|^2} -\frac{\partial|F|^2\wedge\dbar|F|^2}{|F|^4} \right)+\partial\dbar v
  \]
  the bounds for $F$ and its derivatives and for the second derivatives of $v$ give $\|\partial\dbar\psi\|\le C(1+d_z^{-a}+d_z^{-2a})\le C'd_z^{-2a}$.
  By a finite covering, for some uniform $\ell>0$ we have on $B(z,c_0d_z)$
  \[ \|(h^*)^{-1}\|+\|\partial\dbar\psi\|\le Cd_z^{-\ell}. \]
  \pstep{From the determinant to the matrix.}
  Let $h^*_\varepsilon$ be the local convolution and put $\varGamma_{p,\varepsilon}:=(h^*_\varepsilon)^{-1}(\partial_p h^*_\varepsilon)$,
  $\psi_\varepsilon=\log\det h^*_\varepsilon$. On an interior ball we have
  \[
    \begin{gathered}
      \widetilde{\theta}_{p\bar q,\varepsilon}:=(h^*_\varepsilon)_{p\bar q}-(h^*_\varepsilon)_{\bar q}(h^*_\varepsilon)^{-1}(h^*_\varepsilon)_p,
      \quad \partial_{\bar q}\varGamma_{p,\varepsilon}=(h^*_\varepsilon)^{-1}\widetilde{\theta}_{p\bar q,\varepsilon},
      \quad \widetilde{\theta}_{\xi\bar\xi,\varepsilon}:=\sum_{p,q}\xi_p\overline{\xi_q}\widetilde{\theta}_{p\bar q,\varepsilon}\ge0.
    \end{gathered}
  \]
  Nonnegativity is a consequence of Griffiths semi-negativity of the dual metric. Since the operator norm of a positive semi-definite Hermitian matrix is at most its trace and $\psi_\varepsilon$ is plurisubharmonic,
  \[
    \| (h_\varepsilon^*)^{-1/2}\widetilde{\theta}_{\xi\bar\xi,\varepsilon}(h_\varepsilon^*)^{-1/2}\| \le\tr\left(\widetilde{\theta}_{\xi\bar\xi,\varepsilon}(h_\varepsilon^*)^{-1}\right)  =(\idd\psi_\varepsilon)(\xi)\le C|\xi|^2\Delta\psi_\varepsilon.
  \]
  Polarizing in $\xi$ and restoring the factors on both sides, we deduce $\|\partial_{\bar q}\varGamma_{p,\varepsilon}\|\le Cd_z^{-\ell}\Delta\psi_\varepsilon$ from local boundedness of $h_\varepsilon^*$ and the upper bound for $(h_\varepsilon^*)^{-1}$.
  By the proof of Lemma~\ref{lem:dual-energy}, the convergence $h^*_\varepsilon\longrightarrow h^*$ is strong in $W^{1,2}$ on interior balls, and the inverses are uniformly bounded by $Cd_z^{-\ell}$.
  Dominated convergence therefore gives
  $\varGamma_{p,\varepsilon}\longrightarrow\varGamma_p:=(h^*)^{-1}\partial_ph^*$ strongly in $L^2$. On the right, uniform boundedness of $h^*_\varepsilon$ and $(h^*_\varepsilon)^{-1}$ on interior balls implies $\psi_\varepsilon\longrightarrow\psi$ in $L^1_{\loc}$.
  Thus for any smooth compactly supported test function $\phi$,
  \[
    |\langle\partial_{\bar q}\varGamma_p,\phi\rangle| \le Cd_z^{-\ell}\int|\phi|\,\Delta\psi\dV \le Cd_z^{-2\ell}\|\phi\|_{L^1}.
  \]
  Hence $\|\dbar\varGamma_p\|_{L^\infty(B_R)}\le Cd_z^{-2\ell}$, where $B_R$ is an interior ball of $R\asymp d_z$.
  We use weak convergence of positive measures and do not assume a uniform pointwise upper bound for $\Delta\psi_\varepsilon$.

  On a fixed relatively compact coordinate neighborhood, Lemma~\ref{lem:dual-energy} and local boundedness of $h^*$ give $\|\partial h^*\|_{L^2}\le\|(h^*)^{1/2}\|_{L^\infty}\|(h^*)^{-1/2}\partial h^*\|_{L^2}<\infty$.
  Thus on an interior ball $B_R$ with $R\asymp d_z$ we obtain
  \[
    \|\varGamma_p\|_{L^2(B_R)} \le Cd_z^{-\ell}\|\partial_ph^*\|_{L^2(B_R)} \le C'd_z^{-\ell}.
  \]
  Choose a cutoff $\chi\in C_c^\infty(B_R)$ satisfying $\chi=1$ on $B_{3R/4}$ and $|\nabla\chi|\le C/R$. Approximating $\chi\varGamma_p$ by smooth convolutions, applying the Bochner--Martinelli formula \cite[Chapter~I, (3.26)]{CADG} componentwise and passing to the limit in $L^2$ gives
  \[
    \chi\varGamma_p(x)=\int_{B_R}K_{\mathrm{BM}}(x,y)\wedge \left(\chi\dbar\varGamma_p+\varGamma_p\dbar\chi\right)(y),
  \]
  in the sense of distributions. The right-hand side defines a locally bounded function on $B_{R/2}$, and hence the equality holds a.e.
  Here $K_{\mathrm{BM}}$ is the component of type $(n,n-1)$ in the integration variable, satisfying $|K_{\mathrm{BM}}(x,y)|\le C|x-y|^{1-d}$ and $\sup_{x\in B_{R/2}}\int_{B_R}|K_{\mathrm{BM}}(x,y)|\dV_y\le CR$.
  Since $\supp\dbar\chi$ is at distance at least $cR$ from $B_{R/2}$, the Cauchy--Schwarz inequality applied to the term containing the derivative of the cutoff gives
  \[ \|\varGamma_p\|_{L^\infty(B_{R/2})} \le C\left(R^{-d/2}\|\varGamma_p\|_{L^2(B_R)} +R\|\dbar\varGamma_p\|_{L^\infty(B_R)}\right)  \le C'\left(d_z^{-d/2-\ell}+d_z^{1-2\ell}\right). \]
  By $\partial_ph^*=h^*\varGamma_p$, local boundedness of $h^*$ and Hermitian symmetry, we obtain $\|\nabla h^*\|_{L^\infty(B_{R/2})}\le Cd_z^{-\ell'}$ for some $\ell'>0$.
  Thus $h^*\in W_{\loc}^{1,\infty}(X\setminus Z)$ and there exists a locally Lipschitz representative.
  By the mean value characterization of plurisubharmonic functions and continuity of this representative, it agrees with the unique plurisubharmonic representative of the dual metric in \refsec{sec:prep}.

  \pstep{Estimate by convexity of $F_v$.}
  Increase $N$ once to ensure $N>4(\ell+\ell'+2)$. By $Z_m=Z$ and the estimate of Lemma~\ref{lem:radius-global} we have $\widetilde{\lambda}_m(z)\le \mathcal{C}_m d_z$.
  For sufficiently small $t_m$ we have $B(z,Cs^{1/4})\subset B_{R/2}$, and on this ball
  \[
    \|h^*(y)-h^*(z)\| \le\|\nabla h^*\|_{L^\infty(B_{R/2})}|y-z| \le Cd_z^{-\ell'}s^{1/4} \le\frac12\lambda_{\min}(z).
  \]
  Here $\lambda_{\min}(z)=\|(h^*(z))^{-1}\|^{-1}=\|h(z)\|^{-1}$ is the smallest eigenvalue of $h^*(z)$, and the preceding estimate gives $C^{-1}d_z^\ell I\le\lambda_{\min}(z)I\le h^*(z)$.

  Fix the center $z$ and the shape, and write $H_j(s)=H_j(z,s^2\gamma(z)^{-1})$ with the radius as argument.
  In what follows, $D_z$ and $\mu_{j,z}$ correspond to the radius parameter $s^{1/2}$ (in the Griffiths case $D_z$ denotes the support of the average).
  The ball $B(z,Cs^{1/4})$ contains the support of the average in \eqref{eq:dual-local} with radius parameter $s^{1/2}$.
  Thus \eqref{eq:dual-local}, the monotonicity in Lemma~\ref{lem:slope} and the Lipschitz estimate give
  \begin{align*}
    h^*(z)&\le H_j(s)^*\le H_j(s^{1/2})^*
    \le\mu_{s^{1/2}}^{-1}\int_{D_z}h^*(y)\,d\mu_{j,z}(y)\\
    &\le\mu_{s^{1/2}}^{-1}\left(h^*(z)+\frac12\lambda_{\min}(z)I\right)
    \le\frac32\mu_{s^{1/2}}^{-1}h^*(z)\le3h^*(z).
  \end{align*}
  The last inequality uses $\mu_{s^{1/2}}\ge1/2$. The two-sided estimate for the dual metrics gives $F_v(\sigma_0)-F_v(\sigma)\le\log3$.
  For $\sigma_0=\log s$ and $\sigma=\log s^2$ we have $\sigma_0-\sigma=|\log s|$.
  Hence convexity of $F_v$ yields
  \[
    \vartheta_j=\sup_{|v|=1}F_v'(\sigma) \le\sup_{|v|=1}\frac{F_v(\sigma_0)-F_v(\sigma)}{\sigma_0-\sigma} \le\frac{\log3}{|\log s|}\le\frac{\log3}{m^2}.
  \]
  Here we used $s\le t_m\le e^{-m^2}$. Substituting $\beta_m=Cm$ into the curvature estimate of Proposition~\ref{prop:global-curv} gives
  \[ \varepsilon_m\le C\left((1+Cm)\frac{\log3}{m^2}+s^{1/12}\right)\le\frac{C'}m. \]
  This proves the assertion.
\end{proof}

\begin{remark}
  We derived the local Lipschitz estimate for $h^*$ from regularity of $\psi$ without assuming smoothness of $h$.
  If the remainder $v$ is merely locally bounded, we cannot obtain the upper bound for $\partial\dbar\psi$ used here.
\end{remark}

\subsection{Equisingularity for tensor powers and projective bundles}\label{sec:comparison}
The local and global approximations share the following estimate for the difference of the dual metrics. Denote the metrics constructed in Theorems~\ref{thm:griffiths}, \ref{thm:nakano} and \ref{thm:global} by $h_m$ and their domain by $Y$.
Here $Y$ is either $U$ or $X$.
In a local holomorphic frame put $h_m^*={}^{t}h_m^{-1}$. Then
\[
  {h^*}\le h_m^*\quad\text{a.e.},\qquad e^{-m\psi}\|h_m^*-{h^*}\|\in L^1_{\loc}(Y).
\]
Locally this is the weighted integral estimate in the proofs of Theorem~\ref{thm:griffiths} and Theorem~\ref{thm:comparison}.
Globally it results from \eqref{eq:weighted-dual-global} and smoothness of $\psi-\psi_0$.

\begin{corollary}\label{cor:tensor}
  For any integer $1\le q\le m-1$ we have on $Y$
  \[
    \scr{E}(h_m^{\otimes q})=\scr{E}(h^{\otimes q}),\qquad \scr{E}(S^q h_m)=\scr{E}(S^q h).
  \]
  Let $\pi:\mathbb P(E^*|_Y)\longrightarrow Y$ be the projective bundle parametrizing lines in the fibers of the dual bundle.
  Write the induced metrics on $\cal{O}_{\mathbb P(E^*|_Y)}(1)$ locally as $e^{-\varPhi_h}$ and $e^{-\varPhi_{h_m}}$, respectively.
  Then for any real number $0<\tau\le m-1$ we have $\scr{I}\big((\tau/2)\varPhi_{h_m}\big)=\scr{I}\big((\tau/2)\varPhi_h\big)$.
\end{corollary}
\begin{proof}
  Normalizing locally by $\psi\le0$ and applying Lemma~\ref{lem:diff} to $H=h_m$ and $1\le q\le m-1$ proves the assertions for tensor and symmetric powers.

  In affine coordinates on the projective bundle, normalize one component of the column vector $\xi$ to $1$.
  As in the local expression for the induced metric in \cite[Chapter~V, Section~15.C]{CADG}, we have $\varPhi_h=\log|\xi|_{h^*}^2$ and $\varPhi_{h_m}=\log|\xi|_{h_m^*}^2$.
  In the global case, the Griffiths curvature lower bound, local boundedness of $h_m^*$ and the extension theorem for plurisubharmonic functions \cite[Chapter~I, Theorem~5.24]{CADG} imply that $\varPhi_{h_m}$ extends across $\pi^{-1}(Z_m)$ as a quasi-plurisubharmonic function.
  Put $a=|\xi|_{h^*}^2$ and $b=|\xi|_{h_m^*}^2$. On compact subsets we have $1\le|\xi|\le C$ and $c e^\psi\le a\le b$.
  Thus almost everywhere
  \[
    0\le a^{-\tau}-b^{-\tau} =\tau\int_a^b t^{-\tau-1}dt\le \tau a^{-\tau-1}(b-a) \le C_\tau e^{-(\tau+1)\psi}\|h_m^*-{h^*}\|.
  \]
  The right-hand side is locally integrable on the base. By Fubini's theorem the left-hand side is locally integrable on the projective bundle, even after multiplication by the squared absolute value of any holomorphic function.
  This proves equality of the multiplier ideal sheaves.
\end{proof}

\begin{corollary}\label{cor:zero}
  For each of the three approximations and any fixed $x\in Y$, for all sufficiently large $m$ the equality $\nu(\log|u|_{h_m^*}^2,x)=\nu(\log|u|_{h^*}^2,x)$ holds simultaneously for all nonzero germs $u\in\cal{O}(E^*)_x$.
  If $E_+(\psi)\cap Y=\emptyset$, each approximating metric is smooth on all of $Y$.
\end{corollary}
\begin{proof}
  If $\nu(\psi,x)>0$, then $m\nu(\psi,x)>n$ implies $x\in Z_m$ and we apply part (c) of each theorem. If $\nu(\psi,x)=0$, Skoda's theorem gives $x\notin Z_m$ for every $m$, and the proof of Lemma~\ref{lem:lelong} shows that both sides equal $2\ord_xu$.
\end{proof}

\begin{remark}
  Smoothness outside an analytic subset does not imply analytic singularities. Even for line bundles a monotone equisingular approximation with analytic singularities need not exist (cf.~\cite[Theorem~1.1]{Gua18}).
\end{remark}

\section{Proofs of the Hard Lefschetz and injectivity theorems}\label{sec:app}

Throughout this section let $(X,\omega)$ be a compact K\"ahler manifold. 
For a Nakano semi-positive metric $h$, the sheaf $\scr{E}(h)$ is coherent by \cite[Proposition~4.4]{Ina22}.

\subsection{\texorpdfstring{$L^2$}{L2}-Dolbeault isomorphisms and minimal-norm representatives}
Let $h$ be locally Nakano semi-positive and let $h_m$ be a sequence of singular Hermitian metrics satisfying $\scr{E}(h_m)=\scr{E}(h)$ and $h_m\nearrow h$.
We understand the order and convergence of the metrics almost everywhere.
Let $Z_m$ be a closed analytic subset containing no connected component of $X$.
On $Y_m=X\setminus Z_m$ assume that $h_m$ is smooth and positive definite and satisfies
\[
  h_m\ge c_m h_0,\qquad i\Theta_{E,h_m}\ge_{\Nak}-\varepsilon_m\omega\otimes\Id_E,\qquad 0\le \varepsilon_m\le C,\qquad \varepsilon_m\longrightarrow0\quad\text{a.e.}.
\]
Here $h_0$ is a smooth background metric, $c_m>0$ is a constant chosen for each $m$, and $\varepsilon_m$ is the error in the lower curvature bound.
In this section $Z_m$ may be larger than the exceptional subset in Theorem~\ref{thm:global}.

By the constructions in \cite[Theorem~1.5]{Dem82} and \cite[Section~3]{Fuj12}, choose on each $Y_m$ a complete K\"ahler form $\omega_m$ admitting bounded local potentials near every point of $X$.
For $0\le\delta\le1$ write
\[
  \omega_{m,\delta}=\omega+\delta\omega_m,\qquad \|\cdot\|_{m,\delta}=\|\cdot\|_{h_m,\omega_{m,\delta}},\qquad \|\cdot\|=\|\cdot\|_{h,\omega}.
\]
If $\delta>0$, then $\omega_{m,\delta}$ is complete. For forms of type $(n,q)$, if $\eta'\ge\eta$, then for any fiber metric $H$ we have
\begin{equation}\label{eq:norm-density}
  |v|_{H,\eta'}^2dV_{\eta'}\le|v|_{H,\eta}^2dV_\eta
\end{equation}
(cf.~\cite[Lemma~3.3]{Dem82}), with equality for $q=0$.

As in \cite[Section~5]{Wat25}, denote by $\mathscr L_{E,h,\omega}^{p,q}$ the fine sheaf of germs of $E$-valued forms $u$ of type $(p,q)$ for which both $u$ and $\dbar u$ are locally square integrable.
For forms on $Y_m$ we likewise require local square integrability on $X$ to define $\mathscr L_{E,h_m,\omega_{m,\delta}}^{p,q}$.
Here $\dbar$ denotes the weak derivative.

\begin{lemma}\label{lem:res}
  The $L^2$ cohomology groups of the maximal $\dbar$ operator in bidegrees $(n,\bullet)$ on $X$ with respect to $(h,\omega)$ and on $Y_m$ with respect to $(h_m,\omega_{m,\delta})$ are both naturally isomorphic to
  $H^q(X,K_X\otimes\scr{E}(h))$. In each complex the image of $\dbar$ is closed. Under these isomorphisms, restriction and the inclusions induced by the norm inequalities give the identity map.
\end{lemma}

\begin{proof}
  Since $\omega_{m,\delta}\ge\omega$, multiplication by smooth cutoff functions preserves the domain of the weak differential.
  Thus $\mathscr L_{E,h_m,\omega_{m,\delta}}^{n,q}$ is fine.
  By \cite[Theorem~5.3(b)]{Wat25}, the complex $(\mathscr L_{E,h,\omega}^{n,\bullet},\dbar)$ is an $L^2$-Dolbeault resolution of $K_X\otimes\scr{E}(h)$.

  By \eqref{eq:norm-density}, for forms of type $(n,0)$ the product of the squared norm and the volume element is independent of the base metric.
  Thus $h_m\ge c_mh_0$ and \cite[Lemma~6.9]{Dem82} imply that $L^2$ holomorphic forms extend holomorphically across $Z_m$.
  The kernel in degree zero is $K_X\otimes\scr{E}(h_m)=K_X\otimes\scr{E}(h)$.
  To prove local exactness in positive degrees, take a bounded local potential $\varphi_{m,\delta}$ on a sufficiently small coordinate neighborhood $U$ and write $\omega_{m,\delta}=\idd\varphi_{m,\delta}$.
  The curvature lower bound $i\Theta_{E,h_m}\ge_{\Nak}-C\omega\otimes\Id_E$ and $\omega_{m,\delta}\ge\omega$ give
  \[
    i\Theta_{E,h_me^{-(C+1)\varphi_{m,\delta}}} =i\Theta_{E,h_m}+(C+1)\omega_{m,\delta}\otimes\Id_E \ge_{\Nak}\omega_{m,\delta}\otimes\Id_E.
  \]
  Since $\varphi_{m,\delta}$ is bounded, $h_me^{-(C+1)\varphi_{m,\delta}}$ and $h_m$ are uniformly comparable.
  As in \cite[Proof of Lemma~3.4]{Wat26c}, applying H\"ormander's $L^2$ estimate \cite[Chapter~VIII, Theorem~6.1]{CADG} with an auxiliary complete K\"ahler form on $U\setminus Z_m$ proves local exactness, including the case $\delta=0$.
  Thus $(\mathscr L_{E,h_m,\omega_{m,\delta}}^{n,\bullet},\dbar)$ is also an $L^2$-Dolbeault resolution of $K_X\otimes\scr{E}(h)$. Hence
  \[
    H^q(\Gamma(X,\mathscr L_{E,h,\omega}^{n,\bullet})) \simeq H^q(X,K_X\otimes\scr{E}(h)) \simeq H^q(\Gamma(X,\mathscr L_{E,h_m,\omega_{m,\delta}}^{n,\bullet})).
  \]
  The natural restrictions and the inclusions given by \eqref{eq:norm-density} induce the identity in degree zero and therefore under the above $L^2$-Dolbeault isomorphisms.
  Coherence of $\scr{E}(h)$ and compactness of $X$ imply finite dimensionality of the cohomology groups.
  Applying the open mapping theorem as in \cite[Proposition~2.8]{Mat18} to $\dbar$ from its domain with the graph norm to the space of closed forms shows that the image of $\dbar$ is closed in each complex.
\end{proof}

\begin{lemma}\label{lem:limit}
  For $\alpha\in H^q(X,K_X\otimes\scr{E}(h))$, let $u$ and $u_{m,\delta}$ denote the representatives of minimum norm for the respective metrics, and put $u_m=u_{m,0}$. Then
  \begin{equation}\label{eq:strong}
    \lim_{\delta\downarrow0}\|u_{m,\delta}-u_m\|_{m,\delta}=0,\qquad
    \lim_{m\longrightarrow\infty}\|u_m-u\|_{m,0}=0 .
  \end{equation}
  In particular, $\lim_{m\longrightarrow\infty}\limsup_{\delta\downarrow0} \int_{Y_m}\varepsilon_m |u_{m,\delta}|_{h_m,\omega_{m,\delta}}^2\,dV_{\omega_{m,\delta}}=0$.
\end{lemma}
\begin{proof}
  We express the limiting argument for line bundles in \cite[Propositions~5.4, 5.6]{FM21} (cf.~\cite[Lemma~3.2]{IM26}) in terms of strong convergence by using orthogonality of the minimal-norm representatives.
  For increasing norms $\|\cdot\|_j$ with limiting norm $\|\cdot\|_\infty$, let $w_j,w_\infty$ denote the elements of minimum norm in the corresponding compatible closed affine spaces.
  Compatibility means that each representative at a later stage represents the same class at every earlier stage.
  By minimality, $\|w_j\|_j\nearrow\lim_{j\to\infty}\|w_j\|_j\le\|w_\infty\|_\infty$.
  For $k\ge j\ge l$, the difference $w_k-w_j$ is exact at stage $j$.
  Orthogonality therefore gives
  \begin{align*}
    \|w_k-w_j\|_l^2&\le\|w_k-w_j\|_j^2=\|w_k\|_j^2-\|w_j\|_j^2\\
    &\le\|w_k\|_k^2-\|w_j\|_j^2\le\lim_{k\to\infty}\|w_k\|_k^2-\|w_j\|_j^2\longrightarrow0 .
  \end{align*}
  Thus we have strong convergence in each fixed norm. Continuity of the inclusion maps gives a common limit $w$.
  Since $\|w\|_l\le\lim_{j\to\infty}\|w_j\|_j$, we have $\|w\|_\infty=\sup_l\|w\|_l\le\lim_{j\to\infty}\|w_j\|_j$.
  Closedness of the affine space of representatives at each stage implies that $w$ represents the same class there.
  If $w$ represents the same class in the limiting complex, minimality and uniqueness give $\lim_{j\to\infty}\|w_j\|_j=\|w_\infty\|_\infty$ and $w=w_\infty$.
  Orthogonality again yields
  \[ \|w_\infty-w_j\|_j^2=\|w_\infty\|_j^2-\|w_j\|_j^2\longrightarrow0 . \]

  Fix $m$ and let $\delta\downarrow0$. The pointwise norm comparison and monotone convergence give increasing norms with the asserted limit.
  The strong limit $w$ is $\dbar$-closed on $Y_m$ and has finite limiting norm.
  By naturality in Lemma~\ref{lem:res}, the class of $w$ in the limiting complex agrees with the class at each fixed $\delta>0$.
  Thus all the hypotheses of the preceding argument hold, with the same limit for every sequence $\delta\downarrow0$.
  We now take $\delta=0$ and let $m\to\infty$.
  By $h_m\ge c_mh_0$, the form $u_m$ belongs locally to $L^2$ for the background metric.
  The extension theorem for $\dbar$-equations across analytic subsets \cite[Lemma~6.9]{Dem82} implies that it is $\dbar$-closed on all of $X$.
  For $q>0$, an $L^2$ primitive of $u-u_m$ on $Y_m$ extends in the same manner (for $q=0$ the representative is unique).
  Thus $u_m$ represents $\alpha$ on $Y_j$ whenever $m\ge j$.
  Since the inclusion of the limiting complex into each fixed complex induces the identity under the isomorphisms of Lemma~\ref{lem:res}, the limit $w$ also represents $\alpha$.
  The preceding argument gives the second limit.

  Finally, consider
  \[
    \|\sqrt{\varepsilon_m}\,u_{m,\delta}\|_{m,\delta} \le \sqrt C\big(\|u_{m,\delta}-u_m\|_{m,\delta}+\|u_m-u\|_{m,0}\big) +\|\sqrt{\varepsilon_m}\,u\|.
  \]
  The square of the last term satisfies $\|\sqrt{\varepsilon_m}\,u\|^2=\int_X\varepsilon_m|u|_{h,\omega}^2\,dV_\omega\longrightarrow0$, since its integrand is bounded by $C|u|_{h,\omega}^2$.
  For the first two terms we use convergence as $\delta\downarrow0$ and $m\to\infty$, respectively.
\end{proof}

\subsection{Proof of the Hard Lefschetz theorem}
\begin{proof}[Proof of Theorem~\ref{thm:HL}]
  The case $q=0$ is clear. Assume $q\ge1$ and take the approximating sequence of Theorem~\ref{thm:global}.
  Under the isomorphisms of Lemma~\ref{lem:res},
  \[
    H^q(X,K_X\otimes\scr{E}(h)) \simeq H^q(\Gamma(X,\mathscr L_{E,h,\omega}^{n,\bullet})) \simeq H^q(\Gamma(X,\mathscr L_{E,h_m,\omega_{m,\delta}}^{n,\bullet}))
  \]
  denote the minimal-norm representatives of any class $\alpha\in H^q(X,K_X\otimes\scr{E}(h))$ by $u,u_{m,\delta}$, respectively.

  As in \cite[proof of Theorem~0.1]{DPS01}, take $\delta>0$ and apply the Hodge star operator to the harmonic form $u_{m,\delta}$ on the complete K\"ahler manifold $(Y_m,\omega_{m,\delta})$.
  Denote by $D'_{h_m}$ the $(1,0)$ part of the Chern connection of $h_m$ and by $*$ the complex linear Hodge star acting only on the form component.
  The Bochner--Kodaira--Nakano identity \cite[Chapter~VII, (1.3)]{CADG} and $\omega\le\omega_{m,\delta}$ give
  \[
    \|\dbar(*_{\omega_{m,\delta}}u_{m,\delta})\|_{m,\delta}^2 =\|(D'_{h_m})^*u_{m,\delta}\|_{m,\delta}^2 \le q\|\sqrt{\varepsilon_m}\,u_{m,\delta}\|_{m,\delta}^2.
  \]
  Indeed, on forms of type $(n,q)$ we have $[i\Theta_{E,h_m},\Lambda_{\omega_{m,\delta}}]\ge-q\varepsilon_m\Id$.
  Completeness allows us to apply the identity using cutoff functions whose differentials converge uniformly to zero.

  Fix $m$ and let $\delta\downarrow0$. By Lemma~\ref{lem:limit}, we have $*_{\omega_{m,\delta}}u_{m,\delta}\longrightarrow *_\omega u_m$ on $Y_m$ in the local $L^2$ topology.
  Weak lower semicontinuity and Lemma~\ref{lem:limit} give
  \[
    \|\dbar(*_\omega u_m)\|_{m,0}^2 \le q\liminf_{\delta\downarrow0}\|\sqrt{\varepsilon_m}\,u_{m,\delta}\|_{m,\delta}^2 \longrightarrow0\qquad(m\to\infty).
  \]
  Since $h_m\ge c_m h_0$, both $*_\omega u_m$ and its $\dbar$ derivative are locally square integrable for the background metric.
  By the extension theorem for $\dbar$-equations across analytic subsets \cite[Lemma~6.9]{Dem82}, the same derivative is valid distributionally on all of $X$.
  By Lemma~\ref{lem:limit} and the uniform positive lower bound for the approximating metrics, $*_\omega u_m\longrightarrow *_\omega u$ in $L^2$ for the background metric.
  Hence $\dbar(*_\omega u)=0$.
  Since $\|*_\omega u\|=\|u\|<+\infty$, we obtain
  \[
    *_\omega u\in\Gamma(X,\mathscr L_{E,h,\omega}^{n-q,0})\cap\Ker\dbar =H^0(X,\Omega_X^{n-q}\otimes\scr{E}(h)).
  \]
  By K\"ahler linear algebra, there exists a nonzero constant $c_{n,q}$ satisfying $u=c_{n,q}\omega^q\wedge *_\omega u$.
  Thus $c_{n,q}*_\omega u$ is a preimage of $\alpha$ under the Lefschetz map.
\end{proof}

\subsection{Simultaneous approximation preserving curvature comparison}
To control the difference of the curvatures, we use a common radius for $g=he^{b\varphi}$ and $h_L$ in the construction of \refsec{sec:global-proof}.

\begin{lemma}\label{lem:sim}
  Under the hypotheses of Theorem~\ref{thm:inj} there exist approximating sequences satisfying $h_m\nearrow h$ and $h_{L,m}\nearrow h_L$ at every point outside $\bigcup_m Z_m$, with $\scr{E}(h_m)=\scr{E}(h), \scr{E}(h_m\otimes h_{L,m})=\scr{E}(h\otimes h_L)$.
  Each metric is bounded below by a positive constant multiple of a smooth background metric and is smooth and positive definite outside a common closed analytic subset $Z_m$ containing no connected component.
  There exist continuous functions $0\le \varepsilon_m\le C$ converging to zero almost everywhere such that on $X\setminus Z_m$
  \[
    i\Theta_{L,h_{L,m}}\ge-\varepsilon_m\omega,\qquad i\Theta_{E,h_m}-b\,i\Theta_{L,h_{L,m}}\otimes\Id_E \ge_{\Nak}-\varepsilon_m\omega\otimes\Id_E.
  \]
\end{lemma}

\begin{proof}
  For a local frame $\iota_j$ of $L$ write $|\iota_j|_{h_L}^2=e^{-\varphi_j}$. If $\iota_k=f_{jk}\iota_j$ and the transition matrix for the holomorphic frames of $E$ is $G_{jk}$, then the local matrices $g_j=h_je^{b\varphi_j}$ satisfy $g_k=|f_{jk}|^{-2b}G_{jk}^*g_jG_{jk}$.
  Near each point of an overlap choose a holomorphic branch of $f_{jk}^{-b}$ and put $\mathcal T_{jk}:=f_{jk}^{-b}G_{jk}$.
  Then $g_k=\mathcal T_{jk}^*g_j\mathcal T_{jk}$. A change of branch or passage to a triple intersection introduces only a locally constant factor of absolute value $1$.
  Since $|c|=1$ implies $(c\mathcal T_{jk})^*g_j(c\mathcal T_{jk})=\mathcal T_{jk}^*g_j\mathcal T_{jk}$, the transformation of the Hermitian matrices and their derivatives is independent of the branches.
  The matrices obtained by gluing satisfy the same transformation law.

  \lead{Choice of a common radius}
  Put $\psi_j^g=\log\det g_j^*$ and $\varPsi_j=\psi_j^g+\varphi_j$. The functions $\varPsi_j$ are plurisubharmonic and differ by pluriharmonic functions on overlaps.
  Subtracting the weights obtained by the same formula from smooth background metrics on $E,L$ gives a global quasi-plurisubharmonic function.
  Apply Lemma~\ref{lem:radius-global} to $\varPsi_j$ and choose $\widetilde{\lambda}_m$ and $Z_m$ for $\scr{I}(m\varPsi_j)$.
  By adjusting constants locally we may assume $\psi_j^g,\varphi_j\le0$. Then $\varPsi_j\le\psi_j^g,\varphi_j$ implies $\scr{I}(m\varPsi_j)\subseteq\scr{I}(m\psi_j^g)\cap\scr{I}(m\varphi_j)$, and the function $\widetilde{\lambda}_m$ of Lemma~\ref{lem:radius-global} is comparable to the norm of a finite system of local generators of $\scr{I}(m\varPsi_j)$.
  The upper bounds for $g_j$ and $h_{L,j}$ give
  \[
    \int_{V_j}\widetilde{\lambda}_m^2\big(\|g_j\|^{2m}+h_{L,j}^{2m}\big)\,dV \le \mathcal{C}_m\int_{V_j}\widetilde{\lambda}_m^2e^{-2m\varPsi_j}\,dV<\infty,\qquad h_{L,j}=e^{-\varphi_j}.
  \]
  By this integrability, ratios of generators of $\scr{I}(m\varPsi_j)$ give holomorphic lifts as in $\S$\ref{sec:global}.
  By Lemma~\ref{lem:weighted-ball} we have on $B_z=B(z,c'_m\widetilde\lambda_m(z))$ the bound $\int_{B_z}(\|g_j\|^{2m}+h_{L,j}^{2m})\dV\le\mathcal C_m\widetilde\lambda_m(z)^{-2}$.
  Choose $t_m$ satisfying the requirements for both metrics simultaneously. With the common radius $s_m(z):=t_m\widetilde\lambda_m(z)^N$, apply the construction of $\S$\ref{sec:global-proof} to $g_j$ by taking quotient metrics and to $h_{L,j}$ by averaging dual metrics.
  Denoting the approximations by $g_{j,m},h_{L,j,m}$, we see that
  \[ h_{j,m}=g_{j,m} h_{L,j,m}^{\,b} \]
  defines a metric $h_m$ on $E$ by the transformation law. Uniqueness of the plurisubharmonic representatives of the dual metrics gives at every point outside $\bigcup_m Z_m$
  \[ h_{j,m}^*=g_{j,m}^*(h_{L,j,m}^*)^b\,\,\searrow \,\,g_j^*(h_{L,j}^*)^b=h_j^*. \]
  Thus the definition of the norms induced by the dual metrics gives monotone convergence even at points of degeneracy.
  The positive lower bounds are preserved.
  By additivity of curvature we may take $\varepsilon_m$ to be the sum of the two errors.

  \lead{Equisingularity of the product}
  We omit the index $j$. Since the radius is common to both approximations, as in \eqref{eq:weighted-dual-global} we deduce from $\widetilde\lambda_m e^{-m\varPsi}\in L^2_{\loc}$ that
  $e^{-m\varPsi}\big(\|g_m^*-g^*\|+|h_{L,m}^*-h_L^*|\big)\in L^1_{\loc}$. Since $g_m^*\ge g^*\ge ce^\varPsi I$ and $h_{L,m}^*\ge h_L^*\ge ce^\varPsi$, the identity for the difference of inverses and the mean value theorem give, for each $\gamma=b,b+1$,
  \[
    \|g h_L^\gamma-g_m h_{L,m}^\gamma\| \le C_\gamma e^{-(\gamma+2)\varPsi} \big(\|g_m^*-g^*\|+|h_{L,m}^*-h_L^*|\big).
  \]
  Since $\varPsi\le0$, the left-hand side is locally integrable whenever $m\ge b+3$. This proves equality of the two sheaves.
\end{proof}

\subsection{Proof of the injectivity theorem}
\begin{proof}[Proof of Theorem~\ref{thm:inj}]
  Assume $|s|_{h_L}\le M$. For a local holomorphic section $f$ we have $|sf|_{h\otimes h_L}^2=|s|_{h_L}^2|f|_h^2\le M^2|f|_h^2$.
  Thus multiplication maps $\scr{E}(h)$ to $\scr{E}(h\otimes h_L)$.
  The case $q=0$ is clear.
  Assume $q\ge1$. For a class $\alpha$ satisfying $s\alpha=0$, let $u$ be its minimal-norm representative.
  The simultaneous approximation in Lemma~\ref{lem:sim} gives $h_m\otimes h_{L,m}\nearrow h\otimes h_L$ and
  \[ i\Theta_{E\otimes L,h_m\otimes h_{L,m}}\ge_{\Nak}-(b+2)\varepsilon_m\omega\otimes\Id_{E\otimes L}. \]
  Taking $c=b,b+1$ in the discussion immediately after Theorem~\ref{thm:inj} allows us to apply Lemma~\ref{lem:res} to $h$ and $h\otimes h_L$.
  Hence there exists an $E\otimes L$-valued form $v$ of type $(n,q-1)$ satisfying $\dbar v=su, \|v\|_{h\otimes h_L,\omega}<\infty$.

  For the approximations in Lemma~\ref{lem:sim} we have $i\Theta_{E,h_m}\ge_{\Nak}-(1+b)\varepsilon_m\omega\otimes\Id_E$.
  We use the notation of Lemma~\ref{lem:limit} and take $\delta>0$.
  For the metrics $h_m\otimes h_{L,m}$ and $\omega_{m,\delta}$ denote the norm and the adjoint of $\dbar$ by $\|\cdot\|_{\otimes L}$ and $\dbar_{\otimes L}^*$, respectively.
  Let $D'_{\otimes L}$ be the $(1,0)$ part of the Chern connection of $h_m\otimes h_{L,m}$. We denote the pointwise inner product by $\langle\cdot,\cdot\rangle$ and the $L^2$ inner product by $(\cdot,\cdot)$, with the same subscripts as for the norms.
  Let $u_{m,\delta}$ be the minimal-norm representative of $\alpha$ with respect to $\|\cdot\|_{m,\delta}$.
  We first prove
  \begin{equation}\label{eq:inj-harmonic-estimate}
    \|\dbar_{\otimes L}^*(su_{m,\delta})\|_{\otimes L}^2
    \le C_{b,q}M^2\|\sqrt{\varepsilon_m}u_{m,\delta}\|_{m,\delta}^2.
  \end{equation}
  This is the vector bundle version of the estimate for harmonic forms due to Matsumura \cite{Mat18} and Fujino--Matsumura \cite[Proposition~5.8]{FM21}.

  Indeed, put $A=[i\Theta_{E,h_m},\Lambda_{\omega_{m,\delta}}]$ and $B=[i\Theta_{L,h_{L,m}},\Lambda_{\omega_{m,\delta}}]$.
  \[ B\ge-q\varepsilon_m\Id,\qquad A-bB\ge-q\varepsilon_m\Id,\qquad A+(1+b)q\varepsilon_m\Id\ge0 . \]
  Then $A+B\le (1+b^{-1})A+b^{-1}q\varepsilon_m\Id$. Let $\zeta$ be a smooth compactly supported $E$-valued form of type $(n,q)$ and put $c=(1+b)q$.
  Since $|s|_{h_{L,m}}\le M$, we have pointwise
  \[
    \langle (A+B)s\zeta,s\zeta\rangle_{\otimes L} \le (1+b^{-1})M^2\langle (A+c\varepsilon_m\Id)\zeta,\zeta\rangle_{m,\delta}.
  \]
  Since the operator on the right is nonnegative, we may replace $|s|_{h_{L,m}}^2$ by its uniform upper bound $M^2$.
  We also have $(D'_{\otimes L})^*(s\zeta)=s(D'_{h_m})^*\zeta$ by $(D'_{h_m})^*=-*_{\omega_{m,\delta}}\dbar *_{\omega_{m,\delta}}$, the analogous identity for $D'_{\otimes L}$ and holomorphicity of $s$.

  Apply the Bochner--Kodaira--Nakano identity \cite[Chapter~VII, (1.3)]{CADG} to both metrics. By $D'_{h_m}\zeta=0$, $D'_{\otimes L}(s\zeta)=0$ and $A+c\varepsilon_m\Id\ge0$,
  \begin{equation}\label{eq:inj-test-estimate}
    \begin{aligned}
      \|\dbar_{\otimes L}^*(s\zeta)\|_{\otimes L}^2
      &\le\|(D'_{\otimes L})^*(s\zeta)\|_{\otimes L}^2+((A+B)s\zeta,s\zeta)_{\otimes L}\\
      &\le M^2\|(D'_{h_m})^*\zeta\|_{m,\delta}^2
      +(1+b^{-1})M^2((A+c\varepsilon_m\Id)\zeta,\zeta)_{m,\delta}\\
      &\le C_{b,q}M^2\big(\|\dbar\zeta\|_{m,\delta}^2+
      \|\dbar_{h_m,\omega_{m,\delta}}^*\zeta\|_{m,\delta}^2+
      \|\sqrt{\varepsilon_m}\zeta\|_{m,\delta}^2\big).
    \end{aligned}
  \end{equation}
  As in \cite[Proof of Proposition~5.8]{FM21}, completeness and harmonicity give smooth compactly supported forms $\zeta_k$ satisfying
  \[
    \zeta_k\longrightarrow u_{m,\delta},\qquad \dbar\zeta_k\longrightarrow0,\qquad \dbar_{h_m,\omega_{m,\delta}}^*\zeta_k\longrightarrow0 \quad\text{in }L^2(h_m,\omega_{m,\delta}).
  \]
  Applying \eqref{eq:inj-test-estimate} to $\zeta_k-\zeta_l$ and using $0\le\varepsilon_m\le C$ shows that $\dbar_{\otimes L}^*(s\zeta_k)$ is Cauchy.
  By $s\zeta_k\longrightarrow su_{m,\delta}$ and closedness of the adjoint we have $su_{m,\delta}\in\operatorname{Dom}\dbar_{\otimes L}^*$ and $\dbar_{\otimes L}^*(s\zeta_k)\longrightarrow\dbar_{\otimes L}^*(su_{m,\delta})$.
  Thus taking $\zeta=\zeta_k$ in \eqref{eq:inj-test-estimate} and letting $k\longrightarrow\infty$ gives the desired estimate \eqref{eq:inj-harmonic-estimate}.

  We have $\|v\|_{\otimes L}\le\|v\|_{h\otimes h_L,\omega}$, and for the $\dbar_{max}$-operator on $Y_m$ we also have $\dbar v=su$. Hence
  \[
    \begin{aligned}
      \|su\|_{\otimes L}^2 &\le |(su_{m,\delta},\dbar v)_{\otimes L}| +\|s(u-u_{m,\delta})\|_{\otimes L}\|su\|_{\otimes L}\\
      &\le \|\dbar_{\otimes L}^*(su_{m,\delta})\|_{\otimes L}\|v\|_{h\otimes h_L,\omega} +M\|u-u_{m,\delta}\|_{m,\delta}\|su\|_{h\otimes h_L,\omega}.
    \end{aligned}
  \]
  Letting first $\delta\downarrow0$ and then $m\longrightarrow\infty$, the right-hand side tends to zero by Lemma~\ref{lem:limit} and \eqref{eq:inj-harmonic-estimate}.
  By monotone convergence the left-hand side tends to $\|su\|_{h\otimes h_L,\omega}^2$.
  Thus $su=0$.
  Since the zero locus of $s$ has measure zero, $u=0$.
\end{proof}

\begin{proof}[Proof of Corollary~\ref{cor:power}]
  Apply Theorem~\ref{thm:inj} to $(E\otimes L^p,h\otimes h_L^p)$ and $(L^k,h_L^k)$ with $b=p/k$. Indeed, writing $h_L=e^{-\varphi}$ gives $he^{bk\varphi}e^{-p\varphi}=h$.
\end{proof}

\section{Singular Chern connections and parallel holomorphic forms}\label{sec:conn}
Let $(X,\omega)$ be an $n$-dimensional compact K\"ahler manifold and assume that $h$ is Griffiths semi-positive.
Put $0\le p\le n$ and $q=n-p$ and write $H_h^{p,0}=H^0(X,\Omega_X^p\otimes\scr{E}(h))$.
To define parallelism in the sense of distributions we first prove integrability of the connection term.

\subsection{Distributional derivatives and domains of two operators}
We use the weighted derivative estimate in Lemma~\ref{lem:dual-energy} to define the connection term. All $L^2$ norms are taken with respect to $(h,\omega)$.
For $v\in L^2_{p,0}(X,E;h)$ define $\partial_{h,\cur}v:=\partial v-{}^{t}\!\big((h^*)^{-1}\partial h^*\big)\wedge v$.
Indeed, locally
\[ |{}^{t}\!\big((h^*)^{-1}\partial h^*\big)\wedge v|\le C|(h^*)^{-1/2}\partial h^*|\,|v|_h\in L^1_{\loc}, \]
and both factors on the right are locally square integrable. Under a change of holomorphic frame, $v_k=Gv_j$ gives $h_k^*=\overline G h_j^*{}^{t}G$.
Putting $\varGamma_j:=(h_j^*)^{-1}\partial h_j^*$ yields
\[ {}^{t}\varGamma_k=G\,{}^{t}\varGamma_j G^{-1}+(\partial G)G^{-1},\qquad (\partial-{}^{t}\varGamma_k\wedge)v_k=G(\partial-{}^{t}\varGamma_j\wedge)v_j .\]
Thus the definition is independent of the frame. For a line bundle with $h=e^{-\varphi}$ the expression is $\partial v-\partial\varphi\wedge v$, in agreement with the connection in \cite{Wu21}.

Denote the maximal closed extension of $\dbar$ by $\dbar_{\max}$ (cf.~\cite[$\S$2.4]{Rup14}). More precisely, put
\[ \Dom\dbar_{\max}^{p,q}:=\big\{u\in L^2_{p,q}(X,E;h)\mid \dbar u\in L^2_{p,q+1}(X,E;h)\big\}, \]
where $\dbar u$ is taken in the sense of distributions. Local uniform positive definiteness implies that $L^2(h)$ convergence entails local distributional convergence.
Hence the operator is closed.
Similarly, $\partial_{h,\max}$ is the restriction of $\partial_{h,\cur}$ to forms $v$ for which $\partial_{h,\cur}v$ belongs to $L^2(h)$.
In other words,
\[ \Dom\partial_{h,\max}^{p,0}:=\big\{v\in L^2_{p,0}(X,E;h)\mid \partial_{h,\cur}v\in L^2_{p+1,0}(X,E;h)\big\}, \]
and on this domain we put $\partial_{h,\max}v=\partial_{h,\cur}v$.

Locally $h^{-1}={}^{t}h^*$. For a smooth compactly supported form $\gamma$, we have by Lemma~\ref{lem:dual-energy} that $h^{-1}\gamma\in\Dom\dbar_{\max}$, extending by zero outside the chart.
Thus if $(u,h^{-1}\gamma)_{h,\omega}=(u,\gamma)_{0,\omega}=0$ for every such $\gamma$, then $u=0$ distributionally.
Hence $\Dom\dbar_{\max}$ is dense.
Here $(\cdot,\cdot)_{0,\omega}$ denotes the $L^2$ pairing for the standard Hermitian metric in the local holomorphic frame and $\omega$.

Using the Hilbert space adjoint of $\dbar_{\max}$, we define $\partial_{h,\min}$ by $\partial_{h,\min}:=\pm *_\omega\dbar_{\max}^**_\omega$.
We choose the sign to agree with the Chern connection for smooth metrics.
For singular metrics, smooth compactly supported forms need not belong to $L^2(h)$. For this reason we define $\partial_{h,\min}$ via the adjoint.
Since $*_\omega v$ is a nonzero constant multiple of $\omega^q\wedge v$, the orthogonality condition $\Ker\dbar_{\max}^*=(\operatorname{Im}\dbar_{\max})^\perp$ can be written for $q=n-p\geq1$ as
\[
  v\in\Ker\partial_{h,\min}\iff (\dbar f,\omega^q\wedge v)_{h,\omega}=0 \quad\bigl(f\in\Dom\dbar_{\max}^{n,q-1}\bigr).
\]
By definition we also have $\Ker\partial_{h,\max}=\Ker\partial_{h,\cur}$ on $L^2(h)$.

For the usual minimal and maximal closed extensions and their relation to their adjoints, see \cite[Introduction and Section~2.4, (33)--(34)]{Rup14}.

\begin{example}[Different kernels for a singular metric]
  On the unit disc put $h=|z|^{-2a}$ with $0<a<1$ and take $v=|z|^{2a}/\bar z$. Then $|v|_h^2=|z|^{2a-2}$ is integrable.
  Since the boundary term on the circle of radius $r$ is $O(r^{2a})$, we have $\partial_{h,\cur}v=\partial v-a(dz/z)v=0$ distributionally.
  Hence $v\in\Ker\partial_{h,\max}$.
  On the other hand, $\partial(hv)=\partial(1/\bar z)=\pi\delta_0\,dz\ne0$. Testing against a smooth compactly supported function nonzero at the origin violates the orthogonality condition for the adjoint.
  Thus $v\notin\Ker\partial_{h,\min}$ and hence $\Ker\partial_{h,\min}\ne\Ker\partial_{h,\max}$.
  This obstruction is independent of the boundary of the disc.
\end{example}

\subsection{Parallel holomorphic forms and the kernel of the adjoint}\label{sec:key}
The following proposition requires no equisingular approximation. We cut off a parallel holomorphic form using the determinant weight and prove that the error from integration by parts tends to zero.
\begin{proposition}[Coincidence of the kernels on holomorphic forms]\label{key}
  Let $(X,\omega)$ be an $n$-dimensional compact K\"ahler manifold 
  and $h$ a Griffiths semi-positive singular Hermitian metric on  $E$.
  With the notation $H_h^{p,0}:=H^0(X,\Omega_X^p\otimes\scr{E}(h))$, for any $0\leq p\leq n$ we have
  \[
    H_h^{p,0}\cap\Ker\partial_{h,\cur} =H_h^{p,0}\cap\Ker\partial_{h,\max} =H_h^{p,0}\cap\Ker\partial_{h,\min}.
  \]
  Equivalently, for $q=n-p\geq1$, a form $v\in H_h^{p,0}$ satisfies $\partial_h v=0$ in the sense of currents if and only if $\omega^q\wedge v$ is orthogonal to the image of $\dbar_{\max}^{n,q-1}$.
\end{proposition}
The case $p=n$ is clear by degree. Assume $q=n-p\geq1$. The key point is an integral estimate for $\partial\log\det {h^*}\wedge v$ under the condition $\partial_{h,\cur}v=0$.
No pointwise comparison between the connection matrix and its trace is needed.

\subsubsection{Cutoffs using the determinant}
Take the same background metric $h_0$ as in $\S$\ref{sec:global} and put $h_0^*={}^{t}h_0^{-1}$. With the global weight $\varPsi$ differing by a constant from $\psi_0$ in $\S$\ref{sec:global}, put
\[
  \varPsi=\log\frac{\det {h^*}}{\det h_0^*},\qquad T=i^{\,p^2}\{v,v\}_h,\qquad S=T\wedge\omega^{q-1}.
\]
Here $v\in H_h^{p,0}\cap\Ker\partial_{h,\cur}$ and $\{v,v\}_h$ denotes the exterior product of $v$ and $\bar v$ with coefficients contracted using $h$.
Then $S$ is a positive current of type $(n-1,n-1)$ with $L^1$ coefficients.
Indeed, in a pointwise unitary frame, for every $(1,0)$-form $\xi$ we have
\[
  i\xi\wedge\bar\xi\wedge S =(q-1)!\,|\xi\wedge v|_{h,\omega}^2\dV_\omega,\quad \omega\wedge S=q!\,|v|_{h,\omega}^2\dV_\omega .
\]

Since $\log\det h^*$ is locally plurisubharmonic, $\varPsi$ is globally quasi-plurisubharmonic. On $\{\varPsi>-M\}$ the metric $(h^*)^{-1}$ is locally bounded by a constant depending on $M$.
Indeed, local boundedness of $h^*$ gives $h^*\leq CI$, whence $\lambda_{\min}(h^*)\geq C^{1-r}\det h^*$.

By Lemma~\ref{lem:dual-energy} we have $h^*\in W^{1,2}_{\loc}\cap L^\infty_{\loc}$. Applying the Sobolev chain rule as in the proof of Lemma~\ref{lem:weak} to $\varPsi_M=\max\{\varPsi,-M\}=\log\max\{\det h^*/\det h_0^*,e^{-M}\}$ gives $\varPsi_M\in W^{1,2}_{\loc}$ and, almost everywhere on $\{\varPsi>-M\}$,
\[ \partial\varPsi_M=\partial\varPsi=\tr\big((h^*)^{-1}\partial h^*\big)-\partial\log\det h_0^*. \]
We regard this as a measurable subset and do not assume it to be open.

\begin{lemma}\label{cut}
  Let $\chi$ be a smooth bounded function with bounded derivative satisfying $\chi=0$ for sufficiently negative arguments.
  Then $\chi(\varPsi)S\in W^{1,2}\cap L^\infty$ and $\partial(\chi(\varPsi)S)=\chi'(\varPsi)\partial\varPsi\wedge S$.
\end{lemma}
\begin{proof}
  Locally put $F(z,A):=\chi\left(\log\frac{\det A}{\det h_0^*(z)}\right){}^t A^{-1}$. Since $\chi$ vanishes for sufficiently negative arguments, $F$ extends smoothly by zero near the degenerate matrices.
  By Lemma~\ref{lem:dual-energy} and the Sobolev chain rule as in the proof of Lemma~\ref{lem:weak}, we obtain $\chi(\varPsi)h=F(z,h^*)\in W^{1,2}_{\loc}\cap L^\infty_{\loc}$.
  The derivative formula for inversion and $\partial_{h,\cur}v=0$ give
  \[ \partial(\chi(\varPsi)hv) =\chi'(\varPsi)\partial\varPsi\wedge hv+\chi(\varPsi)h\partial_{h,\cur}v  =\chi'(\varPsi)\partial\varPsi\wedge hv. \]
  Here we used $\partial_{h,\cur}v=0$ as an almost everywhere identity by local integrability of the connection term.
  Since $\partial\bar v=0$ and $\partial\omega=0$, we obtain $\chi(\varPsi)S\in W^{1,2}\cap L^\infty$ and $\partial(\chi(\varPsi)S)=\chi'(\varPsi)\partial\varPsi\wedge S$.
\end{proof}

\begin{lemma}\label{strip}
  Put $A_k\!=\!\{-k-\!1\!<\!\varPsi\!<\!-k\}$. For a constant $C\!>\!0$ independent of $k\!\geq\!1$ we have
  \[
    \int_{A_k}|\partial\varPsi\wedge v|_{h,\omega}^2\dV_\omega \leq C\|v\|_{h,\omega}^2 .
  \]
\end{lemma}
\begin{proof}
  Choose a smooth nondecreasing function $0\leq\chi_k\leq1$ vanishing for $t\leq-k-2$, equal to $1$ for $t\geq-k+1$ and satisfying $\chi'_k\geq c>0$ on $[-k-1,-k]$.
  Put $S_k:=\chi_k(\varPsi)S$.
  Here $c$ is independent of $k$.

  Take $M>k+2$. Then $\varPsi_M=\max\{\varPsi,-M\}$ belongs to $W^{1,2}_{\loc}$ and satisfies $\idd\varPsi_M\geq-C\omega$, where $C$ is independent of $M,k$.
  By Lemma~\ref{cut} we have $S_k\in W^{1,2}\cap L^\infty$.
  Thus the Levi forms of local convolutions of $\varPsi_M$ retain a uniform lower bound $-C'\omega$.
  Integrating by parts with a partition of unity $\eta_j$ and passing to the limit by strong convergence in $W^{1,2}$ gives
  \[
    -C\int_X\omega\wedge S_k \leq\int_Xi\dbar\varPsi_M\wedge\partial S_k.
  \]
  The terms involving derivatives of the partition of unity cancel by $\sum_j\partial\eta_j=0$. By Lemma~\ref{cut} and the identity $\partial\varPsi_M=\partial\varPsi$ on $\{\varPsi>-M\}$,
  \[ \int_X\chi_k'(\varPsi)i\partial\varPsi\wedge\dbar\varPsi\wedge S =-\int_Xi\dbar\varPsi_M\wedge\partial S_k  \leq C\int_X\omega\wedge S_k\leq C\int_X\omega\wedge S. \]
  The desired estimate results from the identity of K\"ahler linear algebra and the bound $\chi_k'\geq c$ on $A_k=\{-k-1<\varPsi<-k\}$.
\end{proof}

\subsubsection{Proof of equality of kernels}
\begin{proof}[Proof of Proposition~\ref{key}]
  First assume $v\in H_h^{p,0}\cap\Ker\partial_{h,\cur}$. Choose a smooth function $0\leq\rho\leq1$ vanishing for $t\leq-1$ and equal to $1$ for $t\geq0$.
  For each positive integer $k$ put
  \[
    \theta_k(t)=\frac1k\sum_{\ell=k}^{2k-1}\rho(t+\ell), \qquad v_k=\theta_k(\varPsi)v.
  \]
  Since $\theta_k$ vanishes for $(-\infty,-2k]$ and equals $1$ for $[-k,\infty)$, dominated convergence gives $v_k\longrightarrow v$ in $L^2(h)$.
  The chain rule as in Lemma~\ref{cut} gives $\theta_k(\varPsi)\in W^{1,2}\cap L^\infty$.
  Thus parallelism of $v$ yields
  \[ \partial_{h,\cur}v_k=\frac1k\sum_{\ell=k}^{2k-1}\rho'(\varPsi+\ell)\partial\varPsi\wedge v . \]
  The terms are supported on pairwise disjoint regions $A_\ell$ up to null sets. Hence the cross terms vanish and Lemma~\ref{strip} gives
  \[
    \|\partial_{h,\cur}v_k\|^2 \leq\frac{\|\rho'\|_\infty^2}{k^2} \sum_{\ell=k}^{2k-1}\int_{A_\ell}|\partial\varPsi\wedge v|_{h,\omega}^2\dV_\omega \leq\frac{C}{k}\|v\|^2 .
  \]

  Take any $f\in\Dom\dbar_{\max}^{n,q-1}$. By local uniform positive definiteness, $f,\dbar f$ also belong to $L^2$ for the background metric.
  By the proof of Lemma~\ref{cut}, we have $hv_k\in W^{1,2}_{\loc}$ and $\partial(hv_k)=h\partial_{h,\cur}v_k$.
  In a local frame, denoting the conjugate transpose of $f$ by the row form $f^*$, we have distributionally
  \[
    \partial(f^*\wedge hv_k) =(\dbar f)^*\wedge hv_k+(-1)^{n+q-1}f^*\wedge h\partial_{h,\cur}v_k .
  \]
  Indeed, approximating $hv_k$ locally by smooth forms in $W^{1,2}$ gives convergence of each term on the right in $L^1_{\loc}$.
  The left-hand side is the derivative of a global form of type $(n-1,n)$.
  Thus Stokes' theorem and the formula for the Hodge star give
  \[
    |(\dbar f,\omega^q\wedge v_k)_{h,\omega}| \leq C_{n,q}\|f\|\,\|\partial_{h,\cur}v_k\| \leq C' k^{-1/2}\|f\|\,\|v\|.
  \]
  Letting $k\to\infty$ yields the orthogonality condition for the adjoint.

  Conversely, assume $v\in H_h^{p,0}\cap\Ker\partial_{h,\min}$. Fix a holomorphic frame. For a smooth compactly supported column-vector-valued form $\gamma$ of type $(n,q-1)$, extend $f=h^{-1}\gamma$ by zero.
  By local boundedness of ${h^*}$, Lemma~\ref{lem:dual-energy} and $h^{1/2}\dbar h^{-1}={}^{t}\big((\dbar h^*)(h^*)^{-1/2}\big)$, we have
  \[
    |h^{-1}\gamma|_h^2\leq C|\gamma|^2,\qquad \dbar(h^{-1}\gamma)=(\dbar h^{-1})\wedge\gamma+h^{-1}\dbar\gamma\in L^2(h).
  \]
  Thus $f=h^{-1}\gamma\in\Dom\dbar_{\max}^{n,q-1}$, and the orthogonality condition for the adjoint gives $(\dbar(h^{-1}\gamma),$ $\omega^q\wedge v)_{h,\omega}=0$.
  Let $\gamma^*$ be the conjugate transpose row form. Writing the complex conjugate of the orthogonality condition in terms of exterior products and using $h^{-1}h=I$, $\partial h^{-1}={}^{t}(\partial h^*)$ and Stokes' theorem, we obtain
  \begin{align*}
    0=\int_X\partial(\gamma^*h^{-1})\wedge hv
    &=\int_X\partial(\gamma^*)\wedge v
    +(-1)^{n+q-1}\int_X\gamma^*\wedge{}^t(\partial h^*)h\wedge v\\
    &=(-1)^{n+q}\int_X\gamma^*\wedge\big(\partial v-{}^t(\partial h^*)h\wedge v\big)\\
    &=(-1)^{n+q}\int_X\gamma^*\wedge\partial_{h,\cur}v.
  \end{align*}
  Since $\gamma$ is arbitrary, $\partial_{h,\cur}v=0$.
\end{proof}

\begin{corollary}
  Under the hypotheses of Proposition~\ref{key}, if $v\in H_h^{p,0}\cap\Ker\partial_{h,\cur}$, then $T=i^{\,p^2}\{v,v\}_h$ is a closed current.
\end{corollary}
\begin{proof}
  The case $p=n$ is clear. For $p<n$, the functions $\theta_k$ above satisfy $\theta_k(\varPsi)T\longrightarrow T$ in $L^1$.
  Applying the calculation of Lemma~\ref{cut} before multiplication by $\omega^{q-1}$ gives
  \[
    \|\partial(\theta_k(\varPsi)T)\|_{L^1} \leq C\|\partial_{h,\cur}v_k\|\,\|v\|\longrightarrow0,
  \]
  by the estimate $\|\partial_{h,\cur}v_k\|^2\le Ck^{-1}\|v\|^2$ in the proof of Proposition~\ref{key}. Hence $\partial T=0$, and reality gives $\dbar T=0$.
\end{proof}

\subsection{Hard Lefschetz isomorphism and its inverse}\label{sec:iso}

\begin{proof}[Proof of Theorem~\ref{iso}]
  By \refsec{sec:prep} take a Griffiths semi-positive representative of $h$. The case $q=0$ is clear. Assume $q\ge1$.
  Let $u_\alpha$ be the minimal-norm representative of $\alpha\in H^q(X,K_X\otimes\scr{E}(h))$. With the constant $c_{n,q}$ in the proof of Theorem~\ref{thm:HL} we have
  \[
    v_\alpha=c_{n,q}*_\omega u_\alpha\in H_h^{n-q,0},\qquad \omega^q\wedge v_\alpha=u_\alpha\perp\operatorname{Im}\dbar_{\max}^{n,q-1}.
  \]
  By Proposition~\ref{key} we have $\partial_{h,\cur}v_\alpha=0$. Thus the restricted map is surjective.

  Assume $\partial_{h,\cur}v=0$ and $L_{h,\omega}^q(v)=0$. By Lemma~\ref{lem:res} there exists $f\in\Dom\dbar_{\max}^{n,q-1}$ satisfying $\omega^q\wedge v=\dbar f$.
  The orthogonality condition of Proposition~\ref{key} gives $\|\omega^q\wedge v\|^2=(\dbar f,\omega^q\wedge v)_{h,\omega}=0.$ The pointwise Lefschetz isomorphism implies $v=0$.
  Thus the inverse is given by $(L_{h,\omega}^q)^{-1}(\alpha)=c_{n,q}*_\omega u_\alpha$. By uniqueness of the minimal-norm representative it is independent of the approximating sequence.
\end{proof}

\medskip
\noindent
{\bf Acknowledgement.} 
The author would like to thank Professor Zhuo Liu for pointing out several references to previous work.
The author is supported by Grant-in-Aid for Early-Career Scientists $\sharp$26K16989 from the Japan Society for the Promotion of Science (JSPS).

\medskip
\noindent
{\bf AI disclosure.}
The main mathematical insights and overall proof strategies
originated with the author.
OpenAI's ChatGPT (GPT-6.2 and GPT-6.3) was used as a supplementary aid for
mathematical discussions, the development and refinement of proofs,
literature searches, and English-language editing.
The author independently verified all mathematical arguments
and takes full responsibility for the content of this paper.


\begin{thebibliography}{99}

  \bibitem[BG22]{BG22}
  S. Bao and Q. Guan, \textit{Fiberwise Bergman kernels, vector bundles, and log-subharmonicity}, arXiv:2210.16601 (2022).

  \bibitem[Ber09]{Ber09}
  B. Berndtsson, \textit{Curvature of vector bundles associated to holomorphic fibrations}, Ann. of Math. (2) \textbf{169} (2009), 531--560.

  \bibitem[BP08]{BP08}
  B. Berndtsson and M. P\u{a}un, \textit{Bergman kernels and the pseudoeffectivity of relative canonical bundles}, Duke Math. J. \textbf{145} (2008), 341--378.

  \bibitem[Bha07]{Bha07}
  R. Bhatia, \textit{Positive Definite Matrices}, Princeton Series in Applied Mathematics, Princeton University Press, 2007.

  \bibitem[BM88]{BM88}
  E. Bierstone and P. D. Milman, \textit{Semianalytic and subanalytic sets}, Publ. Math. Inst. Hautes \'Etudes Sci. \textbf{67} (1988), 5--42.

  \bibitem[Bou04]{Bou04}
  S. Boucksom,
  \textit{Divisorial Zariski decompositions on compact complex manifolds},
  Ann. Sci. \'Ecole Norm. Sup. (4) \textbf{37} (2004), 45--76.

  \bibitem[BDPP13]{BDPP13}
  S. Boucksom, J.-P. Demailly, M. P\u{a}un and T. Peternell,
  \textit{The pseudo-effective cone of a compact K\"ahler manifold and varieties of negative Kodaira dimension},
  J. Algebraic Geom. \textbf{22} (2013), 201--248.

  \bibitem[Cao14]{Cao14}
  J. Cao,
  \textit{Numerical dimension and a Kawamata--Viehweg--Nadel-type vanishing theorem on compact K\"ahler manifolds},
  Compos. Math. \textbf{150} (2014), 1869--1902.

  \bibitem[Dem82]{Dem82}
  J.-P. Demailly, \textit{Estimations $L^2$ pour l'op\'erateur $\overline{\partial}$ d'un fibr\'e vectoriel holomorphe semi-positif au-dessus d'une vari\'et\'e k\"ahl\'erienne compl\`ete}, Ann. Sci. \'Ecole Norm. Sup. (4) \textbf{15} (1982), 457--511.

  \bibitem[Dem92]{Dem92}
  J.-P. Demailly, \textit{Regularization of closed positive currents and intersection theory}, J. Algebraic Geom. \textbf{1} (1992), 361--409.

  \bibitem[Dem92a]{Dem92a}
  J.-P. Demailly,
  \textit{Singular Hermitian metrics on positive line bundles},
  Complex Algebraic Varieties (Bayreuth, 1990),
  Lecture Notes in Math. \textbf{1507}, Springer, 1992, 87--104.

  \bibitem[Dem12]{Dem12}
  J.-P. Demailly, \textit{Analytic Methods in Algebraic Geometry}, Surveys of Modern Mathematics \textbf{1}, International Press and Higher Education Press, 2012.

  \bibitem[Dem-book]{CADG}
  J.-P. Demailly, \textit{Complex Analytic and Differential Geometry}, online monograph, https://www-fourier.univ-grenoble-alpes.fr/~demailly/manuscripts/agbook.pdf, Institut Fourier .

  \bibitem[DK01]{DK01}
  J.-P. Demailly and J. Koll\'ar,
  \textit{Semi-continuity of complex singularity exponents and K\"ahler--Einstein metrics on Fano orbifolds},
  Ann. Sci. \'Ecole Norm. Sup. (4) \textbf{34} (2001), 525--556.

  \bibitem[DP04]{DP04}
  J.-P. Demailly and M. P\u{a}un,
  \textit{Numerical characterization of the K\"ahler cone of a compact K\"ahler manifold},
  Ann. of Math. (2) \textbf{159} (2004), 1247--1274.

  \bibitem[DPS94]{DPS94}
  J.-P. Demailly, T. Peternell and M. Schneider,
  \textit{Compact complex manifolds with numerically effective tangent bundles},
  J. Algebraic Geom. \textbf{3} (1994), 295--345.

  \bibitem[DPS01]{DPS01}
  J.-P. Demailly, T. Peternell and M. Schneider, \textit{Pseudo-effective line bundles on compact K\"ahler manifolds}, Internat. J. Math. \textbf{12} (2001), 689--741. 

  \bibitem[DNWZ23]{DNWZ23}
  F. Deng, J. Ning, Z. Wang and X. Zhou, \textit{Positivity of holomorphic vector bundles in terms of $L^p$-estimates for $\bar\partial$}, Math. Ann. \textbf{385} (2023), 575--607.

  \bibitem[Eno93a]{Eno93a}
  I. Enoki, \textit{Kawamata--Viehweg vanishing theorem for compact K\"ahler manifolds}, in Einstein Metrics and Yang--Mills Connections (Sanda, 1990), Lecture Notes in Pure and Appl. Math. \textbf{145}, Dekker, New York, 1993, 59--68.

  \bibitem[Eno93b]{Eno93b}
  I. Enoki, \textit{Strong-Lefschetz-type theorem for semi-positive line bundles over compact K\"ahler manifolds}, in Geometry and Global Analysis (Sendai, 1993), Tohoku Univ., Sendai, 1993, 211--212.

  \bibitem[Fuj12]{Fuj12}
  O. Fujino, \textit{A transcendental approach to Koll\'ar's injectivity theorem}, Osaka J. Math. \textbf{49} (2012), 833--852.

  \bibitem[FM21]{FM21}
  O. Fujino and S. Matsumura, \textit{Injectivity theorem for pseudo-effective line bundles and its applications}, Trans. Amer. Math. Soc. Ser. B \textbf{8} (2021), 849--884.

  \bibitem[Gua18]{Gua18}
  Q. Guan, \textit{Decreasing equisingular approximations with analytic singularities}, arXiv:1807.02828 (2018). 

  \bibitem[GMY23]{GMY23}
  Q. Guan, Z. Mi and Z. Yuan, \textit{Boundary points, minimal $L^2$ integrals and concavity property V: Vector bundles}, J. Geom. Anal. \textbf{33} (2023), no. 9, Paper No. 305, 86 pp.

  \bibitem[GMY26]{GMY26}
  Q. Guan, Z. Mi and Z. Yuan, \textit{Optimal $L^2$ extension for holomorphic vector bundles with singular Hermitian metrics}, Peking Math. J. \textbf{9} (2026), no. 1, 105--193.

  \bibitem[Hor65]{Hor65}
  L. H\"ormander, \textit{$L^2$ estimates and existence theorems for the $\overline{\partial}$ operator}, Acta Math. \textbf{113} (1965), 89--152.

  \bibitem[Hos17]{Hos17}
  G. Hosono, \textit{Approximations and examples of singular Hermitian metrics on vector bundles}, Ark. Mat. \textbf{55} (2017), 131--153.

  \bibitem[Ina22]{Ina22}
  T. Inayama, \textit{Nakano positivity of singular Hermitian metrics and vanishing theorems of Demailly--Nadel--Nakano type}, Algebr. Geom. \textbf{9} (2022), 69--92.

  \bibitem[IM26]{IM26}
  T. Inayama and S. Matsumura, \textit{Nakano positivity of singular Hermitian metrics: Approximations and applications}, J. Funct. Anal. \textbf{290} (2026), no.~1, Paper No.~111206.

  \bibitem[IMW24]{IMW24}
  T. Inayama, S. Matsumura and Y. Watanabe, \textit{Singular Nakano positivity of direct image sheaves of adjoint bundles}, arXiv:2407.11412 (2024).

  \bibitem[Kol86]{Kol86}
  J. Koll\'ar, \textit{Higher direct images of dualizing sheaves. I}, Ann. of Math. (2) \textbf{123} (1986), 11--42.

  \bibitem[Kon25]{Kon25}
  R. Kondo, \textit{An example showing that Nakano semi-positivity is not preserved under convolution}, unpublished manuscript (2025).

  \bibitem[LLYZ25]{LLYZ25}
  Y. Liu, Z. Liu, H. Yang and X. Zhou, \textit{A Le Potier-type isomorphism twisted with multiplier submodule sheaves}, J. Math. Pures Appl. \textbf{202} (2025), 103760.

  \bibitem[Liu25]{Liu25}
  Z. Liu, \textit{An optimal $L^2$ extension for continuous $L^2$-optimal Hermitian metrics}, arXiv:2506.22840 (2025).

  \bibitem[Liu26]{Liu26}
  Z. Liu, \textit{Convolution regularization preserves the $L^2$-estimate property for $(1,n)$-forms}, arXiv:2506.22834v2 (2026).

  \bibitem[LQ25]{LQ25}
  Z. Liu and C. Qing, \textit{Extension of cohomology classes for vector bundles with singular Hermitian metrics}, Nagoya Math. J. \textbf{259} (2025), 562--580.

  \bibitem[LXYZ26]{LXYZ26}
  Z. Liu, B. Xiao, H. Yang and X. Zhou, \textit{Multiplier submodule sheaves, $L^2$ extension and a problem of Lempert}, J. Reine Angew. Math. \textbf{833} (2026), 111--157.

  \bibitem[LZ26]{LZ26}
  Z. Liu and X. Zhang, \textit{From the optimal $L^2$-estimates $(p,n)$ and $(n,p)$-forms to uniform Griffiths $p$-positivity via convolution and restriction}, arXiv:2610.28236 (2026).

  \bibitem[Mate15]{Mate15}
  M. Mateljevi\'c, \textit{Isoperimetric-Type Inequalities for Subharmonic Functions on the Polydisk, Capacity, Transportation Approach, and Related Problems}, Filomat \textbf{29} (2015), no.~2, 275--302.

  \bibitem[Mat18]{Mat18}
  S. Matsumura, \textit{An injectivity theorem with multiplier ideal sheaves of singular metrics with transcendental singularities}, J. Algebraic Geom. \textbf{27} (2018), 305--337. 

  \bibitem[Mat22]{Mat22}
  S. Matsumura, \textit{Injectivity theorems with multiplier ideal sheaves for higher direct images under K\"ahler morphisms}, Algebr. Geom. \textbf{9} (2022), 122--158.

  \bibitem[Mat26]{Mat26}
  S. Matsumura, \textit{A characterization of Griffiths semipositivity by top-degree optimal $\overline{\partial}$-estimates}, arXiv:2610.25900 (2026).

  \bibitem[MQZZ26]{MQZZ26}
  S. Matsumura, C. Qing, X. Zhou and L. Zhu, \textit{Optimal $L^2$ extension of cohomology classes and positivity of higher direct images}, arXiv:2612.01993v2 (2026).

  \bibitem[OT87]{OT87}
  T. Ohsawa and K. Takegoshi,
  \textit{On the extension of $L^2$ holomorphic functions},
  Math. Z. \textbf{195} (1987), 197--204.


  \bibitem[Rau15]{Rau15}
  H. Raufi, \textit{Singular hermitian metrics on holomorphic vector bundles}, Ark. Mat. \textbf{53} (2015), 359--382.

  \bibitem[Rup14]{Rup14}
  J. Ruppenthal, \textit{$L^2$-theory for the $\overline{\partial}$-operator on compact complex spaces}, Duke Math. J. \textbf{163} (2014), no.~15, 2887--2934. 

  \bibitem[Sko72]{Sko72}
  H. Skoda, \textit{Sous-ensembles analytiques d'ordre fini ou infini dans $\bb{C}^n$}, Bull. Soc. Math. France \textbf{100} (1972), 353--408.

  \bibitem[Ste70]{Ste70}
  E. M. Stein, \textit{Singular Integrals and Differentiability Properties of Functions}, Princeton Mathematical Series \textbf{30}, Princeton University Press, 1970.

  \bibitem[Tak95]{Tak95}
  K. Takegoshi, \textit{Higher direct images of canonical sheaves tensorized with semi-positive vector bundles by proper K\"ahler morphisms}, Math. Ann. \textbf{303} (1995), 389--416.

  \bibitem[Tak97]{Tak97}
  K. Takegoshi, \textit{On cohomology groups of nef line bundles tensorized with multiplier ideal sheaves on compact K\"ahler manifolds}, Osaka J. Math. \textbf{34} (1997), 783--802.

  \bibitem[Wat24]{Wat24}
  Y. Watanabe, \textit{Bigness of adjoint linear subsystem and approximation theorems with ideal sheaves on weakly pseudoconvex manifolds}, arXiv:2412.02007 (2024).

  \bibitem[Wat25a]{Wat25}
  Y. Watanabe, \textit{Nakano--Nadel type, Bogomolov--Sommese type vanishing and singular dual Nakano semi-positivity}, Ann. Fac. Sci. Toulouse Math. (6) \textbf{34} (2025), no.~2, 339--394, 

  \bibitem[Wat25b]{Wat25b}
  Y. Watanabe, \textit{Curvature operator of holomorphic vector bundles and $L^2$-estimate condition for $(n,q)$ or $(p,n)$-forms}, Tohoku Math. J. (2) \textbf{77} (2025), no. 4, 445--471.

  \bibitem[Wat26a]{Wat26a}
  Y. Watanabe, \textit{Griffiths and Nakano positivity and Nakano-Nadel vanishing theorems for singular Hermitian metrics on complex spaces}, arXiv:2606.16275 (2026).

  \bibitem[Wat26b]{Wat26b}
  Y. Watanabe, \textit{Positivity of higher direct images for pseudo-effective line bundles}, arXiv:2611.40494 (2026).

  \bibitem[Wat26c]{Wat26c}
  Y. Watanabe, \textit{Hard Lefschetz theorem for logarithmic sheaves twisted by pseudo-effective line bundles}, arXiv:2609.14175 (2026).

  \bibitem[Wu21]{Wu21}
  X. Wu, \textit{On the hard Lefschetz theorem for pseudoeffective line bundles}, Internat. J. Math. \textbf{32} (2021), no.~6, Paper No.~2150035.
\end{thebibliography}
\end{document}